\documentclass[11pt]{amsart}
\usepackage{amsmath,amssymb,amsthm,mathtools,booktabs,enumitem}
\usepackage[margin=1.1in]{geometry}
\usepackage[hidelinks]{hyperref}

\numberwithin{equation}{section}
\newtheorem{theorem}{Theorem}[section]
\newtheorem{mainthm}[theorem]{Theorem}
\newtheorem{proposition}[theorem]{Proposition}
\newtheorem{lemma}[theorem]{Lemma}
\newtheorem{corollary}[theorem]{Corollary}

\theoremstyle{definition}
\newtheorem{definition}[theorem]{Definition}
\newtheorem{example}[theorem]{Example}
\newtheorem{question}[theorem]{Question}
\theoremstyle{remark}
\newtheorem{remark}[theorem]{Remark}

\newcommand{\g}{\mathfrak g}
\newcommand{\m}{\mathfrak m}
\newcommand{\n}{\mathfrak n}
\newcommand{\Q}{\mathbb Q}
\newcommand{\Z}{\mathbb Z}
\newcommand{\N}{\mathbb N}
\newcommand{\R}{\mathbb R}
\newcommand{\C}{\mathbb C}
\newcommand{\K}{\mathbb K}
\newcommand{\covol}{\operatorname{covol}}
\newcommand{\sys}{\operatorname{sys}}
\newcommand{\CSI}{C_{\mathrm{SI}}}
\newcommand{\Dloc}{D_{\mathrm{loc}}}
\newcommand{\hlow}{\underline h}
\newcommand{\hup}{\overline h}
\newcommand{\val}{\operatorname{val}}
\newcommand{\Aut}{\operatorname{Aut}}
\newcommand{\Hom}{\operatorname{Hom}}
\newcommand{\Der}{\operatorname{Der}}
\newcommand{\Lie}{\operatorname{Lie}}
\newcommand{\Span}{\operatorname{span}}

\title[Systolic growth in fixed dimension]{Systolic growth of filiform Lie groups and a sharp bound in fixed dimension}
\author{Shaoqiang Deng}
\address{School of Mathematical Sciences and LPMC, Nankai University, Tianjin 300071, P. R. China}
\email{dengsq@nankai.edu.cn}
\author{Junna Ni}
\address{School of Mathematical Sciences, South China Normal University, Guangzhou 510631, P. R. China}
\email{nijunna@126.com}
\date{Revised draft, December 7, 2026}

\begin{document}

\begin{abstract}
We study the systolic growth of simply connected nilpotent Lie groups. Let $G$ be such a group of dimension
$n\ge4$ whose Lie algebra is filiform. We prove that, if $G$ admits a lattice, the systolic growth of the group
and of each of its lattices is equivalent to $r^{D+h}$, where $D$ is the homogeneous dimension. For fixed $n$,
there are only finitely many possible rational values of $h$, and the value is determined by polynomial equalities
and inequations in the structure constants. The values in dimension six are $0,1/2,1,2$.

We then determine the largest possible excess: for $n\ge5$ it is $\lfloor(n-2)^2/8\rfloor$.
Consequently, $1+n(n-1)/2+\lfloor(n-2)^2/8\rfloor$ is the least exponent which gives a polynomial upper bound
for the systolic growth of all $n$-dimensional simply connected nilpotent Lie groups admitting lattices, and
for the growth of their lattices. Finally, for every $n\ge9$, we construct infinitely many rational filiform
Lie algebras attaining this bound. These algebras have the same central quotient and associated graded algebra,
but are pairwise nonisomorphic over $\C$.
\end{abstract}

\subjclass[2020]{Primary 20F69; Secondary 22E25, 22E40, 17B30, 11H06, 14L24}
\keywords{systolic growth, nilpotent Lie groups, lattices, filiform Lie algebras, semi-invariants, quantitative
nondivergence}

\maketitle

\section{Introduction}\label{sec:intro}

\subsection{Systolic growth}
The main purpose of this paper is to determine the systolic growth of filiform Lie groups and to obtain a sharp
upper bound in fixed dimension for nilpotent Lie groups. The problem is motivated by the relation between the
size of a lattice and the length of its shortest nontrivial element. Although polynomial upper bounds are known
in the nilpotent case, an exact growth estimate requires information about the Lie bracket beyond the homogeneous
dimension. We shall show that, for filiform Lie algebras, this information can be expressed by finitely many
linear inequalities arising from semi-invariants.
Let $G$ be a simply connected nilpotent Lie group with Lie algebra $\g$. Fix a Haar measure on $G$ and the word length
with respect to a compact generating subset. The \emph{systole} of a lattice $\Lambda\subset G$ is the smallest length of a
non-trivial element of $\Lambda$. Following Gromov \cite{Gro96}, the \emph{systolic growth} of $G$ is
\[
  \sigma_G(r)=\inf\{\covol(\Lambda)\;:\;\Lambda\subset G\text{ a lattice},\ \sys(\Lambda)\ge r\}.
\]
There is an analogous definition for a finitely generated group $\Gamma$: $\sigma_\Gamma(r)$ is the smallest
index of a subgroup of finite index whose non-trivial elements all have word length at least $r$.
Cornulier studied this invariant for nilpotent groups in \cite{Cor16,Cor19}, while Bou-Rabee and Cornulier
considered linear groups in \cite{BRC16}.

Let $D$ be the homogeneous dimension of $G$, which is also the degree of its volume growth \cite{Gui73}. Assume that $G$
has a lattice. Then $\sigma_G$ is bounded by a polynomial \cite[Prop.~1.3]{Cor19}. Cornulier proved that
$\sigma_G\simeq r^D$ if and only if $\g$ is Carnot, and that $\sigma_G(r)/r^D\to\infty$ otherwise \cite[Thm.~1.8]{Cor16},
\cite[Thm.~1.2]{Cor19}; here $\simeq$ is the usual equivalence of growth functions, recalled in
Section~\ref{sec:prelim}. He also computed several non-Carnot examples with $\sigma_G(r)\simeq r^{D+h}$. These include the two
five-dimensional non-Carnot algebras, for which $h=1$, and a seven-dimensional filiform algebra with $h=3/2$
\cite[Thms.~1.4 and~1.5]{Cor19}. These examples suggest asking whether systolic growth is always equivalent
to a power with rational exponent. Put
\[
  \hlow=\liminf_{r\to\infty}\frac{\log\sigma_G(r)}{\log r}-D,\qquad
  \hup=\limsup_{r\to\infty}\frac{\log\sigma_G(r)}{\log r}-D .
\]
These examples lead to the following question of Cornulier in the nilpotent case.

\begin{question}[{\cite[Question~1.8]{Cor19}}]\label{q:cornulier}
Is $\hlow=\hup$? Are these exponents rational? Is $\sigma_G(r)\simeq r^{D+h}$ for some $h\ge0$? The same questions are
asked with $\sigma_G$ replaced by $\sigma_\Gamma$, for a lattice $\Gamma$ of $G$.
\end{question}

He also asked whether $\sigma_G\simeq\sigma_\Gamma$ for every lattice $\Gamma$ of $G$ \cite[Question~1.10(1)]{Cor19}.
In this paper we give affirmative answers for filiform groups. We also study how the exponent depends on
the Lie bracket when the dimension is fixed, and determine its largest possible value.

\subsection{Main results}\label{subsec:mainres}
A nilpotent Lie algebra $\g$ of dimension $n\ge4$ is \emph{filiform} if $\dim\g/\g^2=2$ and $\dim\g^k/\g^{k+1}=1$ for
$2\le k\le n-1$. Here $\g^1=\g$ and $\g^{k+1}=[\g,\g^k]$. Filiform algebras exist in every dimension $n\ge4$, and from
dimension $7$ on there are one-parameter families of pairwise non-isomorphic ones \cite{Gong,GK96}. The group $G$ has a
lattice if and only if $\g$ has a \emph{rational structure}, that is, a $\Q$-Lie subalgebra $\g_\Q$ with
$\g_\Q\otimes_\Q\R=\g$ \cite{Mal49}, \cite[Thm.~2.12]{Rag72}.

\begin{mainthm}[Systolic growth in the filiform case]\label{thm:mainfil}
Let $G$ be a simply connected nilpotent Lie group of dimension $n\ge4$ with filiform Lie algebra and a lattice. Then $\sigma_G(r)\simeq\sigma_\Gamma(r)\simeq r^{D+h}$ for every lattice $\Gamma$ in $G$. For fixed $n$ the values of $h$ form a finite subset of $\Q_{\ge0}$. There is a finite constructible partition of the space of filiform brackets such that $h$ is constant on the rational points of each part. For $n\ge5$ the largest value is
\[
 H(n)=\left\lfloor (n-2)^2/8\right\rfloor .
\]
\end{mainthm}

The theorem applies to every rational form of a filiform algebra. In dimension six, Proposition~\ref{prop:sixspectrum}
distinguishes the five rational isomorphism classes by bracket ranks and gives four values of $h$.
In particular, the value $h=1/2$ occurs, settling a possibility left open in
\cite[discussion following Theorem~1.4]{Cor19}. Moreover, for each $n\ge9$, the upper bound $H(n)$ is attained by
infinitely many rational algebras which remain pairwise nonisomorphic over $\C$; see Corollary~\ref{cor:extmoduli}.

The upper endpoint also gives a bound beyond the filiform class. Among simply connected nilpotent groups of fixed dimension $n\ge5$ admitting lattices, the smallest exponent $E(n)$ for which every such group satisfies $\sigma_G(r)\preceq r^{E(n)}$ is
\[
 E(n)=1+n(n-1)/2+H(n).
\]
Here the growth comparison allows constants depending on the group or lattice. The groups of smaller nilpotency class each admit an upper bound with power strictly below $E(n)$ (Theorem~\ref{thm:globalbound}).

The proof of the sharp bound has a useful feature. In Section~\ref{subsec:extremal} we construct the required
lattices and establish the matching lower bound directly. This part of the argument uses explicit weights and
the comparison between group lattices and Lie lattices. It does not depend on the cone-realization theorem or
on quantitative nondivergence. Thus the fixed-dimension bound requires no assumption that the systolic growth
of an arbitrary nilpotent group is equivalent to a power.

We now explain the linear program which determines $h$ for an individual filiform algebra.

To describe this linear program, we use Cornulier's reduction to Lie lattices \cite[Section~4]{Cor19}.
A \emph{Lie lattice} is an additive lattice $\Lambda\subset\g$ with $[\Lambda,\Lambda]\subset\Lambda$;
Cornulier calls these cocompact discrete subrings. For filiform $\g$ put
\[
  \mathfrak c=\{x\in\g:\ [x,\g^2]\subset\g^4\}.
\]
The subspace so defined is a hyperplane containing $\g^2$. Since its definition uses only the bracket,
it is preserved by every automorphism and is rational for every rational structure; this will be proved in
Section~\ref{subsec:filiform}. Let $\pi_*$ be the flag
$\g\supset\mathfrak c\supset\g^2\supset\g^3\supset\dots\supset\g^{n-1}\supset0$. A basis $b_1,\dots,b_n$ is
\emph{adapted} to $\pi_*$ if the $t$-th member of $\pi_*$ is spanned by $b_t,\dots,b_n$. Then
$b_t\in\g^{w_t}\setminus\g^{w_t+1}$ with $w=(1,1,2,3,\dots,n-1)$, and we call $w_t$ the \emph{degree} of $b_t$.
For $v=\sum_tv_tb_t$, put $\|v\|_r=\max_t|v_t|r^{-w_t}$.
Up to the equivalence of growth functions, $\sigma_G(r)$ is the infimum of the covolumes of Lie lattices
whose nonzero vectors satisfy $\|v\|_r\ge1$ (Section~\ref{sec:prelim}). For $\sigma_\Gamma$, we restrict to
Lie lattices in the rational structure spanned over $\Q$ by $\log\Gamma$.

Fix such a basis $b$ with rational structure constants. The members of $\pi_*$ are rational for every rational
structure, so every Lie lattice $\Lambda$ has a $\Z$-basis $f_t=\sum_{t'\ge t}\beta_{t't}b_{t'}$ adapted to $\pi_*$, and
$\covol\Lambda=\prod_t|\beta_{tt}|$ up to a constant. For a sequence of Lie lattices $\Lambda_N$, the \emph{diagonal
exponents} are the limits $d_t=\lim_{N\to\infty}\log_N|\beta_{tt}|$, when these limits exist and are finite.
If $\|v\|_N\ge1$ for all nonzero $v\in\Lambda_N$, the diagonal exponents satisfy two kinds of conditions. Minkowski's theorem, applied to the members of
$\pi_*$, gives the \emph{flag inequalities} $\sum_{t'\ge t}(d_{t'}-w_{t'})\ge0$. Integrality forces $d$ into a
rational polyhedral cone $\CSI(\pi_*)\subset\R^n$, which is defined by semi-invariants of the group of lower triangular
matrices acting on structure tensors of $\g$ (Theorem~\ref{thm:duality}). By Theorem~\ref{thm:filiform},
\begin{equation}\label{eq:introLP}
  h=\min\Big\{\sum_t(d_t-w_t):\ d\in\CSI(\pi_*),\ \ \sum_{t'\ge t}(d_{t'}-w_{t'})\ge0\ \ (1\le t\le n)\Big\}.
\end{equation}

The cone $\CSI(\pi_*)$ is independent of the rational structure (Lemma~\ref{lem:indep}).
In Theorem~\ref{thm:uniformspectrum} we treat the structure constants as parameters and eliminate at most $n$ local matrices. This yields the constructible partition in Theorem~\ref{thm:mainfil}. The values of $h$ have a common denominator in each dimension (Corollary~\ref{cor:uniformgap}).

\subsection{An example}
Before describing the general argument, we consider the smallest non-Carnot filiform algebra. This example
illustrates both the lattice construction for the upper bound and the integrality argument for the lower bound
of $\sigma_G$.

\begin{example}\label{ex:L56}
Let $\g$ be the algebra $L_{5,6}$ of de Graaf's list \cite{dG07}, with nonzero brackets $[x_1,x_i]=x_{i+1}$
$(2\le i\le4)$ and $[x_2,x_3]=x_5$; it is $\m_2(5)$ in the notation of Section~\ref{subsec:graded}. Here
$\mathfrak c=\Span(x_2,\dots,x_5)$, so $\pi_*$ is the flag of final segments of the basis $x$, with $w=(1,1,2,3,4)$ and
$D=11$. For every integer $N\ge1$ the lattice
\[
  \Lambda_N=\Z Nx_1\oplus\Z N^2x_2\oplus\Z N^2x_3\oplus\Z N^3x_4\oplus\Z N^4x_5
\]
is a Lie lattice; for instance $[N^2x_2,N^2x_3]=N^4x_5$. Its nonzero elements $v$ satisfy $\|v\|_N\ge1$, and its
covolume is $N^{12}=N^{D+1}$.

Conversely, let $\Lambda$ be a Lie lattice with $\|v\|_N\ge1$ for all $v\in\Lambda\setminus0$, and let
$f_t=\sum_{t'\ge t}\beta_{t't}x_{t'}$ be a basis of $\Lambda$ adapted to $\pi_*$ (Section~\ref{subsec:mainres}). We have $f_5=\beta_{55}x_5$,
$[f_1,f_4]=\beta_{11}\beta_{44}x_5$ and $[f_2,f_3]=\beta_{22}\beta_{33}x_5$.
These formulas are independent of the off-diagonal entries of $\beta$. Both brackets lie in
$\Lambda\cap\g^4=\Z f_5$, and $\|f_5\|_N\ge1$ gives $|\beta_{55}|\ge N^4$. Hence
\[
  \covol\Lambda=\Big|\frac{\beta_{11}\beta_{44}}{\beta_{55}}\Big|\,\Big|\frac{\beta_{22}\beta_{33}}{\beta_{55}}\Big|\,
  |\beta_{55}|^3\ \ge\ N^{12}.
\]
By \eqref{eq:algebraization}, $\sigma_G(r)\simeq r^{D+1}$, so $h=1$, as found by Cornulier \cite[Thm.~1.4]{Cor19}.
\end{example}

The preceding calculation explains why a linear program arises in this problem. In an adapted basis $f_t=\sum_{t'\ge t}\beta_{t't}b_{t'}$,
the covolume is $\prod_t|\beta_{tt}|$. Integrality gives lower bounds for the absolute values of certain ratios
$\beta_{ii}\beta_{jj}/\beta_{kk}$. Minkowski's theorem gives bounds for the products
$\prod_{t'\ge t}|\beta_{t't'}|$. Taking logarithms makes these inequalities linear.
To extend this argument to a general filiform algebra, we must overcome two difficulties. The coefficient of $f_k$ in $[f_i,f_j]$ usually depends on the off-diagonal entries of
$\beta$. We handle the lower bound by using functions of the structure constants which are independent of these entries.
For the upper bound, there is a different difficulty: the required diagonal sizes alone do not guarantee a
large systole. We therefore allow the lattice to be moved by an automorphism of $\g$. For the seven-dimensional algebra
123457H, the structure constants that are independent of the off-diagonal entries give too few inequalities.
Even after adding the flag inequalities, they allow $\sum_t(d_t-w_t)=1$, whereas $h=7/4$. The missing
inequality comes from a semi-invariant of degree four (Section~\ref{subsec:Qi}).

After taking logarithms, the lower bound in Example~\ref{ex:L56} is the sum of the two integrality inequalities
and three times the inequality from Minkowski's theorem for $\g^4$. Such a combination is a \emph{dual
certificate}. Appendix~\ref{app:cert} gives such certificates for the graded families.

\subsection{Outline of the proof}
Fix a rational
structure $\g_\Q$, a complete rational flag $\pi:\g=F_1\supset\dots\supset F_{n+1}=0$, and a rational
basis $b$ adapted to $\pi$, that is, $F_t=\Span(b_t,\dots,b_n)$. Let $c$ be the structure tensor of $\g$ in $b$.
If $\Lambda$ is a Lie lattice and every $\Lambda\cap F_t$ is a lattice in $F_t$, then $\Lambda$ has a $\Z$-basis $b\beta$ with $\beta$ in the group $B_\pi$ of
lower triangular matrices, and we write $\beta\cdot c$ for the structure tensor in this basis. For a sequence of such lattices, the diagonal exponents are the limits
$d_t=\lim_{N\to\infty}\log_N|\beta_{tt}|$, when they exist and are finite. Integrality says that $\beta\cdot c$ is an integral point of the orbit $B_\pi\cdot c$.

We first determine the possible diagonal exponents. This is the algebraic part of the proof. Let $Y_\pi$ be the Zariski closure of $B_\pi\cdot c$ in
the space $W=\Hom(\wedge^2\Q^n,\Q^n)$ of structure tensors, and let $\widetilde Y_\pi$ be its normalization. A regular
function $f$ on $\widetilde Y_\pi$ is a \emph{$B_\pi$-semi-invariant of weight} $\mu\in\Z^n$ if
$f(\beta\cdot y)=\prod_t\beta_{tt}^{\mu_t}f(y)$ for all $\beta\in B_\pi$. Thus $f(\beta\cdot y)$ depends on $\beta$ only through its diagonal entries.
The two bracket coefficients used in Example~\ref{ex:L56} have this property.
If $f$ is defined over $\Q$ and $f(c)\ne0$, then a fixed integer multiple of $f(\beta\cdot c)=f(c)\prod_t\beta_{tt}^{\mu_t}$
is a nonzero integer. Since $|\beta_{tt}|=N^{d_t+o(1)}$, this gives $\langle\mu,d\rangle\ge0$.

For the converse, we first work over fields of Puiseux series. We seek matrices
$\beta\in B_\pi(\kappa((\varpi^{1/e})))$, where $\kappa$ is a number field, such that
$\beta\cdot c$ has coefficients in $\kappa[[\varpi^{1/e}]]$.
The diagonal valuations give local exponents. To combine these over $\Q$, we choose distinct primes of
$\Q[s]$ with the required residue fields and apply the Chinese remainder theorem to the unipotent entries.
Specializing $s$ to large integers gives Lie lattices, with $N=s^L$ for a fixed integer $L\ge1$.
The residue fields need not be $\Q$.

\begin{mainthm}[see Section~\ref{sec:duality}]\label{thm:duality}
Let $\pi$, $c$, $Y_\pi$ and $\widetilde Y_\pi$ be as above, and let $\CSI(\pi)\subset\R^n$ be the set of $d$ with
$\langle\mu,d\rangle\ge0$ for every weight $\mu$ of a $B_\pi$-semi-invariant on $\widetilde Y_\pi$ that does not vanish
at $c$.
\begin{enumerate}[label=\textup{(\roman*)}]
\item Let $(\Lambda_N)$ be a sequence of Lie lattices such that every member of $\pi$ is rational for $\Q\otimes\Lambda_N$
for all $N$. If its diagonal exponents along $\pi$ exist and are finite, they lie in $\CSI(\pi)$.
\item $\CSI(\pi)$ is a rational polyhedral cone, and finitely many semi-invariants suffice to cut it out.
\item Every rational point of $\CSI(\pi)$ is the vector of diagonal exponents along $\pi$ of a family of Lie lattices
$\Lambda_s\subset\g_\Q$, defined for all large integers $s$, with $N=s^L$ for a fixed integer $L\ge1$. The bases of the
$\Lambda_s$ have coordinates given by rational functions in $s$ over $\Q$.
After specialization, the absolute values of the numerators and denominators of these coordinates are $N^{O(1)}$. The family is obtained
from arcs at distinct primes of $\Q[s]$.
\end{enumerate}
\end{mainthm}

By (i) and (iii), the rational vectors that occur as diagonal exponents along $\pi$ are exactly the rational points of $\CSI(\pi)$.
Proposition~\ref{prop:divisors} also describes the cone by the $B_\pi$-stable prime divisors of $\widetilde Y_\pi$.

We next impose the condition on the systole. For this purpose we apply the quantitative nondivergence
theorem of Kleinbock and Margulis \cite{KM98}. Assume that $\pi$ refines the lower central series, so that $b$ is also adapted to the lower central
series. Let $\mathcal N_\pi$ be the group of automorphisms of $\g$ that act trivially on the quotients $F_t/F_{t+1}$, and
let $\Lambda^\circ_N\subset\g_\Q$ be the Lie lattices of Theorem~\ref{thm:duality}(iii) for a rational point $d$ of
$\CSI(\pi)$. We show that $a_N\Lambda^\circ_N$ has $\|\cdot\|_N$-systole $\gg1$ for a suitable rational
$a_N\in\mathcal N_\pi$, provided that $\Lambda^\circ_N\cap E$ has covolume $\gg1$ in the rescaled coordinates
$v_t\mapsto N^{-w_t}v_t$ uniformly over $N$ and the rational $\mathcal N_\pi$-invariant subspaces $E$
(Theorem~\ref{thm:R} and Corollary~\ref{cor:Gamma}).

It remains to express this covolume condition in a form suitable for computation. We show that finitely
many linear inequalities suffice.
For a subspace $E$, its \emph{Schubert position} relative to $\pi$ is
$I=\{t:E\cap F_t\ne E\cap F_{t+1}\}$.
It is enough to require $\sum_{t\in I}d_t\ge\sum_{t\in I}w_t$ for every position arising from a rational
$\mathcal N_\pi$-invariant subspace (Theorem~\ref{thm:F}). For the members of $\pi$, these conditions are the Minkowski
inequalities $\sum_{t'\ge t}(d_{t'}-w_{t'})\ge0$, which are necessary by Minkowski's theorem. Thus, along a complete flag
$\pi$ that refines the lower central series and whose members lie in the set $\mathcal S(\g)$ of
Section~\ref{subsec:LP}, we get
\[
  h_\pi\le\hlow\le\hup\le h^+_\pi .
\]
Here $h_\pi$ is the minimum of $\sum_t(d_t-w_t)$ over $d\in\CSI(\pi)$ subject to the flag inequalities, and
$h^+_\pi$ is the minimum subject to the inequalities for all rational $\mathcal N_\pi$-invariant subspaces.
If the additional inequalities hold throughout the first feasible set, the two feasible sets agree.
In particular $h_\pi=h^+_\pi$ (Theorem~\ref{thm:exactflag}).

For the canonical filiform flag, every rational $\mathcal N_{\pi_*}$-invariant subspace is an ideal.
Those not in the flag are hyperplanes containing $\g^2$, and they all give the same additional inequality.
We prove that this inequality follows from the flag inequalities and the invariant coordinate functions
(Theorem~\ref{thm:filiform}). This gives $h_{\pi_*}=h^+_{\pi_*}$ and proves the power-law assertion of Theorem~\ref{thm:mainfil}.

\subsection{Related work}
The systolic growth considered here is related to other quantitative invariants of residual finiteness. For nilpotent groups, related invariants include
full residual finiteness growth, defined using normal subgroups \cite{BRS16}, and residual finiteness growth
\cite{DM26}. The use of triangular bases and valuations also occurs in subgroup and subring zeta functions
\cite{GSS88,dSG00,Vol19}. In the study of these zeta functions one counts sublattices of finite index. Our problem instead asks for
the smallest covolume subject to a lower bound on the systole.

Our upper bound uses quantitative nondivergence \cite{KM98,BKM01,Kle08}; the relevant quantities are the norms of
exterior products representing primitive subgroups of a lattice. The description of $\CSI(\pi)$ uses weights
of semi-invariants and orders of vanishing along boundary divisors. This is the same type of description that
appears in the theory of equivariant embeddings \cite{LV83,Tim11}. We give the argument for the orbit considered
here in Proposition~\ref{prop:divisors}.

The paper is organized as follows. In Section~\ref{sec:prelim}, we recall the algebraic description of systolic
growth and introduce the notation used in the proof. Sections~\ref{sec:lower}--\ref{sec:exact} give lower and
upper bounds associated with a rational flag, under the hypotheses stated there. We prove that these bounds
coincide for the canonical filiform flag in Section~\ref{subsec:filiform}. The sharp bound in fixed dimension
is obtained in Section~\ref{subsec:extremal}, and the structure of the algebras attaining equality is studied in
Section~\ref{sec:extstructure}. In Section~\ref{sec:applications}, we compute the growth for graded filiform
algebras and examine the residue fields needed for 123457H. We conclude with several questions. The appendices
contain the linear certificates, the quartic calculation, and the coefficient formulas needed to verify the
support tables.

\section{Preliminaries}\label{sec:prelim}
In this section we recall the relation between systolic growth and lattices in a nilpotent Lie algebra.
We then introduce diagonal exponents along a flag and establish the bounds on subspace covolumes which will
be needed later. The terminology concerning rational structures follows Cornulier.

\subsection{Degrees and the rescaled norm}\label{subsec:rescalednorm}
Let $\g$ be a nilpotent Lie algebra over $\R$ of dimension $n$, with lower central series
$\g=\g^1\supset\g^2\supset\cdots$, where $\g^{k+1}=[\g,\g^k]$. A basis $b_1,\dots,b_n$ of $\g$ is \emph{adapted to the
lower central series} if, for each $i$, $b_i\in\g^{w_i}\setminus\g^{w_i+1}$ for some $w_i$, and for each $k$ the images of
the $b_i$ with $w_i=k$ form a basis of $\g^k/\g^{k+1}$. We call $w_i$ the \emph{degree} of $b_i$. The homogeneous
dimension is $D=\sum_iw_i=\sum_kk\dim(\g^k/\g^{k+1})$. For $r\ge1$ put
\[
  \|v\|_r=\max_i|v_i|\,r^{-w_i}\qquad(v=\textstyle\sum_iv_ib_i).
\]
Two bases adapted to the lower central series give norms that are equivalent uniformly in $r\ge1$, because the change of
basis preserves the filtration $(\g^k)$.

\subsection{Rational structures and Lie lattices}
We use Cornulier's terminology \cite[Section~2.2]{Cor19}. A \emph{multiplicative $\Q$-structure} on $\g$, which we also
call a \emph{rational structure}, is a $\Q$-Lie subalgebra $\g_\Q$ with $\g_\Q\otimes_\Q\R=\g$ (Cornulier writes
$\mathfrak l$). A subspace $F$ is \emph{$\Q$-defined}, or \emph{rational}, for $\g_\Q$ if it is spanned by $F\cap\g_\Q$. It
is \emph{solid} if it is $\Q$-defined for every rational structure. Solid subspaces are ideals \cite[Cor.~2.6]{Cor19}. For
a lattice $\Gamma\subset G$, the $\Q$-span of $\log\Gamma$ is a rational structure \cite{Mal49}.

A \emph{Lie lattice} of $\g$ is a discrete cocompact additive subgroup $\Lambda\subset\g$ with
$[\Lambda,\Lambda]\subset\Lambda$. Then $\Q\otimes\Lambda$ is a rational structure, so every solid subspace is rational
for $\Q\otimes\Lambda$. We say that $\Lambda$ has \emph{$\|\cdot\|_r$-systole $\ge1$} if $\|v\|_r\ge1$ for all
$v\in\Lambda\setminus0$.

For non-decreasing functions $\phi,\psi:\R_{>0}\to\R_{>0}$ we write $\phi\preceq\psi$ if $\phi(r)\le C\psi(Cr)+C$ for some
$C$, and $\phi\simeq\psi$ if $\phi\preceq\psi\preceq\phi$. The symbols $\ll$, $\gg$ and $\asymp$ denote inequalities up to
positive multiplicative constants. It follows from \cite[Section~4]{Cor19}, as explained below, that
\begin{equation}\label{eq:algebraization}
  \sigma_G(r)\simeq\inf\{\covol(\Lambda)\;:\;\Lambda\subset\g\text{ a Lie lattice with $\|\cdot\|_r$-systole $\ge1$}\}.
\end{equation}
For a lattice $\Gamma\subset G$, let $\g_\Q$ be the $\Q$-span of $\log\Gamma$. Then the same holds for $\sigma_\Gamma$ if
$\Lambda$ runs over the Lie lattices contained in $\g_\Q$. Subgroups of finite index of $\Gamma$ are lattices of $G$, so
$\sigma_G\preceq\sigma_\Gamma$ \cite[Sections~1.6 and 3.3]{Cor19}.

In more detail, fix a decomposition $\g=\bigoplus_i\mathfrak v_i$ with $\g^k=\bigoplus_{i\ge k}\mathfrak v_i$ and norms on
the $\mathfrak v_i$, and let $|x|_{\mathrm{Gui}}=\max_i\|x_i\|^{1/i}$ be the Guivarc'h length. By Guivarc'h's estimates
\cite{Gui73} (see \cite[Section~2.1]{Cor19}), $|x|_{\mathrm{Gui}}$ is comparable to the word length of $\exp x$ for large
$x$. Cornulier defines the systolic growth of $\g$ with $|\cdot|_{\mathrm{Gui}}$ in place of the word length and Lie
lattices in place of lattices \cite[Def.~4.2]{Cor19}. For a rational structure $\g_\Q$ he uses the Lie lattices contained
in $\g_\Q$ \cite[Def.~4.4]{Cor19}. He proves that $G$ and $\g$ have equivalent systolic growth \cite[Prop.~4.3]{Cor19}, and
that for a lattice $\Gamma\subset\exp\g_\Q$ the systolic growth of $\Gamma$ is equivalent to that of $\g_\Q$
\cite[Prop.~4.5]{Cor19}. The comparison of lattices of $G$ with Lie lattices up to bounded index is
\cite[Lemma~4.1]{Cor19}, proved in \cite[App.~A]{Cor19}. In a basis adapted to the lower central series in which every
$b_j$ lies in some $\mathfrak v_i$, the condition $\|v\|_r\ge1$ is equivalent, up to constants, to
$|v|_{\mathrm{Gui}}\ge r$. This gives \eqref{eq:algebraization}.

The \emph{exponent} of a sequence of Lie lattices $\Lambda_N$ with $\|\cdot\|_N$-systole $\ge1$ is
$\lim\log_N\covol(\Lambda_N)-D$, when the limit exists. By \eqref{eq:algebraization}, upper bounds for such exponents bound
$\hup$. Since $\sigma_G$ is non-decreasing, it is enough to have the lattices for a sequence $N_k\to\infty$ with
$N_{k+1}/N_k\to1$. Lower bounds valid for all sequences bound $\hlow$.

\subsection{Diagonal exponents along a flag}
Fix a rational structure $\g_\Q$. When studying $\sigma_G$, we may choose any rational structure;
for $\sigma_\Gamma$, we take the $\Q$-span of $\log\Gamma$. Let $\Lambda_N$ be a sequence of Lie lattices in $\g$, and let $\mathcal F$ be a finite set of subspaces
that are rational for $\Q\otimes\Lambda_N$ for all $N$, so that $\Lambda_N\cap F$ is a lattice in $F$ for $F\in\mathcal F$.
This holds for rational subspaces if $\Lambda_N\subset\g_\Q$, and for solid subspaces in general. After passing to a
subsequence we may assume that for every $F\in\mathcal F$ the limit
\[
  V(F)=\lim_{N\to\infty}\log_N\covol(\Lambda_N\cap F)
\]
exists in $\R\cup\{\pm\infty\}$. Here $\covol(\Lambda\cap F)$ is computed for a fixed Euclidean structure on $F$. Another
choice changes $\log_N\covol(\Lambda_N\cap F)$ by $O(1/\log N)$, and does not change $V$.

A sequence of lattices $\Lambda_N\subset\g_\Q$ has \emph{height $N^{O(1)}$} if it has bases whose coordinates in a fixed
rational basis are rational numbers whose numerators and denominators have absolute values at most $N^{K_0}$,
for some $K_0$. For such sequences, every subsequential limit $V(F)$ is finite. Indeed, for rational $F$ the lattice $\Lambda_N\cap F$ has a basis of height $N^{O(1)}$
by Siegel's lemma \cite{BV83}. A common denominator for the coordinates of a basis of $\Lambda_N$
also clears the denominators of $\Lambda_N\cap F$. Thus
$N^{-O(1)}\le\covol(\Lambda_N\cap F)\le N^{O(1)}$. In proving the lower bounds, we shall consider Lie lattices with $\|\cdot\|_N$-systole $\ge1$
and covolume at most $N^{O(1)}$, together with the subspaces in the set $\mathcal S(\g)$ of Section~\ref{subsec:LP}. For these lattices and subspaces, $D(F)\le V(F)<\infty$ whenever $V(F)$ exists, by Lemma~\ref{lem:constructible}.

A \emph{complete rational flag} $\pi$ is a chain $\g=F_1\supset F_2\supset\cdots\supset F_{n+1}=0$ of rational subspaces
with $\dim F_t=n+1-t$. Every ordered rational basis $b_1,\dots,b_n$ with $F_t=\Span(b_t,\dots,b_n)$ is said to be
\emph{adapted} to $\pi$. When the $V(F_t)$ are finite, the \emph{diagonal exponents} of $(\Lambda_N)$ along $\pi$ are
\[
  d^\pi=(d_1,\dots,d_n),\qquad d_t=V(F_t)-V(F_{t+1}).
\]
Let $\Lambda$ be a Lie lattice such that every member of $\pi$ is rational for $\Q\otimes\Lambda$. Then $\Lambda$ has a
$\Z$-basis $f_1,\dots,f_n$ adapted to $\pi$, that is, $f_t\in\Lambda\cap F_t$ and $f_t$ generates
$(\Lambda\cap F_t)/(\Lambda\cap F_{t+1})$. This holds for every $\pi$ if $\Lambda\subset\g_\Q$, and for every $\Lambda$ if
all members of $\pi$ are solid. Write $f_t=\sum_{t'\ge t}\beta_{t't}b_{t'}$. The matrix $\beta$ is lower triangular in the
order of $\pi$, and
\begin{equation}\label{eq:diag}
  |\beta_{tt}|\asymp\frac{\covol(\Lambda\cap F_t)}{\covol(\Lambda\cap F_{t+1})},\qquad\text{so}\qquad
  \log_N|\beta_{tt}|\to d_t .
\end{equation}

\subsection{The structure tensor and the Borel subgroup}\label{subsec:tensor}
From now on $b$ denotes a rational basis adapted to $\pi$. When $\pi$ refines the lower central series, $b$ is also
adapted to the lower central series. Let $W$ be the affine space $\Hom(\wedge^2\Q^n,\Q^n)$ over $\Q$; for a ring
$R\supseteq\Z$ we write $W(R)=\Hom(\wedge^2R^n,R^n)$. Let $c\in W(\Q)$ be the structure tensor of $\g$ in the basis $b$, that
is, $[b_i,b_j]=\sum_kc_{ij}^kb_k$. The group $\mathrm{GL}_n$ acts on $W$ by change of basis. For a basis matrix $\beta$
(whose columns are the new basis vectors in $b$-coordinates) we write $\beta\cdot c$ for the structure tensor in the new
basis, so that $(\beta\cdot c)(x,y)=\beta^{-1}c(\beta x,\beta y)$. This is a right action:
$(\beta\beta')\cdot c=\beta'\cdot(\beta\cdot c)$. Let $B_\pi\subset\mathrm{GL}_n$ be the group of lower triangular matrices
in the order of $\pi$, which is the stabilizer of $\pi$. Write $B_\pi=T\ltimes U_\pi$, where $T$ is the diagonal torus and
$U_\pi$ the unipotent radical. For $\mu\in\Z^n$ let $\chi_\mu(\beta)=\prod_t\beta_{tt}^{\mu_t}$. Let
$\varepsilon_1,\dots,\varepsilon_n$ be the standard basis of $\Z^n$. The coordinate function $y\mapsto y^k_{ij}$ on $W$
has $T$-weight
\[
  \mu_{ijk}=\varepsilon_i+\varepsilon_j-\varepsilon_k ,
\]
that is, $(\tau\cdot y)_{ij}^k=\tau_i\tau_j\tau_k^{-1}y_{ij}^k$ for $\tau\in T$.

\begin{lemma}\label{lem:integral}
Let $\Lambda$ be a lattice with adapted basis $f$, and write $f=b\beta$ as above. Then $\Lambda$ is a Lie lattice if and
only if $\beta\cdot c\in W(\Z)$.
\end{lemma}
\begin{proof}
The tensor $\beta\cdot c$ is the structure tensor in the basis $f$. The group $\Lambda=\bigoplus\Z f_t$ is closed under
the bracket if and only if $[f_i,f_j]\in\bigoplus\Z f_k$ for all $i,j$.
\end{proof}

We may therefore express the integrality condition by requiring that $\beta\cdot c$ be an integral point
of $B_\pi\cdot c$. On the other hand, \eqref{eq:diag} shows that the diagonal exponents depend only on the
torus part of $\beta$. For $d\in\R^n$ put
\[
  s_{ijk}(d)=\langle\mu_{ijk},d\rangle=d_i+d_j-d_k
\]
The \emph{support} of a tensor $c'\in W$ is the set of triples $(i,j,k)$ with $c'^k_{ij}\ne0$.
Suppose that $d\in\Z^n$ satisfies $s_{ijk}(d)\ge0$ on the support of $c$, and that $c\in W(\Z)$.
The latter condition can be arranged by multiplying $b$ by a suitable positive integer. Then, for every integer $N\ge1$, the diagonal lattices $\bigoplus_t\Z N^{d_t}b_t$ are Lie lattices, and their
diagonal exponents along $\pi$ are $d$. For rational $d$ one replaces $N$ by a suitable power.

\begin{lemma}\label{lem:diag}
Let $b$ be a basis adapted to the lower central series, with degrees $w$ and rational structure constants, and let
$\g_\Q$ be its $\Q$-span. Let $d=w+e$ with $e\in\Q^n$ and $e\ge0$.
Suppose that $d_i+d_j\ge d_k$ whenever $c^k_{ij}\ne0$. Then $\sigma_G(r)\ll r^{D+\sum_te_t}$, and the same bound holds for $\sigma_\Gamma$ for every
lattice $\Gamma\subset\exp(\g_\Q)$.
\end{lemma}
\begin{proof}
Rescaling $b$ by positive rationals keeps it adapted to the lower central series, changes $\|\cdot\|_r$ only by
constants, and does not change the support of $c$. We may therefore assume that $c$ is integral. Let $L\ge1$ be an integer with
$Ld\in\Z^n$, and let $N=N_0^L$ with $N_0\in\Z_{>0}$. By the bracket inequalities and $d_t\ge w_t\ge1$, the lattice
$\Lambda=\bigoplus_t\Z N^{d_t}b_t$ is a Lie lattice in $\g_\Q$, of covolume $\asymp N^{\sum_td_t}=N^{D+\sum_te_t}$. For
$v=\sum_ta_tN^{d_t}b_t\ne0$ with $a_t\in\Z$ we have $\|v\|_N=\max_t|a_t|N^{e_t}\ge1$. Hence the infimum in
\eqref{eq:algebraization} is $\ll N^{D+\sum_te_t}$ for $N=N_0^L$. It is non-decreasing in $r$, and
$(N_0+1)^L/N_0^L\to1$, so the bound holds for all $r$. Now \eqref{eq:algebraization} gives
$\sigma_G(r)\ll r^{D+\sum_te_t}$. The lattices $\Lambda$ lie in $\g_\Q$, so the same argument applies to $\sigma_\Gamma$, by
\cite[Def.~4.4, Prop.~4.5]{Cor19}.
\end{proof}

\subsection{Solid subspaces and Minkowski's bound}\label{subsec:LP}
For a rational subspace $F$ put
\[
  D(F)=\sum_kk\dim\big((F\cap\g^k)/(F\cap\g^{k+1})\big).
\]

\begin{lemma}[Minkowski]\label{lem:minkowski}
Let $\Lambda_N$ be Lie lattices with $\|\cdot\|_N$-systole $\ge1$, and let $F$ be rational for every
$\Q\otimes\Lambda_N$. Then $\log_N\covol(\Lambda_N\cap F)\ge D(F)-O(1/\log N)$. In particular $V(F)\ge D(F)$.
\end{lemma}
\begin{proof}
The group $\Lambda_N\cap F$ is a lattice in $F$ with no nonzero vector in the box $\{\|v\|_N<1\}\cap F$. Compute in a basis
adapted to the lower central series that extends a basis of $F$ adapted to the filtration $(F\cap\g^k)$; by Section~\ref{subsec:rescalednorm} this changes the box only by constants. The box then has volume $\asymp N^{D(F)}$, and Minkowski's theorem
gives $\covol(\Lambda_N\cap F)\gg N^{D(F)}$.
\end{proof}

If $I$ and $J$ are solid ideals, then so are
\begin{equation}\label{eq:ops}
  I+J,\qquad I\cap J,\qquad [I,J],\qquad \{x\in\g:\ [x,I]\subset J\}.
\end{equation}
Indeed, for each rational structure these operations preserve $\Q$-defined subspaces. For the last one, this is because
it is the kernel of the map $x\mapsto(\operatorname{ad}x)|_I\bmod J$, which is defined over $\Q$. Let $\mathcal S(\g)$ be
the set of subspaces obtained from $0$ and $\g$ by finitely many of the operations \eqref{eq:ops}. Its members are solid
ideals, and they satisfy a finiteness property.

\begin{lemma}\label{lem:constructible}
Let $\Lambda_N$ be Lie lattices with $\|\cdot\|_N$-systole $\ge1$ and $\covol\Lambda_N\le N^{C}$, and let
$F\in\mathcal S(\g)$. Then $\Lambda_N\cap F$ contains $\dim F$ linearly independent vectors of Euclidean norm $\le N^{C'}$,
where $C'$ depends only on $C$, on $\g$ and $b$, and on the operations used to obtain $F$. In particular $D(F)\le V(F)<\infty$
along every subsequence for which $V(F)$ exists.
\end{lemma}
\begin{proof}
The nonzero vectors of $\Lambda_N$ have Euclidean norm $\ge1$, since
$\|v\|_N\le|v|$. Minkowski's second theorem, together with the covolume bound,
therefore bounds all successive minima by $N^{O(1)}$. Choose a lattice basis
$f_1,\dots,f_n$ of polynomially bounded norm, and let $g_N$ be its matrix in $b$.
Minkowski's first theorem gives $|\det g_N|\gg1$, so the cofactor formula bounds
$g_N^{-1}$ polynomially as well. Consequently the structure constants in the
basis $f$ are integers of size $N^{O(1)}$. All exponents here may depend on the
fixed data in the statement.

We use the basis $f$ to identify the integer coordinates with $\Lambda_N=\Z^n$. We shall prove by induction
on the construction of $F$ that every subspace occurring in this construction is spanned by integral columns
of polynomially bounded size. This holds for
$0$ and $\g$. Sums are represented by concatenating spanning columns, and
brackets are represented by bracketing pairs of such columns using the bounded
integral structure constants. If $I$ and $J$ have spanning matrices $A$ and $B$,
then $I\cap J$ is the image, under $(u,v)\mapsto Au$, of the kernel of
$(A\ -B)$. In fixed dimensions, Gaussian elimination and Cramer's rule give a
rational spanning set for this kernel with polynomially bounded numerators
and denominators. Clearing denominators gives bounded integral columns whose
images span $I\cap J$; this is also a standard consequence of Siegel's lemma
\cite{BV83}.

For the remaining operation, choose integral row vectors spanning the
annihilator of $J$ by applying the same kernel argument to $B^{\mathsf T}$.
If these rows are $\ell_a$ and integral columns $v_b$ span $I$, then
\[
 \{x:[x,I]\subset J\}
 =\{x:\ \ell_a([x,v_b])=0\ \text{for all }a,b\}.
\]
This is the kernel of an integer matrix of fixed size with polynomially
bounded entries, so it too has polynomially bounded integral spanning
columns. The induction involves only the prescribed finite sequence of
operations. Multiplying its final columns by $g_N$ gives $\dim F$ independent
vectors in $\Lambda_N\cap F$ of polynomially bounded Euclidean norm.
Their exterior product bounds the covolume of $\Lambda_N\cap F$ from above
by a polynomial. The lower bound is Lemma~\ref{lem:minkowski}, proving the
assertion about $V(F)$.
\end{proof}
\section{Lower bounds from semi-invariants}\label{sec:lower}

The purpose of this section is to prove the necessary condition in Theorem~\ref{thm:duality}(i).
The main observation is that a nonzero semi-invariant on the orbit depends on the basis matrix only through
its diagonal. When the transformed structure tensor is integral, this gives a uniform lower bound for the
absolute value of the semi-invariant. We formulate this observation in Theorem~\ref{thm:SI}. For later
calculations, Lemma~\ref{lem:verify} also gives a criterion for a polynomial on $W$ to restrict to a
semi-invariant on the orbit.

\subsection{Orbit closures and semi-invariants}\label{subsec:orbits}
Fix a complete rational flag $\pi$ with adapted rational basis $b$, and let $c\in W(\Q)$ be the structure tensor in
$b$. Let $Y^\circ_\pi=B_\pi\cdot c$, let $Y_\pi$ be its Zariski closure in $W$, and let $\nu:\widetilde Y_\pi\to Y_\pi$ be
the normalization. The orbit $Y^\circ_\pi$ is open and dense in $Y_\pi$. Since $Y^\circ_\pi$ is smooth, $\nu$ is an
isomorphism over $Y^\circ_\pi$, and the action of $B_\pi$ lifts to $\widetilde Y_\pi$. Thus $\widetilde Y_\pi$ is an affine
normal $B_\pi$-variety, and we regard $Y^\circ_\pi$ as its open $B_\pi$-orbit. Let $H_\pi\subset B_\pi$ be the stabilizer
of $c$, so that $Y^\circ_\pi\cong H_\pi\backslash B_\pi$.

Let $X$ be $\widetilde Y_\pi$ or a $B_\pi$-stable subvariety of $W$, such as $Y^\circ_\pi$. A regular function $g$ on $X$
is \emph{semi-invariant of weight} $\mu\in\Z^n$ if $g(\beta\cdot x)=\chi_\mu(\beta)g(x)$ for all $\beta\in B_\pi$ and
$x\in X$. For $X=\widetilde Y_\pi$ this is the notion used in Theorem~\ref{thm:duality}. Every character of $B_\pi$ is
trivial on $U_\pi$. Thus $g$ is semi-invariant of weight $\mu$ if and only if it is $U_\pi$-invariant and
$g(\tau\cdot x)=\chi_\mu(\tau)g(x)$ for all $\tau\in T$.

Let $\mathfrak X_\pi=\{\mu\in\Z^n:\ \chi_\mu(H_\pi)=1\}$. For $\mu\in\mathfrak X_\pi$, $f_\mu(\beta\cdot c)=\chi_\mu(\beta)$
defines a regular invertible function $f_\mu$ on $Y^\circ_\pi$ with $f_\mu(c)=1$, hence a rational function on
$\widetilde Y_\pi$. It is semi-invariant of weight $\mu$. Since $Y^\circ_\pi$ is a single orbit, every semi-invariant
function of weight $\mu$ on $Y^\circ_\pi$ is a constant multiple of $f_\mu$. Put
\[
  \mathfrak X^+_\pi=\{\mu\in\mathfrak X_\pi:\ f_\mu\in\Q[\widetilde Y_\pi]\},\qquad
  \CSI(\pi)=\{d\in\R^n:\ \langle\mu,d\rangle\ge0\ \ \forall\mu\in\mathfrak X^+_\pi\}.
\]
Thus $\mathfrak X^+_\pi$ is the weight monoid of $\widetilde Y_\pi$, and $\CSI(\pi)$ is its dual cone.
The weight monoid is unchanged after base change to $\overline\Q$. Indeed, a semi-invariant regular function on $\widetilde Y_\pi\otimes\overline\Q$ that does not
vanish at $c$ is a constant multiple of some $f_\mu$, and $\overline\Q[\widetilde Y_\pi]\cap\Q(\widetilde Y_\pi)=
\Q[\widetilde Y_\pi]$. Hence $\CSI(\pi)$ is the cone of Theorem~\ref{thm:duality}.

We also use polynomials on $W$ whose restrictions to $Y^\circ_\pi$ are semi-invariant. Let $f\in\Q[W]$ be a polynomial whose restriction
to $Y^\circ_\pi$ is semi-invariant of weight $\mu$, and suppose that $f(c)\neq0$. Then $\mu\in\mathfrak X_\pi$ and
$f=f(c)f_\mu$ on $Y^\circ_\pi$. As $f$ is regular on $Y_\pi$, it follows that $\mu\in\mathfrak X^+_\pi$.

\begin{definition}\label{def:coord}
We call $(i,j,k)$, with $i<j$, a \emph{$U_\pi$-invariant coordinate} if $c^k_{ij}\ne0$ and
$(u\cdot c)^k_{ij}=c^k_{ij}$ for every $u\in U_\pi$, that is, if for every basis $b'=bu$ with $u\in U_\pi$ the
coefficient of $b'_k$ in $[b'_i,b'_j]$ is $c^k_{ij}$.
\end{definition}

In this definition we require invariance only after restriction to $Y^\circ_\pi$; invariance on the whole
space $W$ is not needed. The following lemma shows, in particular, that this condition is independent of the
chosen adapted basis.

\begin{lemma}\label{lem:indep}
Let $\pi$ be a complete flag that is rational for two rational structures $\g_\Q$ and $\g'_\Q$, with structure tensors
$c$ and $c'$ in rational adapted bases. Then $Y^\circ_\pi$, $Y_\pi$, $\widetilde Y_\pi$, the monoid $\mathfrak X^+_\pi$ and
the cone $\CSI(\pi)$ are the same for $c$ and $c'$. So is the set of $U_\pi$-invariant coordinates.
\end{lemma}
\begin{proof}
Two real bases adapted to $\pi$ differ by an element of $B_\pi(\R)$, so $c'=\beta_0\cdot c$ with $\beta_0\in B_\pi(\R)$.
Thus $c'$ is a rational point of the $\Q$-variety $Y^\circ_\pi=B_\pi\cdot c$, and $B_\pi\cdot c'=Y^\circ_\pi$. The two
orbits, their closures and their normalizations therefore coincide. The stabilizers are conjugate by $\beta_0$, and
characters of $B_\pi$ are invariant under conjugation, so $\mathfrak X_\pi$ is the same. Let $f'_\mu$ be defined like
$f_\mu$ with base point $c'$, that is, $f'_\mu(\beta\cdot c')=\chi_\mu(\beta)$. Then $f'_\mu=f_\mu/f_\mu(c')$. Here
$f_\mu(c')\in\Q^\times$, since it is the value at a rational point of $Y^\circ_\pi$ of an invertible function defined over
$\Q$. It follows that $\mathfrak X^+_\pi$ and $\CSI(\pi)$ are the same.

Finally, $(i,j,k)$ is a $U_\pi$-invariant coordinate for $c$ if and only if $u\mapsto(u\cdot c)^k_{ij}$ is constant on
$U_\pi$ with nonzero value. Write $\beta_0=v\tau$ with $v\in U_\pi(\R)$ and $\tau\in T(\R)$. For $u\in U_\pi$ put
$u'=\tau u\tau^{-1}$. Then $\beta_0u=vu'\tau$, and hence
\[
  (u\cdot c')^k_{ij}=\big((vu'\tau)\cdot c\big)^k_{ij}=\chi_{\mu_{ijk}}(\tau)\,\big((vu')\cdot c\big)^k_{ij}.
\]
As $u$ runs over $U_\pi$, so does $vu'$. Hence the condition holds for $c'$ if and only if it holds for $c$.
\end{proof}

\begin{theorem}\label{thm:SI}
Let $\Lambda_N$ be a sequence of Lie lattices in $\g$ such that every member of $\pi$ is rational for
$\Q\otimes\Lambda_N$. This holds, for instance, if $\Lambda_N\subset\g_\Q$, or if all members of $\pi$ are solid. Suppose
that the limits $V(F_t)$ of Section~\ref{sec:prelim} exist and are finite, so that the diagonal exponents $d$ of
$(\Lambda_N)$ along $\pi$ are defined. Then $\langle\mu,d\rangle\ge0$ for every $\mu\in\mathfrak X^+_\pi$, that is,
$d\in\CSI(\pi)$.
\end{theorem}

Limits in $\R\cup\{\pm\infty\}$ exist after passing to a subsequence. They are finite, for example, if the members of $\pi$ lie in
$\mathcal S(\g)$ and the $\Lambda_N$ have $\|\cdot\|_N$-systole $\ge1$ and covolume $\le N^{O(1)}$
(Lemma~\ref{lem:constructible}).

\begin{proof}
For each $N$ let $b\beta_N$ be a basis of $\Lambda_N$ adapted to $\pi$, and put $c_N=\beta_N\cdot c$. By
Lemma~\ref{lem:integral}, $c_N\in W(\Z)\cap Y^\circ_\pi(\R)$. Let $\mu\in\mathfrak X^+_\pi$. Since $f_\mu$ is integral over
$\Q[Y_\pi]$, it satisfies an equation $f_\mu^m+a_1f_\mu^{m-1}+\dots+a_m=0$ with $a_i\in\Q[Y_\pi]$. Choose
$\tilde a_i\in\Q[W]$ restricting to $a_i$ on $Y_\pi$, and $M\in\Z_{>0}$ with $M^i\tilde a_i\in\Z[W]$ for all $i$. Then
$Mf_\mu(c_N)$ is a root of a monic polynomial with integer coefficients. It is also rational. Indeed, $c_N$ lies in
$W(\Q)$ and in the locally closed $\Q$-subvariety $Y^\circ_\pi$, so it is a rational point of $Y^\circ_\pi$, where $f_\mu$
is regular and defined over $\Q$. Therefore $Mf_\mu(c_N)\in\Z$. It is nonzero, because $f_\mu$ is invertible on $Y^\circ_\pi$,
so $|Mf_\mu(c_N)|\ge1$.

On the other hand, $f_\mu(\beta\cdot c)=\chi_\mu(\beta)$ is an identity of morphisms defined over $\Q$, so it holds for
real $\beta$. Moreover $|\chi_\mu(\beta_N)|=\prod_t|\beta_{N,tt}|^{\mu_t}$. Hence, by \eqref{eq:diag},
\[
  N^{\langle\mu,d\rangle+o(1)}=|\chi_\mu(\beta_N)|=|f_\mu(c_N)|\ge\frac1M,
\]
and letting $N\to\infty$ gives $\langle\mu,d\rangle\ge0$.
\end{proof}

\subsection{Verifying semi-invariants}

\begin{lemma}\label{lem:verify}
Let $f\in\Q[W]$ be a polynomial all of whose monomials have $T$-weight $\mu$. Then the restriction of $f$ to
$Y^\circ_\pi$ is semi-invariant of weight $\mu$ if and only if $f(u\cdot c)=f(c)$ holds identically in the entries
$u_{ij}$ $(i>j)$ of $u\in U_\pi$.
\end{lemma}
\begin{proof}
Every $\beta\in B_\pi$ can be written $\beta=u\tau$ with $u\in U_\pi$ and $\tau\in T$. By the weight condition,
$f(\tau\cdot x)=\chi_\mu(\tau)f(x)$ for all $x\in W$. Since the action is a right action, $\beta\cdot c=\tau\cdot(u\cdot c)$,
and hence $f(\beta\cdot c)=\chi_\mu(\beta)f(u\cdot c)$. Thus $f(\beta\cdot c)=\chi_\mu(\beta)f(c)$ for all $\beta$ if and
only if $f(u\cdot c)=f(c)$ for all $u$. The first of these conditions says that $f$ is semi-invariant on $Y^\circ_\pi$, because
$\beta'\cdot(\beta\cdot c)=(\beta\beta')\cdot c$.
\end{proof}
\section{The cone of diagonal exponents}\label{sec:duality}

Having proved the necessary condition in Theorem~\ref{thm:SI}, we now prove the remaining assertions of
Theorem~\ref{thm:duality}. We shall show that $\CSI(\pi)$ is rational polyhedral and that each of its rational
points can be realized as the diagonal exponents along $\pi$ of a family of Lie lattices in $\g_\Q$. We divide the proof into three steps. In Section~\ref{subsec:local}, we introduce local exponents by using
points over fields of Puiseux series. We then choose distinct primes of $\Q[s]$ with the required residue fields and apply the Chinese remainder
theorem to construct a family of Lie lattices over $\Q(s)$ realizing the sum of the local exponents
(Section~\ref{subsec:LG}). Finally, we use arcs meeting the $B_\pi$-stable prime divisors of $\widetilde Y_\pi$ transversally.
Their local exponents generate $\CSI(\pi)$ modulo its lineality space
(Section~\ref{subsec:proofA}). In Section~\ref{subsec:Qi} we use these results to show that the residue fields of the
primes cannot always be taken to be $\Q$.

We keep the conventions of Section~\ref{subsec:tensor}. Replacing $b$ by $bu$ with $u\in U_\pi(\Q)$ replaces $c$ by
$u\cdot c$ and each basis matrix $\beta$ by $u^{-1}\beta$. This does not change $Y^\circ_\pi$, $\mathfrak X^+_\pi$,
$\CSI(\pi)$ (Lemma~\ref{lem:indep}) or $\operatorname{diag}\beta$, so it does not affect the statements of this section.
We may therefore assume that a maximal torus $S_\pi$ of $H_\pi$ is contained in $T$. Indeed, by Grothendieck's theorem
$H_\pi^0$ contains a maximal torus $S$ defined over $\Q$ \cite[Thm.~18.2]{Bor91}. Since $S\cap U_\pi=1$, $S$ maps
isomorphically onto a subtorus of $T$ under $B_\pi\to B_\pi/U_\pi\cong T$; in particular it is $\Q$-split. Every member
of $\pi$ is $S$-stable, and is therefore spanned by rational $S$-eigenvectors. For each $t$ choose a rational
$S$-eigenvector $b'_t\in F_t\setminus F_{t+1}$. It exists because $F_t$ is the sum of its intersections with the
$S$-weight spaces and $F_{t+1}\neq F_t$. Normalize $b'_t$ to have $b_t$-coordinate $1$. Then $b'=bu$ with
$u\in U_\pi(\Q)$, and $u^{-1}Su\subset T$ is a maximal torus of the stabilizer of $u\cdot c$. The image of $H_\pi$ in
$B_\pi/U_\pi\cong T$ has identity component $S_\pi$. Indeed, $H_\pi^0$ is the semidirect product of $S_\pi$ and its
unipotent elements \cite[10.6]{Bor91}, and unipotent elements map to $1$ in the torus $T$. Therefore
\begin{equation}\label{eq:lineality}
  \mathfrak X_\pi\otimes\Q=X^*(T/S_\pi)_\Q,\qquad
  \mathfrak X_\pi^\perp=X_*(S_\pi)_\Q\subset\Q^n=X_*(T)_\Q .
\end{equation}
Here $X^*$ and $X_*$ denote the groups of characters and of cocharacters, and the subscript $\Q$ denotes $\otimes\Q$. We
identify $X^*(T)=\Z^n$ by $\mu\mapsto\chi_\mu$ and $X_*(T)=\Z^n$ by
$d\mapsto\big(x\mapsto\operatorname{diag}(x^{d_1},\dots,x^{d_n})\big)$, and $\perp$ refers to the standard pairing
$\langle\cdot,\cdot\rangle$.

\subsection{Local exponents}\label{subsec:local}
For a field $\kappa\supseteq\Q$ let $\K_\kappa=\bigcup_{e\ge1}\kappa((\varpi^{1/e}))$ be the field of Puiseux series with
coefficients in $\kappa$. Let $\val$ be the valuation of $\K_\kappa$ with $\val(\varpi)=1$, and let $\mathcal O_\kappa$
be its valuation ring. For $\kappa=\overline\Q$ the field $\K_{\overline\Q}$ is algebraically closed. For $\delta\in\Q^n$
we put $\varpi^\delta=\operatorname{diag}(\varpi^{\delta_1},\dots,\varpi^{\delta_n})\in T(\K_\kappa)$. For an affine
$\Q$-variety $X$, an \emph{arc} over $\kappa$ is a point of $X(\kappa[[\varpi]])$;
its generic point lies in $X(\kappa((\varpi)))$.
A point of $X(\mathcal O_\kappa)$ is defined over $\kappa[[\varpi^{1/e}]]$ for some $e\ge1$.
It becomes an arc after taking $\varpi^{1/e}$ as parameter. We use such points to allow rational valuations.

\begin{definition}\label{def:Dloc}
The set of \emph{local exponents along $\pi$ over $\kappa$} is
\[
  \Dloc(\pi;\kappa)=\{\delta\in\Q^n:\ \exists\,\beta\in B_\pi(\K_\kappa)\text{ with }
  \val(\beta_{tt})=\delta_t\ (1\le t\le n)\text{ and }\beta\cdot c\in W(\mathcal O_\kappa)\}.
\]
We put $\Dloc(\pi)=\Dloc(\pi;\overline\Q)$. If $\beta\in B_\pi(\K_\kappa)$ has these two properties, we say that $\beta$
\emph{realizes} $\delta$ over $\kappa$. A family of Lie lattices \emph{realizes} $d$ along $\pi$ if $d$ is its vector of
diagonal exponents along $\pi$.
\end{definition}

For $\beta\in B_\pi(\K_\kappa)$ write $\beta=u\tau$ with $\tau=\operatorname{diag}(\beta)$ and $u\in U_\pi(\K_\kappa)$.
Then $(\beta\cdot c)_{ij}^k=\tau_i\tau_j\tau_k^{-1}(u\cdot c)_{ij}^k$. If $\val(\tau_t)=\delta_t$ for all $t$, then
$\tau=\varpi^\delta\vartheta$ with $\vartheta\in T(\mathcal O_\kappa)$, and $\vartheta$ preserves $W(\mathcal O_\kappa)$.
Consequently $\delta\in\Dloc(\pi;\kappa)$ if and only if there is $u\in U_\pi(\K_\kappa)$ with
\begin{equation}\label{eq:localcond}
  \val\,(u\cdot c)_{ij}^k\ \ge\ -s_{ijk}(\delta)\qquad\text{for all }(i,j,k).
\end{equation}
The coordinates of $u\cdot c$ are polynomials with rational coefficients in the entries of $u$ below the diagonal.
Fix an integer $q\ge1$ bounding their total degrees. We will use the following estimate for a valuation trivial on
$\Q$. If two tuples $\xi,\eta$ have all coordinates of valuation at least $-A$, with $A\ge0$, and
$\val(\xi_j-\eta_j)\ge M$ for every $j$, then every polynomial $P$ of degree at most $q$ with rational coefficients satisfies
\begin{equation}\label{eq:polyvaluation}
  \val\big(P(\xi)-P(\eta)\big)\ge M-(q-1)A.
\end{equation}
Indeed, the difference of two evaluations of a monomial of degree $r\ge1$ is a sum of terms, each containing
one coordinate difference and $r-1$ factors of valuation at least $-A$; constant terms cancel.
For a fixed $u$, choose $A$ bounding the pole orders of its entries. Truncating each entry with error of
valuation at least a sufficiently large $M\ge0$ keeps all entries of valuation at least $-A$ and preserves
\eqref{eq:localcond} by \eqref{eq:polyvaluation}. A common substitution $\varpi\mapsto\varpi^e$ clears the finitely
many fractional exponents and the denominators of $\delta$, giving the following reformulation.

\begin{lemma}\label{lem:Dloc}
\begin{enumerate}[label=\textup{(\alph*)}]
\item $\delta\in\Dloc(\pi;\kappa)$ if and only if there are $e\ge1$ with $e\delta\in\Z^n$ and
$u\in U_\pi(\kappa[\varpi,\varpi^{-1}])$ such that $\val(u\cdot c)_{ij}^k\ge-e\,s_{ijk}(\delta)$ for all $(i,j,k)$. In
particular every element of $\Dloc(\pi)$ lies in $\Dloc(\pi;\kappa)$ for some number field $\kappa$.
\item $\Dloc(\pi;\kappa)$ is stable under multiplication by positive rationals and under translation by
$X_*(S_\pi)_\Q$.
\item $\Dloc(\pi;\kappa)\subseteq\CSI(\pi)$.
\end{enumerate}
\end{lemma}
\begin{proof}
Part (a) was shown above. For the scaling in (b), replace $\varpi$ by $\varpi^{\lambda}$, $\lambda\in\Q_{>0}$. For the
translation, let $\zeta\in X_*(S_\pi)_\Q$. Then $\varpi^\zeta\in S_\pi(\K_\kappa)$ fixes $c$, so
$(\varpi^\zeta\beta)\cdot c=\beta\cdot c$, while $\val\operatorname{diag}(\varpi^\zeta\beta)=\zeta+\delta$.

For (c), let $\beta$ realize $\delta$ over $\kappa$, put
$x=\beta\cdot c\in Y_\pi(\mathcal O_\kappa)\cap Y^\circ_\pi(\K_\kappa)$, and let $\mu\in\mathfrak X^+_\pi$. Since $f_\mu$
is integral over $\Q[Y_\pi]$, the value $f_\mu(x)$ is integral over $\mathcal O_\kappa$, and hence lies in
$\mathcal O_\kappa$. As $f_\mu(x)=\chi_\mu(\beta)$, we get $\langle\mu,\delta\rangle=\val\chi_\mu(\beta)\ge0$.
\end{proof}

\subsection{Sums of local exponents}\label{subsec:LG}
We identify the primes of $\Q[s]$, that is, its monic irreducible polynomials, with the finite places of $\Q(s)$. By a
\emph{family over $\Q(s)$} we mean the bases $b\beta(s)$, for some $\beta\in B_\pi(\Q(s))$ and the integers $s$ at which
$\beta(s)$ is defined and invertible. Sums of local exponents, possibly over different fields, are realized by families
of Lie lattices over $\Q(s)$.

\begin{proposition}\label{prop:LG}
Let $\delta^{(1)},\dots,\delta^{(R)}\in\Dloc(\pi)$ and $d=\sum_{\ell}\delta^{(\ell)}$. Then there are an integer $L\ge1$,
a matrix $\beta\in B_\pi(\Q(s))$ and $M_0\in\Z_{>0}$ with the following properties. For all sufficiently large integers
$s$, the basis $M_0\,b\beta(s)$ spans a Lie lattice $\Lambda_s\subset\g_\Q$, and $|\beta_{tt}(s)|\asymp s^{Ld_t}$ for
every $t$. In particular $(\Lambda_s)$ has height $N^{O(1)}$ and diagonal exponents $d$ along $\pi$ with respect to
$N=s^L$. If moreover $\delta^{(\ell)}\in\Dloc(\pi;\kappa_\ell)$ for number fields $\kappa_\ell$, then $\beta$ can be
chosen so that $\val_P\operatorname{diag}\beta=0$ for every prime $P$ of $\Q[s]$ other than distinct primes
$P_1,\dots,P_R$ with $\Q[s]/(P_\ell)\cong\kappa_\ell$.
\end{proposition}

\begin{proof}
We shall construct $\beta$ in the form $u\tau$. The diagonal entries of $\tau$ will be products of powers of
distinct primes $P_\ell$, and we shall choose $u\in U_\pi(\Q(s))$ to approximate a prescribed local solution
$u_\ell$ at each $P_\ell$. By Lemma~\ref{lem:Dloc}(a), for each $\ell$
there are a number field $\kappa_\ell=\Q(\theta_\ell)$ (the given one in the last assertion), an integer $e_\ell\ge1$ with
$e_\ell\delta^{(\ell)}\in\Z^n$, and $u_\ell\in U_\pi(\kappa_\ell[\varpi,\varpi^{-1}])$ such that
$\val(u_\ell\cdot c)_{ij}^k\ge-e_\ell s_{ijk}(\delta^{(\ell)})$ for all $(i,j,k)$. Fix an integer $A\ge0$ with
$\val\ge-A$ for all entries of all $u_\ell$.

We first choose the primes. Put $n_\ell=[\kappa_\ell:\Q]$. Let $P_\ell\in\Q[s]$ be the minimal polynomial of $\theta_\ell+a_\ell$,
with $a_\ell\in\Q$ chosen so that the $P_\ell$ are pairwise distinct. Then $\deg P_\ell=n_\ell$ and
$\Q[s]/(P_\ell)\cong\kappa_\ell$. Let $\widehat{\mathcal O}_\ell$ be the completion of $\Q[s]$ at $P_\ell$. It is a
complete discrete valuation ring with uniformizer $P_\ell$ and residue field $\kappa_\ell$. By Hensel's lemma $\kappa_\ell$
embeds into $\widehat{\mathcal O}_\ell$, and we obtain a ring homomorphism
\[
  \iota_\ell:\kappa_\ell[\varpi,\varpi^{-1}]\to\widehat{\mathcal O}_\ell[P_\ell^{-1}],\qquad \varpi\mapsto P_\ell.
\]
It preserves valuations, because nonzero elements of $\kappa_\ell$ map to units.

We next construct the diagonal part. Let $E=\operatorname{lcm}_\ell(n_\ell e_\ell)$ and $m_\ell=E/n_\ell$, so that $e_\ell\mid m_\ell$ and
the exponents below are integers. Put
\[
  \tau_t(s)=\prod_\ell P_\ell(s)^{m_\ell\delta^{(\ell)}_t}\in\Q(s)^\times .
\]
Then $\val_{P_\ell}\tau_t=m_\ell\delta^{(\ell)}_t$, and $\tau_t$ is a unit at every other prime of $\Q[s]$. Since the
$P_\ell$ are monic, $|\tau_t(s)|\asymp s^{\sum_\ell m_\ell n_\ell\delta^{(\ell)}_t}=s^{E\,d_t}$ for large $s$. Set $L=E$.

To construct the unipotent part, we proceed as follows. Replacing $\varpi$ by $\varpi^{m_\ell/e_\ell}$ in $u_\ell$, we may assume that
$\val(u_\ell\cdot c)_{ij}^k\ge-m_\ell s_{ijk}(\delta^{(\ell)})$ for all $(i,j,k)$, and that the entries of $u_\ell$ have
poles of order at most $A'=\max_\ell Am_\ell/e_\ell$. With $q$ as in Section~\ref{subsec:local}, choose an integer
\[
  M\ge(q-1)A'+\max_{\ell,i,j,k}\max\big(0,-m_\ell s_{ijk}(\delta^{(\ell)})\big).
\]
For $k=M+A'>0$ the natural map $\Q[s]/(P_\ell^k)\to\widehat{\mathcal O}_\ell/P_\ell^k\widehat{\mathcal O}_\ell$ is an isomorphism; thus the truncated target has a polynomial representative. For $k=0$ there is no constraint. Apply the Chinese remainder theorem in $\Q[s]$, entry by entry below the diagonal, to the congruences
$y\equiv\iota_\ell(u_\ell)\prod_{\ell'}P_{\ell'}^{A'}\pmod{P_\ell^{M+A'}}$. Dividing by $\prod_{\ell'}P_{\ell'}^{A'}$, we
obtain $u\in U_\pi(\Q[s,\prod_\ell P_\ell^{-1}])$ with
\[
  u\equiv\iota_\ell(u_\ell)\pmod{P_\ell^{M}\widehat{\mathcal O}_\ell}\qquad\text{for every }\ell .
\]

We now verify the integrality of the resulting structure tensor. Let $\beta=u\tau\in B_\pi(\Q(s))$ and $c'=\beta\cdot c$. At $P_\ell$, both $u$ and
$\iota_\ell(u_\ell)$ have entries of valuation at least $-A'$, since their difference has valuation at least $M\ge0$.
By \eqref{eq:polyvaluation}, the coordinates of $u\cdot c$ differ from those of $\iota_\ell(u_\ell\cdot c)$
by elements of valuation at least $M-(q-1)A'$. Multiplying by $\tau_i\tau_j\tau_k^{-1}$ gives
\[
  \val_{P_\ell}c'^k_{ij}\ge
  \min\big(0,\,M-(q-1)A'+m_\ell s_{ijk}(\delta^{(\ell)})\big)\ge0
\]
by the choice of $M$. At every other prime of $\Q[s]$, $\tau$ is a unit and $u$ is integral. Thus
$c'\in W(\Q[s])$. Let $M_0\in\Z_{>0}$ clear the denominators of the coefficients of the coordinates of $c'$, which are
polynomials in $s$. For integers $s$ with $\prod_\ell P_\ell(s)\neq0$ put
\[
  \Lambda_s=\bigoplus_t\Z M_0f_t(s),\qquad f(s)=b\,\beta(s).
\]
The structure constants of $\Lambda_s$ in the basis $M_0f(s)$ are $M_0c'(s)\in W(\Z)$. So $\Lambda_s$ is a Lie lattice
in $\g_\Q$. The basis is adapted to $\pi$, and $|\beta_{tt}(s)|=|\tau_t(s)|\asymp s^{Ld_t}=N^{d_t}$. By \eqref{eq:diag},
the diagonal exponents are $d$. The entries of $M_0\beta(s)$ are rational functions of $s$ with rational coefficients, so
$(\Lambda_s)$ has height $N^{O(1)}$. Finally, $\operatorname{diag}\beta=\tau$, so $\val_P\operatorname{diag}\beta=0$ for
every prime $P$ of $\Q[s]$ other than $P_1,\dots,P_R$.
\end{proof}

Conversely, the diagonal exponents of a family over $\Q(s)$ are a weighted sum of local exponents at the primes of
$\Q[s]$.

\begin{lemma}[Product formula]\label{lem:product}
Let $\beta(s)\in B_\pi(\Q(s))$ with $\beta(s)\cdot c\in W(\Q[s])$. For a prime $P$ of $\Q[s]$ put
$\delta_P=\val_P\operatorname{diag}\beta$. Then $\delta_P\in\Dloc(\pi;\Q[s]/(P))$, and $\delta_P=0$ for all but finitely
many $P$. For the integers $s$ at which $\beta(s)$ is defined and invertible, the lattices spanned by $b\beta(s)$ have
diagonal exponents $\sum_P\deg(P)\,\delta_P$ along $\pi$ with respect to $N=s$, defined as in Section~\ref{sec:prelim}.
\end{lemma}
\begin{proof}
Let $\kappa_P=\Q[s]/(P)$. By Hensel's lemma, $\kappa_P$ embeds into the completion $\widehat{\mathcal O}_P$ of $\Q[s]$ at
$P$, compatibly with the residue map, and expansion in powers of $P$ gives an isomorphism
$\kappa_P[[\varpi]]\to\widehat{\mathcal O}_P$, $\varpi\mapsto P$. In this way $\Q(s)$ embeds into $\K_{\kappa_P}$. Under this
embedding $\beta\cdot c\in W(\kappa_P[[\varpi]])$ and $\val\operatorname{diag}\beta=\delta_P$. Thus
$\delta_P\in\Dloc(\pi;\kappa_P)$. The bases are adapted to $\pi$, and $\log_s|\beta_{tt}(s)|\to\deg\beta_{tt}$, where
$\deg(g_1/g_2)=\deg g_1-\deg g_2$. By the product formula for $\Q(s)$, this equals $\sum_P\deg(P)\val_P\beta_{tt}$. The
last assertion now follows from \eqref{eq:diag}.
\end{proof}

\subsection{\texorpdfstring{Proof of Theorem~\ref{thm:duality}}{Proof of the cone theorem}}\label{subsec:proofA}
The boundary $\widetilde Y_\pi\setminus Y^\circ_\pi$ is closed and $B_\pi$-stable, and so is its base change to
$\overline\Q$. Since $B_\pi$ is connected, every irreducible component of this base change is $B_\pi$-stable. Let
$D_1,\dots,D_m$ be the components of codimension one. A $B_\pi$-stable prime divisor cannot meet $Y^\circ_\pi$, so
$D_1,\dots,D_m$ are all the $B_\pi$-stable prime divisors of $\widetilde Y_\pi\otimes\overline\Q$. For
$\mu\in\mathfrak X_\pi$ put
\[
  v_i(\mu)=\operatorname{ord}_{D_i}(f_\mu)\in\Z .
\]
Since $f_{\mu+\mu'}=f_\mu f_{\mu'}$, each $v_i$ is a homomorphism $\mathfrak X_\pi\to\Z$. Using \eqref{eq:lineality} we
regard $v_i$ as an element of $\Hom(\mathfrak X_\pi,\Q)=\Q^n/X_*(S_\pi)_\Q$.

\begin{proposition}\label{prop:divisors}
$\mathfrak X^+_\pi=\{\mu\in\mathfrak X_\pi:\ v_i(\mu)\ge0\ \text{for }i=1,\dots,m\}$. Consequently:
\begin{enumerate}[label=\textup{(\alph*)}]
\item $\mathfrak X^+_\pi$ is finitely generated and saturated in $\mathfrak X_\pi$;
\item $\CSI(\pi)=\{d\in\R^n:\ d+X_*(S_\pi)_\R\in\operatorname{cone}(v_1,\dots,v_m)\}$, where $\operatorname{cone}$
denotes the set of non-negative real combinations; this is a rational polyhedral cone with lineality space
$X_*(S_\pi)_\R$;
\item every finite generating set of $\mathfrak X^+_\pi$, for example a Hilbert basis, cuts out $\CSI(\pi)$: we have
$d\in\CSI(\pi)$ if and only if $\langle\mu,d\rangle\ge0$ for all $\mu$ in the set.
\end{enumerate}
\end{proposition}
\begin{proof}
The function $f_\mu$ is regular and invertible on $Y^\circ_\pi$, hence its divisor is supported on
$D_1\cup\dots\cup D_m$. Since $\widetilde Y_\pi$ is normal, its local rings at the prime divisors are discrete valuation
rings \cite[Tag~00PD]{Stacks}, and its coordinate ring is the intersection of these local rings \cite[Tag~031T]{Stacks}.
Thus a rational function on $\widetilde Y_\pi$ is regular if and only if its order along every prime divisor is
non-negative. This remains true after base change to $\overline\Q$, since normality is preserved by separable base change
and $\overline\Q[\widetilde Y_\pi]\cap\Q(\widetilde Y_\pi)=\Q[\widetilde Y_\pi]$. This proves the displayed equality.

Part (a) follows from Gordan's lemma. By Farkas' lemma applied to the cone $\{\mu:\ v_i(\mu)\ge0\}$, $\CSI(\pi)$ is the
preimage of $\operatorname{cone}(v_1,\dots,v_m)$. The cone $\operatorname{cone}(v_1,\dots,v_m)$ contains no line. Indeed,
the ideal of $D_i$ in $\overline\Q[\widetilde Y_\pi]$ is a nonzero $B_\pi$-stable subspace on which $B_\pi$ acts locally
finitely, so by the Lie--Kolchin theorem it contains a $B_\pi$-eigenvector $g_i\neq0$. Then $g_i(c)\neq0$, for otherwise
$g_i$ would vanish on the dense orbit. Hence $g_i$ is a multiple of $f_{\mu_i}$ with $\mu_i\in\mathfrak X^+_\pi$ and
$v_i(\mu_i)>0$, and $\sum_i\mu_i$ is positive on every $v_j$. This proves (b), and (c) follows from (a).
\end{proof}

For spherical varieties, weight monoids are described by $B$-stable prime divisors in the same way and by the same
argument \cite[Ch.~3, Sections~13, 14 and~17, and Ch.~5]{Tim11}.

\begin{proposition}\label{prop:arcs}
For each $i$ there is $\delta_{D_i}\in\Dloc(\pi)$ with $\langle\mu,\delta_{D_i}\rangle=v_i(\mu)$ for all
$\mu\in\mathfrak X_\pi$.
\end{proposition}
\begin{proof}
We shall obtain the required local exponent from an arc transverse to $D_i$ at a smooth point.
Thus a local equation of $D_i$ will have valuation $1$ along this arc. Normality in characteristic zero gives a nonempty open subset of $D_i$ where both the ambient
variety and $D_i$ are smooth. Choose a geometric point in this subset that lies on no other irreducible component
of the boundary. Take a number field $\kappa$ over which both this point and $D_i$ are defined, and put
$X_\kappa=\widetilde Y_\pi\otimes_\Q\kappa$. Denote the resulting $\kappa$-rational point by $p$ and the descended
divisor again by $D_i$. Choose a local equation $z$ of $D_i$ in the regular local ring
$\mathcal O_{X_\kappa,p}$ and complete it to a regular system of parameters $z=z_1,z_2,\dots,z_r$,
where $r=\dim X_\kappa$.

Since $p$ is $\kappa$-rational and $X_\kappa$ is smooth at $p$, these parameters give an isomorphism of complete
$\kappa$-algebras $\widehat{\mathcal O}_{X_\kappa,p}\cong\kappa[[z_1,\dots,z_r]]$.
The homomorphism to $\kappa[[\varpi]]$ given by $z_1\mapsto\varpi$ and $z_j\mapsto0$ for $j\ge2$ defines an arc
$\gamma\in\widetilde Y_\pi(\kappa[[\varpi]])$ with $\gamma(0)=p$ and $z(\gamma)=\varpi$.
Its generic point factors through $\operatorname{Spec}\mathcal O_{X_\kappa,p}$ and avoids $D_i$; the other boundary
components do not meet this local scheme. Thus the generic point $\gamma_\eta$ lies in $Y^\circ_\pi$.
For $\mu\in\mathfrak X_\pi$, the divisor of $f_\mu$ on this local scheme is $v_i(\mu)D_i$.
The regular local ring is factorial, so $f_\mu=z^{v_i(\mu)}a$ with
$a\in\mathcal O_{X_\kappa,p}^\times$. Consequently $\val f_\mu(\gamma_\eta)=v_i(\mu)$.

The orbit map $B_\pi\to Y^\circ_\pi$ is surjective, and $\K_{\overline\Q}$ is algebraically closed. Therefore the fiber
over the $\K_{\overline\Q}$-point $\gamma_\eta$ has a $\K_{\overline\Q}$-point $\beta$, that is,
$\beta\cdot c=\nu(\gamma_\eta)$. Put $\delta_{D_i}=\val\operatorname{diag}(\beta)$. Then
\[
  \langle\mu,\delta_{D_i}\rangle=\val\chi_\mu(\beta)=\val f_\mu(\gamma_\eta)=v_i(\mu).
\]
The coordinates of $W$ are regular functions on $\widetilde Y_\pi$ and $\gamma$ is a $\kappa[[\varpi]]$-point, so
$\beta\cdot c\in W(\kappa[[\varpi]])\subset W(\mathcal O_{\overline\Q})$. Thus $\delta_{D_i}\in\Dloc(\pi)$.

It remains to explain why this local exponent may be taken over a number field. Write $\beta=u\tau$ as in
Section~\ref{subsec:local}. We first truncate the entries of $u$ to the finite precision required by
Lemma~\ref{lem:Dloc}(a). The polynomial estimate
\eqref{eq:polyvaluation} ensures that this preserves all integrality
inequalities. After a common ramification clears the fractional powers,
only finitely many algebraic coefficients remain. They generate a number
field over which the truncated local solution is defined. This argument
requires no assertion that the coefficients of the entire lifted Puiseux
series lie in one number field.
\end{proof}

\begin{proof}[Proof of Theorem~\ref{thm:duality}]
Part (i) is Theorem~\ref{thm:SI}, and part (ii) is Proposition~\ref{prop:divisors}. For (iii), let
$d\in\CSI(\pi)\cap\Q^n$. By Proposition~\ref{prop:divisors}(b) there are $\lambda_i\in\Q_{\ge0}$ with
$d\equiv\sum_i\lambda_iv_i\pmod{X_*(S_\pi)_\Q}$. By Proposition~\ref{prop:arcs}, $d=\sum_i\lambda_i\delta_{D_i}+\zeta$
with $\zeta\in X_*(S_\pi)_\Q$. We may assume that $\lambda_i>0$ for all $i$, omitting the other terms. If no term
remains, for instance if $m=0$, then $d=\zeta\in\Dloc(\pi)$ by Lemma~\ref{lem:Dloc}(b), since $0$ is realized by
$\beta=1$. Otherwise, by Lemma~\ref{lem:Dloc}(b), the vectors $\lambda_1\delta_{D_1}+\zeta$ and $\lambda_i\delta_{D_i}$
$(i\ge2)$ lie in $\Dloc(\pi)$. In either case $d$ is a finite sum of elements of $\Dloc(\pi)$. By
Proposition~\ref{prop:LG}, it is realized by a family of Lie lattices in $\g_\Q$, of height $N^{O(1)}$. Together with
Lemma~\ref{lem:Dloc}(c), the argument also shows that $\CSI(\pi)\cap\Q^n$ is the set of finite sums of elements of
$\Dloc(\pi)$.
\end{proof}
\section{Upper bounds}\label{sec:upper}

In this section we prove the upper bound for systolic growth. Theorem~\ref{thm:duality}(iii) gives lattices
with prescribed diagonal exponents, but does not by itself control their shortest vectors. We overcome this
difficulty by moving the lattices by automorphisms. Theorem~\ref{thm:R} shows that a uniform lower bound for
the systole follows from covolume bounds on invariant subspaces. Its proof uses quantitative nondivergence.
We then express the required covolume bounds as linear inequalities on the diagonal exponents in
Theorem~\ref{thm:F}.

Throughout, $b$ is a rational basis adapted to the lower central series, and $\|\cdot\|_r$ is the norm of
Section~\ref{sec:prelim} in this basis. We write $r^{-w}$ for the diagonal map $b_t\mapsto r^{-w_t}b_t$, so that
$\|v\|_r=|r^{-w}v|_\infty$, where $|\cdot|_\infty$ is the sup norm of the coordinates in $b$. For a lattice $\Theta$ in a
subspace, $\|\Theta\|$ denotes the norm of the wedge product of a basis of $\Theta$. Here $\wedge^k\g$ carries the sup
norm in the basis $b_J=b_{j_1}\wedge\dots\wedge b_{j_k}$, $J=\{j_1<\dots<j_k\}$. Up to constants depending only on $n$,
$\|\Theta\|$ is the covolume of $\Theta$ for the Euclidean structure in which $b$ is orthonormal.

\subsection{Reduction to invariant subspaces}
Let $U\subset\Aut(\g)$ be a unipotent subgroup defined over $\Q$. For example, $U$ can be the unipotent radical of
$\Aut(\g)$, or the unipotent $\Q$-subgroup with Lie algebra $\n$, for a rational Lie algebra $\n$ of nilpotent
derivations.

\begin{lemma}\label{lem:uniformcoeff}
Fix a rational basis $X_1,\dots,X_m$ of $\Lie(U)$, with $m\ge1$, and lattices
$\Lambda^\circ_N\subset\g_\Q$ of height $N^{O(1)}$. There are constants $c_1>0$ and $K_1\ge0$, independent of
$N$, of $1\le k\le n$, and of the subgroup $\Theta\subset\Lambda^\circ_N$ of rank $k$, with the following property.
If $\omega_\Theta$ is the exterior product of a basis of $\Theta$ and
\[
  \Big(\bigwedge\nolimits^k\exp(\textstyle\sum_t\theta_tX_t)\Big)\omega_\Theta
  =\sum_\alpha z_\alpha\theta^\alpha,
\]
then every nonzero coefficient satisfies
\[
  \big\|\big(\bigwedge\nolimits^k N^{-w}\big)z_\alpha\big\|\ge c_1N^{-K_1}.
\]
The constants may depend on the height bound, the fixed bases, $U$ and the degrees $w$.
\end{lemma}
\begin{proof}
Choose a basis matrix $g_N$ for $\Lambda^\circ_N$ whose entries have numerators and denominators at most
$N^{K_0}$. Let $D_N$ be the least common multiple of its entry denominators. Then
$D_N\le N^{n^2K_0}$ and $D_Ng_N$ has integral entries. Hence the coordinates of $\omega_\Theta$ belong to
$D_N^{-k}\Z$, regardless of the size of the integer coordinates of a basis of $\Theta$ in $\Lambda^\circ_N$.

For each $k$, the operator $\bigwedge^k\exp(\sum_t\theta_tX_t)$ is a polynomial in $\theta$ with fixed rational
matrix coefficients. Choose a positive integer $q_k$ clearing their denominators. Then every $z_\alpha$ has
coordinates in $(q_kD_N^k)^{-1}\Z$. If $z_\alpha\ne0$, some coordinate indexed by a $k$-tuple $J$ has absolute value
at least $(q_kD_N^k)^{-1}$. Writing $w_J=\sum_{j\in J}w_j$, we obtain
\[
  \big\|\big(\bigwedge\nolimits^k N^{-w}\big)z_\alpha\big\|
  \ge q_k^{-1}N^{-kn^2K_0-\max_{|J|=k}w_J}.
\]
Taking the minimum of $q_k^{-1}$ and the maximum of the exponents over the finitely many ranks proves the claim.
\end{proof}

\begin{theorem}\label{thm:R}
Let $\Lambda^\circ_N\subset\g_\Q$ be Lie lattices of height $N^{O(1)}$. Suppose there is $c_0>0$ such that
\[
  \|N^{-w}(\Lambda^\circ_N\cap E)\|\ge c_0
\]
for every $U$-invariant subspace $E\neq0$ that is rational for $\Q\otimes\Lambda^\circ_N$. Then there are
$\varepsilon>0$, independent of $N$, and $a_N\in U(\R)$ such that $\Lambda_N=a_N\Lambda^\circ_N$ is a Lie lattice of $\g$
with $\covol\Lambda_N=\covol\Lambda^\circ_N$ and $\|v\|_N\ge\varepsilon$ for all $v\in\Lambda_N\setminus0$.

Conversely, if $\Lambda$ is a Lie lattice with $\|\cdot\|_N$-systole $\ge1$, then $\|N^{-w}(\Lambda\cap E)\|\gg1$ for
\emph{every} subspace $E$ that is rational for $\Q\otimes\Lambda$.
\end{theorem}

\begin{proof}
If $U=\{1\}$, the hypothesis for lines gives the systole bound, so take $a_N=1$.
Assume $m=\dim U\ge1$. We verify the hypotheses of \cite[Thm.~5.2]{KM98}
on a ball whose radius grows with $N$. We use its formulation for maps
into $\mathrm{GL}_n(\R)$, which does not require a determinant-one
normalization. The conditions below are checked for every nonzero
primitive subgroup, including those of rank $n$.

Let $X_1,\dots,X_m$ be a basis of $\Lie(U)(\Q)$, write $\theta X=\sum_t\theta_tX_t$, and put
$\phi(\theta)=N^{-w}\exp(\theta X)$ for $\theta\in\R^m$. Since $\exp(\theta X)\in\Aut(\g)$, each
$\exp(\theta X)\Lambda^\circ_N$ is a Lie lattice with the covolume of $\Lambda^\circ_N$. Let $B=B(0,R)\subset\R^m$ be the
Euclidean ball of radius $R=N^{K}$, and $\widetilde B=B(0,3^nR)$, where $n=\dim\g$.

We first verify the good-function condition. Let $\Theta\subset\Lambda^\circ_N$ be a primitive subgroup of rank $k$, that is,
$\Theta=\Lambda^\circ_N\cap\R\Theta$. Since $\theta X$ is nilpotent, $\exp(\theta X)$ is a polynomial in $\theta$ of
degree $\le n-1$. So the function $\psi_\Theta(\theta)=\|\phi(\theta)\Theta\|$ is the maximum of the absolute values of
polynomials of degree $\le l=k(n-1)$ in $m$ variables. To choose the constants uniformly in the rank, put
\[
 l_*=n(n-1),\qquad C=C_{m,l_*},\qquad \alpha=\frac{1}{ml_*}.
\]
Every coordinate polynomial arising from any exterior power has degree at most $l_*$ and is therefore
$(C,\alpha)$-good on $\R^m$ \cite[Lemma~3.2]{BKM01}. The maximum of their absolute values is also
$(C,\alpha)$-good \cite[Lemma~3.1(c)]{KM98}. Thus every $\psi_\Theta$ is $(C,\alpha)$-good on
$\widetilde B$, with the same constants for all $N$, all ranks, and all primitive subgroups.

We next establish a lower bound for the supremum, uniform over all primitive subgroups. Let $E$ be the span of $\Theta$. If $E$ is $U$-invariant, then $\wedge\Theta$ is fixed
by $U$, because $U$ is unipotent. Therefore $\psi_\Theta=\|N^{-w}\Theta\|$ is constant, and it is $\ge c_0$ by hypothesis,
since $\Theta=\Lambda^\circ_N\cap E$. Otherwise $\theta\mapsto\exp(\theta X)\wedge\Theta$ is a non-constant polynomial.
Choose a nonzero coefficient $z_\alpha$ of positive total degree $|\alpha|\ge1$. By
Lemma~\ref{lem:uniformcoeff}, its rescaled norm is at least $c_1N^{-K_1}$, with constants independent of $\Theta$.
On the finite-dimensional space of vector-valued polynomials of degree at most $l$, the maximum norm of the
coefficients is bounded by a fixed multiple of the supremum norm on the unit ball. Apply this to the polynomial
obtained by substituting $\theta=Rt$. Its coefficient of $t^\alpha$ is
$R^{|\alpha|}(\bigwedge^k N^{-w})z_\alpha$, so, for $R\ge1$,
\[
  \sup_B\psi_\Theta\gg R^{|\alpha|}N^{-K_1}\ge R N^{-K_1}.
\]
The implicit constant is uniform in $\Theta$ and in the finitely many ranks. Thus one choice of $K>K_1$ makes
this supremum at least $1$ for every such $\Theta$ and all sufficiently large $N$.

We can now apply the nondivergence theorem. Let $g_N$ be the matrix of a basis of $\Lambda^\circ_N$ in the basis $b$, so that
$\Lambda^\circ_N=g_N\Z^n$. We apply \cite[Thm.~5.2]{KM98} to $\theta\mapsto\phi(\theta)g_N\in\mathrm{GL}_n(\R)$ on $B$,
with $d=m$ and $k=n$ in the notation of \cite{KM98}. Primitive subgroups
of $\Z^n$ correspond to primitive subgroups $\Theta$ of $\Lambda^\circ_N$.
Identify $b$ with the standard coordinate basis, so that the exterior
supremum norms are those of the cited theorem. If fixed equivalent norms
are used, decrease the lower bounds by their comparison constants,
uniformly over the finitely many ranks, and denote the resulting invariant
lower bound by $c'_0>0$. With the coordinate norms one can take $c'_0=c_0$.
Choose $0<\rho\le\min(c'_0,1/(2n))$, decreasing it further by the same fixed
comparison constants if necessary. For rank $n$ the span is $\g$, which is
$U$-invariant, so its required lower bound follows from the hypothesis of
the theorem. The preceding estimates thus verify all the hypotheses of
\cite[Thm.~5.2]{KM98}, with constants independent of $N$. Hence, for
$0<\varepsilon\le\rho$, we obtain
\[
  \Big|\Big\{\theta\in B:\ \min_{v\in\Lambda^\circ_N\setminus0}\|\exp(\theta X)v\|_N<\varepsilon\Big\}\Big|
  \le nC\,(3^m\mathrm{Bes}_m)^n\Big(\frac{\varepsilon}{\rho}\Big)^{\alpha}|B|,
\]
where $\mathrm{Bes}_m$ is the Besicovitch constant of $\R^m$. We choose $\varepsilon$, independent of $N$, so that the
right-hand side is $\le|B|/2$, and take $a_N=\exp(\theta X)$ for any $\theta\in B$ outside this set.

For the converse assertion, let $E$ be rational for $\Q\otimes\Lambda$, of dimension $k$, and put $\Theta=\Lambda\cap E$. The
lattice $N^{-w}\Theta$ of the subspace $N^{-w}E$ has no nonzero vector of sup norm $<1$, hence none in the open
Euclidean unit ball of $N^{-w}E$. By Minkowski's theorem its covolume is at least $2^{-k}v_k$, where $v_k$ is the volume
of the unit ball of $\R^k$. The covolume is the Euclidean norm of the wedge of a basis, which is at most
$\binom nk^{1/2}\|N^{-w}\Theta\|$. Hence $\|N^{-w}\Theta\|\ge\binom nk^{-1/2}2^{-k}v_k$.
\end{proof}

\begin{remark}\label{rem:R}
Suppose that $U$ acts trivially on a subquotient $E_2/E_1$ of invariant subspaces. Then every $E$ with
$E_1\subset E\subset E_2$ is $U$-invariant, since $(u-1)E\subset E_1\subset E$. For such $E$, applying elements of $U$
does not change the quantity $\|N^{-w}(\Lambda^\circ_N\cap E)\|$ in the hypothesis of Theorem~\ref{thm:R}, since
$u\Lambda^\circ_N\cap E=u(\Lambda^\circ_N\cap E)$ and $u$ acts trivially on $\wedge^{\dim E}E$. The Schubert positions of these subspaces need not be final segments $\{t,\dots,n\}$.
The corresponding inequalities can therefore add constraints beyond those from the flag
(see \eqref{def:exact} and Section~\ref{sec:questions}).
\end{remark}

\subsection{Schubert positions of invariant subspaces}\label{subsec:pivots}
The ordering of the basis $b$ determines the flag $\pi=(F_t)$, where $F_t=\Span(b_t,\dots,b_n)$.
Write $w_t$ for the degree of $b_t$. Let $\n_\pi$ consist of the derivations $X$ of $\g_\Q$ such that $XF_t\subset F_{t+1}$ for every $t$. The unipotent group $\mathcal N_\pi=\Aut(\g)\cap U_\pi$ acts trivially on the quotients $F_t/F_{t+1}$. Its Lie algebra is $\n_\pi$, and $\mathcal N_\pi(\Q)=\exp\n_\pi$.

Let $0\ne\omega=\sum_J\omega_Jb_J\in\wedge^k\g$, where $J$ runs over increasing $k$-tuples of positions. The
\emph{leading index} $\operatorname{lead}(\omega)$ is the lexicographically smallest $J$ with $\omega_J\neq0$. For a
subspace $E$ of dimension $k$, $\operatorname{lead}(\wedge^kE)$ is the Schubert position
$\{t:\ E\cap F_t\ne E\cap F_{t+1}\}$ of $E$ relative to $\pi$.
Let $\mathcal P_k(\pi)$ be the set of such positions for rational $\mathcal N_\pi$-invariant subspaces of dimension $k$:
\[
  \mathcal P_k(\pi)=\{\operatorname{lead}(\wedge^kE):\ E\subset\g\ \text{rational},\ \dim E=k,\ \mathcal N_\pi E=E\},\qquad
  \mathcal P(\pi)=\textstyle\bigcup_k\mathcal P_k(\pi).
\]
The members of $\pi$ are $\mathcal N_\pi$-invariant, so $\{t,\dots,n\}\in\mathcal P(\pi)$ for every $t$.
For $d\in\R^n$ and $I\in\mathcal P(\pi)$ put $d_I=\sum_{t\in I}d_t$ and $w_I=\sum_{t\in I}w_t$.

\begin{theorem}\label{thm:F}
Let $d\in\CSI(\pi)\cap\Q^n$. If $d_I\ge w_I$ for every $I\in\mathcal P(\pi)$, then
$\sigma_G(r)\ll r^{D+\sum_t(d_t-w_t)}$. In particular $\hup\le\sum_t(d_t-w_t)$.
\end{theorem}

\begin{proof}
By the proof of Theorem~\ref{thm:duality}(iii), $d$ is a finite sum of elements of $\Dloc(\pi)$. Hence
Proposition~\ref{prop:LG} gives an integer $L\ge1$ and Lie lattices $\Lambda^\circ_N\subset\g_\Q$ of height $N^{O(1)}$,
defined for $N=s^L$ with $s$ a large integer, with adapted bases $f_t=\lambda_t(b_t+\sum_{t'>t}x_{tt'}b_{t'})$ and
$|\lambda_t|\asymp N^{d_t}$. Only these properties are used below.

We verify the hypothesis of Theorem~\ref{thm:R} for $U=\mathcal N_\pi$. Let $E$ be an $\mathcal N_\pi$-invariant subspace
of dimension $k$, rational for $\Q\otimes\Lambda^\circ_N=\g_\Q$, and let $\omega$ be a generator of
$\wedge^k(\Lambda^\circ_N\cap E)$. Then $\omega=\sum_Jz_Jf_J$ with $z_J\in\Z$, where $f_J=\wedge_{t\in J}f_t$. Each $f_J$
equals $\lambda_Jb_J$ plus a combination of the $b_{J'}$ with $J'$ componentwise $\ge J$ and $J'\ne J$, where
$\lambda_J=\prod_{t\in J}\lambda_t$. Hence, if $I$ is the lexicographically smallest $J$ with $z_J\ne0$, then
$\operatorname{lead}(\omega)=I$ and $\omega_I=z_I\lambda_I$. Since $\omega$ spans $\wedge^kE$, we have
$I=\operatorname{lead}(\wedge^kE)\in\mathcal P_k(\pi)$. Since $d_I\ge w_I$,
\[
  \|N^{-w}(\Lambda^\circ_N\cap E)\|\ \ge\ |z_I|\,|\lambda_I|\,N^{-w_I}\ \gg\ N^{d_I-w_I}\ \ge\ 1 .
\]

Theorem~\ref{thm:R} now gives Lie lattices with $\|\cdot\|_N$-systole $\ge\varepsilon$ and covolume
$\asymp N^{\sum_td_t}$, for $N=s^L$. We may assume that $\varepsilon<1$. Since
$\|v\|_{\varepsilon N}\ge\varepsilon^{-1}\|v\|_N$, these lattices have $\|\cdot\|_{\varepsilon N}$-systole $\ge1$. Hence
the infimum in \eqref{eq:algebraization} is $\ll s^{L\sum_td_t}$ for $r=\varepsilon s^L$ and all large integers $s$. It is
non-decreasing in $r$, and $(s+1)^L/s^L\to1$, so it is $\ll r^{\sum_td_t}$ for all $r$. Now \eqref{eq:algebraization}
gives $\sigma_G(r)\ll r^{\sum_td_t}=r^{D+\sum_t(d_t-w_t)}$.
\end{proof}

\begin{corollary}\label{cor:Gamma}
In Theorem~\ref{thm:R} the element $a_N$ can be taken in $U(\Q)$, with $\|v\|_N\ge\varepsilon/2$ for all
$v\in\Lambda_N\setminus0$; then $\Lambda_N\subset\g_\Q$. Consequently, under the hypotheses of Theorem~\ref{thm:F},
$\sigma_\Gamma(r)\ll r^{D+\sum_t(d_t-w_t)}$ for every lattice $\Gamma\subset\exp(\g_\Q)$ of $G$.
\end{corollary}
\begin{proof}
The proof of Theorem~\ref{thm:R} gives $\theta_0\in\R^m$ with $\|v\|_N\ge\varepsilon$ for all
$v\in\exp(\theta_0X)\Lambda^\circ_N\setminus0$. Put
\[
  \sys_N(\theta)=\min\{\|\exp(\theta X)v\|_N:\ v\in\Lambda^\circ_N\setminus0\}.
\]
For fixed $N$ let $A_\theta=N^{-w}\exp(\theta X)\exp(\theta_0X)^{-1}N^{w}$. Then $A_\theta\to1$ as $\theta\to\theta_0$,
and $\sys_N(\theta)\ge\|A_\theta^{-1}\|^{-1}\sys_N(\theta_0)$, where $\|\cdot\|$ is the operator norm for
$|\cdot|_\infty$. Thus $\sys_N>\varepsilon/2$ on a neighborhood of $\theta_0$, and this neighborhood contains a point
$\theta\in\Q^m$. The $X_t$ are rational nilpotent derivations, so $a_N=\exp(\theta X)$ is a rational automorphism of
$\g_\Q$, and $a_N\Lambda^\circ_N\subset\g_\Q$ is a Lie lattice with the covolume of $\Lambda^\circ_N$. By
\cite[Def.~4.4, Prop.~4.5]{Cor19}, for a lattice $\Gamma\subset\exp(\g_\Q)$ the function $\sigma_\Gamma$ is equivalent to
the infimum of the covolumes of the Lie lattices in $\g_\Q$ with $\|\cdot\|_r$-systole $\ge1$. The end of the proof of
Theorem~\ref{thm:F} therefore applies to $\sigma_\Gamma$.
\end{proof}
\section{Comparison of the bounds}\label{sec:exact}

We now compare the upper bound of Theorem~\ref{thm:F}, whose inequalities are indexed by $\mathcal P(\pi)$,
with the lower bound obtained from semi-invariants and Minkowski's theorem on the members of $\pi$.
The comparison gives two linear programs. We shall prove in the next section that their feasible sets
coincide for the canonical filiform flag.

Let $\pi=(\g=F_1\supset F_2\supset\dots\supset F_n\supset F_{n+1}=0)$ be a complete rational flag that refines the lower
central series, and let $b$ be a rational basis adapted to it, $F_t=\Span(b_t,\dots,b_n)$. Then $b$ is also adapted to
the lower central series; let $w_t$ be the degree of $b_t$. For the members $F_t$ of $\pi$, whose Schubert positions are
the final segments $\{t,\dots,n\}$, the inequalities $d_I\ge w_I$ read
\[
  \sum_{t'\ge t}(d_{t'}-w_{t'})\ \ge\ 0\qquad(1\le t\le n).
\]
We refer to these inequalities as the \emph{flag inequalities} for $\pi$. By Lemma~\ref{lem:minkowski}, they hold for the diagonal
exponents along $\pi$ of every sequence of Lie lattices with $\|\cdot\|_N$-systole $\ge1$, whenever these exponents exist and are finite. Put
\[
  \Pi(\pi)=\{d\in\CSI(\pi):\ d\text{ satisfies the flag inequalities of }\pi\},\qquad
  h_\pi=\inf_{d\in\Pi(\pi)}\ \sum_t(d_t-w_t).
\]
Let $\Pi^+(\pi)$ be the set of $d\in\Pi(\pi)$ with $d_I\ge w_I$ for every $I\in\mathcal P(\pi)$, and let $h^+_\pi$
be the infimum of $\sum_t(d_t-w_t)$ on $\Pi^+(\pi)$. Thus $h_\pi$ and $h^+_\pi$ are the values of two linear programs,
with feasible sets $\Pi^+(\pi)\subseteq\Pi(\pi)\subseteq\CSI(\pi)$.

We will use the condition
\begin{equation}\label{def:exact}
  \Pi^+(\pi)=\Pi(\pi).
\end{equation}
It is stronger than equality of the two minimum values.
The inequalities for final segments already occur in $\Pi(\pi)$, so \eqref{def:exact} holds if the members of
$\pi$ are the only rational $\mathcal N_\pi$-invariant subspaces.

\begin{theorem}\label{thm:exactflag}
Let $\g$ have a rational structure $\g_\Q$, and let $\pi$ be a complete rational flag that refines the lower central
series and whose members lie in $\mathcal S(\g)$.
\begin{enumerate}[label=\textup{(\alph*)}]
\item $\Pi(\pi)$ is a nonempty rational polyhedron, $h_\pi$ is a minimum attained at a rational point, and
$\sigma_G(r)\gg r^{D+h_\pi}$. In particular $\hlow\ge h_\pi$.
\item $\Pi^+(\pi)$ is a nonempty rational polyhedron, $h^+_\pi$ is a minimum attained at a rational point, and
$\sigma_G(r)\ll r^{D+h^+_\pi}$. The same bound holds for $\sigma_\Gamma$, for every lattice $\Gamma\subset\exp(\g_\Q)$.
In particular $\hup\le h^+_\pi$.
\item If $h_\pi=h^+_\pi$, in particular if $\Pi^+(\pi)=\Pi(\pi)$, then $\hlow=\hup=h_\pi\in\Q$ and
$\sigma_G(r)\simeq\sigma_\Gamma(r)\simeq r^{D+h_\pi}$ for every lattice $\Gamma\subset\exp(\g_\Q)$.
\end{enumerate}
\end{theorem}

By Lemma~\ref{lem:indep}, $\CSI(\pi)$, $\Pi(\pi)$, $h_\pi$ and the $U_\pi$-invariant coordinates do not depend on the
rational structure. Suppose that \eqref{def:exact} holds for every rational structure of $\g$, as we show for filiform algebras
in Theorem~\ref{thm:filiform}. Then (c), applied to the rational structure determined by each lattice $\Gamma$ of $G$,
gives $\sigma_\Gamma\simeq\sigma_G\simeq r^{D+h_\pi}$ for \emph{every} lattice $\Gamma$ of $G$.

\begin{proof}
(a) By Theorem~\ref{thm:duality}(ii), $\CSI(\pi)$ is a rational polyhedral cone, so $\Pi(\pi)$ is a rational
polyhedron. On it $\sum_t(d_t-w_t)\ge0$, by the flag inequality with $t=1$. The members of $\pi$ lie in
$\mathcal S(\g)$, so they are solid and hence rational for $\Q\otimes\Lambda$ for every Lie lattice $\Lambda$. For each
$N$ let $\Lambda_N$ be a Lie lattice with $\|\cdot\|_N$-systole $\ge1$ and covolume at most twice the infimum in
\eqref{eq:algebraization} for $r=N$. Since $\hup<\infty$ \cite[Prop.~1.3]{Cor19}, we have $\covol\Lambda_N\le N^{O(1)}$,
as Lemma~\ref{lem:constructible} requires. Take a subsequence realizing $\liminf\log_N\covol\Lambda_N$. The numbers
$\log_N\covol(\Lambda_N\cap F_t)$ are bounded, below by Lemma~\ref{lem:minkowski} and above by
Lemma~\ref{lem:constructible}. We may therefore pass to a further subsequence along which the limits $V(F_t)$ exist, and
we let $d$ be the resulting diagonal exponents along $\pi$. By Theorem~\ref{thm:duality}(i), $d\in\CSI(\pi)$, and by
Lemma~\ref{lem:minkowski} applied to the $F_t$, $d$ satisfies the flag inequalities. Thus $d\in\Pi(\pi)$, which is
therefore nonempty, and $\liminf\log_N\covol\Lambda_N-D\ge h_\pi$. A linear function that is bounded below on a nonempty
rational polyhedron attains its minimum at a rational point.

To get $\sigma_G(r)\gg r^{D+h_\pi}$, take a finite set of semi-invariants cutting out $\CSI(\pi)$
(Theorem~\ref{thm:duality}(ii)); the constant in Theorem~\ref{thm:SI} depends on the semi-invariant. Let $b\beta_N$ be a
basis of $\Lambda_N$ adapted to $\pi$, and put $d^{(N)}_t=\log_N|\beta_{N,tt}|$. The proofs of Theorem~\ref{thm:SI} and
Lemma~\ref{lem:minkowski} show that $d^{(N)}$ satisfies the inequalities of these semi-invariants and the Minkowski
inequalities up to an additive error $O(1/\log N)$, uniformly in $N$. Summing them with the coefficients of an optimal
solution of the dual linear program gives $\sum_t(d^{(N)}_t-w_t)\ge h_\pi-O(1/\log N)$, that is,
$\covol\Lambda_N\gg N^{D+h_\pi}$. By the choice of $\Lambda_N$ and \eqref{eq:algebraization}, we get
$\sigma_G(r)\gg r^{D+h_\pi}$.

(b) Take $d=(C_0,\dots,C_0)$ with $C_0\in\Z$ and $C_0\ge\max_tw_t$. Then $\beta=\varpi^d$ satisfies
$\val(\beta_{tt})=d_t$ and $\beta\cdot c=\varpi^{C_0}c\in W(\mathcal O_\Q)$. So $\beta$ realizes $d$ over $\Q$, and
$d\in\Dloc(\pi;\Q)\subseteq\CSI(\pi)$ by Lemma~\ref{lem:Dloc}(c). Moreover $d_I\ge w_I$ for every
$I\subseteq\{1,\dots,n\}$, so $d\in\Pi^+(\pi)$. Since $\mathcal P(\pi)$ is finite, $\Pi^+(\pi)$ is a rational
polyhedron. The function $\sum_t(d_t-w_t)$ is $\ge0$ on it, so its minimum on $\Pi^+(\pi)$ is attained at a rational
point $d^+$, as in (a). Theorem~\ref{thm:F}, applied to $d^+$, gives $\sigma_G(r)\ll r^{D+h^+_\pi}$.
Corollary~\ref{cor:Gamma} yields the same bound for $\sigma_\Gamma$.

(c) Combine (a), (b) and $\sigma_G\preceq\sigma_\Gamma$ (Section~\ref{sec:prelim}).
\end{proof}

Condition~\eqref{def:exact} can often be checked on a larger polyhedron, cut out by the flag inequalities and by the inequalities
$d_i+d_j-d_k\ge0$ of the $U_\pi$-invariant coordinates $(i,j,k)$ of $\pi$ (Definition~\ref{def:coord}).

\begin{lemma}\label{lem:coord}
Let $\pi$ and $b$ be as above.
\begin{enumerate}[label=\textup{(\alph*)}]
\item For every $U_\pi$-invariant coordinate $(i,j,k)$ of $\pi$, $d_i+d_j-d_k\ge0$ on $\CSI(\pi)$.
\item Let $\Pi_{\mathrm{coord}}(\pi)$ be the polyhedron cut out by the inequalities of (a) and the flag inequalities
of $\pi$, and suppose that the members of $\pi$ lie in $\mathcal S(\g)$. If $d_I\ge w_I$ holds on
$\Pi_{\mathrm{coord}}(\pi)$ for every $I\in\mathcal P(\pi)$, then $\Pi^+(\pi)=\Pi(\pi)$.
\end{enumerate}
\end{lemma}

\begin{proof}
(a) The coordinate function $y\mapsto y^k_{ij}$ on $W$ is a monomial of $T$-weight $\mu=\mu_{ijk}$. Since
$(u\cdot c)^k_{ij}=c^k_{ij}$ for $u\in U_\pi$, its restriction to $Y^\circ_\pi$ is semi-invariant of weight $\mu$ by
Lemma~\ref{lem:verify}. It does not vanish at $c$, so $\mu\in\mathfrak X^+_\pi$ (Section~\ref{subsec:orbits}). Therefore
$\langle\mu,d\rangle\ge0$ on $\CSI(\pi)$.

(b) By (a), $\Pi(\pi)\subset\Pi_{\mathrm{coord}}(\pi)$.
\end{proof}

Since $[\g^p,\g^q]\subset\g^{p+q}$, every coordinate with $c^k_{ij}\ne0$ has $w_k\ge w_i+w_j$. When $w_k=w_i+w_j$, the
inequality of (a) reads $e_i+e_j-e_k\ge0$ in the variables $e_t=d_t-w_t$; this is the form in which it is used in
Section~\ref{sec:classes}.
\section{The filiform spectrum}\label{sec:classes}

In this section we apply the preceding results to filiform Lie algebras. Our first task is to prove
$\Pi^+(\pi_*)=\Pi(\pi_*)$ for every rational structure. This gives the power-law assertion of the main theorem.
For the $\N$-graded algebras, the cone is determined by invariant coordinate functions, and the support of the
structure tensor therefore suffices to compute $h$. The algebra 123457H requires one additional semi-invariant.
As we shall see later, a ratio involving this semi-invariant also determines the square class which controls
the residue fields in an optimal rational-function construction.

\subsection{The canonical filiform flag}\label{subsec:filiform}
Let $\g$ be filiform of dimension $n\ge4$, with a rational structure $\g_\Q$. Then $\Aut(\g)$ is an algebraic group
defined over $\Q$, and so is its unipotent radical $\mathcal R$. The Lie algebra $\mathfrak r\subset\Der(\g)$ of
$\mathcal R$ is the largest ideal of $\Der(\g)$ consisting of nilpotent endomorphisms, and it contains
$\operatorname{ad}\g$, because the inner automorphisms form a normal unipotent subgroup. For $m\ge2$ and
$x\in\g^m\setminus\g^{m+1}$, the space $\g^m$ is spanned by $x$ and $\g^{m+1}$, so $[\g,x]+\g^{m+2}=\g^{m+1}$. By
\cite[Ex.~2.7]{Cor19}, a filiform algebra has a complete flag of solid ideals. We use the flag $\pi_*$ of the
introduction,
\[
  \g\supset\mathfrak c\supset\g^2\supset\g^3\supset\dots\supset\g^{n-1}\supset0,\qquad
  \mathfrak c=\{x\in\g:\ [x,\g^2]\subset\g^4\}.
\]
The subspace $\mathfrak c$ contains $\g^2$, and it lies in $\mathcal S(\g)$ by \eqref{eq:ops}, since $\g^2$ and $\g^4$
do. It is a hyperplane. Indeed, the bracket induces a map $\g/\g^2\to\Hom(\g^2/\g^3,\g^3/\g^4)$ whose target is
one-dimensional, and the map is nonzero because $[\g,\g^2]=\g^3\ne\g^4$. Thus the members of $\pi_*$ lie in
$\mathcal S(\g)$. The flag $\pi_*$ refines the lower central series, and every rational basis $b$ adapted to it is
adapted to the lower central series, with degrees $w=(1,1,2,3,\dots,n-1)$.

The associated graded Lie algebra $\operatorname{gr}\g=\bigoplus_k\g^k/\g^{k+1}$ is filiform and generated in degree
one. By Vergne's classification \cite{Ver70} (see also \cite{GK96}), $\operatorname{gr}\g\otimes\C$ is isomorphic to one
of the following two algebras. Both are written in a basis $x_0,\dots,x_{n-1}$, with $x_0,x_1$ of degree $1$ and $x_i$ of
degree $i$ for $i\ge2$.
\begin{itemize}[leftmargin=2em]
\item The model filiform algebra $L_n$: $[x_0,x_i]=x_{i+1}$ for $1\le i\le n-2$.
\item The algebra $Q_n$, for even $n\ge6$ only: $[x_0,x_i]=x_{i+1}$ for $1\le i\le n-3$, and
$[x_i,x_{n-1-i}]=(-1)^ix_{n-1}$ for $1\le i\le n-2$.
\end{itemize}
We use the classification to determine which structure constants of $\operatorname{gr}\g$ vanish;
this can be checked over $\C$.
Since an isomorphism preserves the lower central series, passage to the associated graded gives a graded
isomorphism $\operatorname{gr}\g\otimes\C\to L_n$ or $Q_n$. In both algebras
$[x_1,x_2]=0$ and $[x_0,x_2]=x_3$. Therefore $(\mathfrak c\otimes\C)/(\g^2\otimes\C)$ corresponds to the line spanned by
$x_1$.

\begin{lemma}\label{lem:filideals}
The ideals of a filiform algebra are $0$, the $\g^k$ $(k\ge2)$, the hyperplanes containing $\g^2$, and $\g$.
\end{lemma}
\begin{proof}
Let $J\subset\g^2$ be a nonzero ideal, and let $k$ be largest with $J\subset\g^k$. Since $[\g,x]+\g^{m+2}=\g^{m+1}$ for
$x\in\g^m\setminus\g^{m+1}$ and $m\ge2$, the ideal $J$ contains elements of $\g^m\setminus\g^{m+1}$ for every $m$ with
$k\le m\le n-1$. Hence $J=\g^k$.

Let $I$ be an ideal not contained in $\g^2$, and take $x\in I\setminus\g^2$. Choose $y$ with $x,y$ independent modulo
$\g^2$. Then $[x,y]$ spans $\g^2$ modulo $\g^3$, so $[x,y]\in(I\cap\g^2)\setminus\g^3$. By the first part,
$I\supset\g^2$. Thus $I$ is $\g$ or a hyperplane containing $\g^2$. Conversely, every such hyperplane is an ideal, since
$[\g,\g]=\g^2$.
\end{proof}

\begin{lemma}\label{lem:filder}
Let $\g$ be filiform. Then $\Der(\g)$ is solvable and $\n_{\pi_*}=\mathfrak r(\Q)$. If $\mathfrak r$ acts non-trivially on
$\g/\g^2$, then $\mathfrak c$ is the only $\n_{\pi_*}$-invariant hyperplane containing $\g^2$. Otherwise every hyperplane
containing $\g^2$ is $\n_{\pi_*}$-invariant.
\end{lemma}
\begin{proof}
Let $\mathfrak s$ be a Levi factor of $\Der(\g)$. It preserves the line $\mathfrak c/\g^2$ in the plane $\g/\g^2$, so by
complete reducibility it acts trivially on $\g/\g^2$. A derivation $X$ with $X\g\subset\g^2$ satisfies
$X\g^k\subset\g^{k+1}$. So $\mathfrak s$ consists of nilpotent elements; by Engel's theorem $\mathfrak s=0$, and
$\Der(\g)$ is solvable. It is the Lie algebra of the connected solvable group $\Aut(\g)^0$, whose unipotent elements form
$\mathcal R$ \cite[10.6]{Bor91}. Differentials of morphisms preserve Jordan decompositions \cite[4.4]{Bor91},
and the image of a nilpotent derivation in the Lie algebra of the torus $\Aut(\g)^0/\mathcal R$ is nilpotent and
semisimple, hence $0$. Therefore the nilpotent elements of $\Der(\g)$ form $\mathfrak r$. Every element of $\n_{\pi_*}$ is a
nilpotent rational derivation, so $\n_{\pi_*}\subset\mathfrak r(\Q)$. Conversely $\mathfrak r(\Q)\subset\n_{\pi_*}$,
because $\mathfrak r$ preserves the flag $\pi_*$, which is invariant under all automorphisms, and induces nilpotent, hence
zero, maps on the one-dimensional quotients of $\pi_*$.

Since $\mathfrak r(\Q)$ spans $\mathfrak r$, a subspace is $\n_{\pi_*}$-invariant if and only if it is
$\mathfrak r$-invariant. A hyperplane containing $\g^2$ is $\mathfrak r$-invariant if and only if its image is an
$\mathfrak r$-invariant line in $\g/\g^2$. On this plane $\mathfrak r$ acts by nilpotent maps preserving the line
$\mathfrak c/\g^2$. So every line is invariant if $\mathfrak r$ acts trivially, and only $\mathfrak c/\g^2$ otherwise.
\end{proof}

\begin{theorem}\label{thm:filiform}
Let $\g$ be a filiform nilpotent Lie algebra with a rational structure. Then $\Pi^+(\pi_*)=\Pi(\pi_*)$. Consequently
$\hlow=\hup=h_{\pi_*}=h$, where
\[
  h=\min\Big\{\sum_t(d_t-w_t):\ d\in\CSI(\pi_*),\ \ \sum_{t'\ge t}(d_{t'}-w_{t'})\ge0\ \ (1\le t\le n)\Big\}.
\]
The minimum is attained at a rational point; in particular $h\in\Q$, and $\sigma_G(r)\simeq\sigma_\Gamma(r)\simeq r^{D+h}$ for every
lattice $\Gamma$ of $G$.
\end{theorem}

The invariant subspaces need not all belong to the flag.
If $\mathcal R$ acts trivially on $\g/\g^2$, every hyperplane containing $\g^2$ is invariant
(Lemma~\ref{lem:filder}). We must also verify the inequality associated with these hyperplanes.

\begin{proof}
By Theorem~\ref{thm:exactflag}, applied with the rational structure determined by each lattice $\Gamma$, it suffices to
show that $\Pi^+(\pi_*)=\Pi(\pi_*)$ for every rational structure. By Lemma~\ref{lem:indep}, $h_{\pi_*}$ does not depend on the
rational structure. Write $e_t=d_t-w_t$ and $M_k=\sum_{t\ge k}e_t$, so that the flag inequalities read $M_k\ge0$.
We use the same letters for linear forms and for the corresponding inequalities.

We begin by determining the invariant subspaces. For $x\in\g_\Q$ the inner derivation $\operatorname{ad}x$ lies in $\n_{\pi_*}$: it maps $\g$ into
$\g^2\subset\mathfrak c$, maps $\mathfrak c$ into $\g^2$, and maps $\g^k$ into $\g^{k+1}$. Thus every
$\mathcal N_{\pi_*}$-invariant rational subspace is an ideal. By Lemma~\ref{lem:filideals} it is $0$, some $\g^k$,
$\mathfrak c$, a hyperplane $H\ne\mathfrak c$ containing $\g^2$, or $\g$. The nonzero subspaces in this list have Schubert positions that are final segments,
except for the hyperplanes $H\ne\mathfrak c$, which have position $\{1,3,4,\dots,n\}$. Hence the inequalities indexed by $\mathcal P(\pi_*)$ are
among the flag inequalities $M_k\ge0$ $(1\le k\le n)$ and
\[
  R_H:\qquad e_1+M_3\ \ge\ 0 .
\]
This inequality is the same for all such $H$.

We next examine the invariant coordinates. Let $u\in U_{\pi_*}$ and $b'=bu$, so that $b'_t\in b_t+F_{t+1}$.
\begin{itemize}[leftmargin=2em]
\item Let $3\le j\le n-1$. Then $[b'_1,b'_j]\in[\g,\g^{j-1}]=\g^j=F_{j+1}$, and $b'_{j+1}\equiv b_{j+1}\bmod F_{j+2}$.
Therefore the coefficient of $b'_{j+1}$ in $[b'_1,b'_j]$ is the coefficient of $b_{j+1}$ in $[b'_1,b'_j]$ modulo
$F_{j+2}=\g^{j+1}$. Modulo $\g^{j+1}$ we have $[b'_1,b'_j]\equiv[b_1+u_{21}b_2,b_j]$, since all other terms of the
expansion lie in $\g^{j+1}$. This coefficient is therefore $c^{j+1}_{1j}+u_{21}\alpha_j$, where $\alpha_j$ is the coefficient of
$b_{j+1}$ in $[b_2,b_j]$. The image of $b_2$ in $\operatorname{gr}\g\otimes\C$ is a multiple of $x_1$. Hence
$\alpha_j=0$ for $j\le n-2$, and also for $j=n-1$ if $\operatorname{gr}\g\otimes\C\cong L_n$. Moreover
$c^{j+1}_{1j}\ne0$ in these cases, since the image of $b_1$ has a nonzero $x_0$-component. Thus in these cases $(1,j,j+1)$
is a $U_{\pi_*}$-invariant coordinate. As $w_1+w_j=w_{j+1}$, Lemma~\ref{lem:coord}(a) gives
\[
  A_j:\qquad e_1+e_j-e_{j+1}\ \ge\ 0
\]
on $\CSI(\pi_*)$, for $3\le j\le n-1$ if $\operatorname{gr}\g\otimes\C\cong L_n$, and for $3\le j\le n-2$ if it is
$Q_n$.
\item Suppose $\operatorname{gr}\g\otimes\C\cong Q_n$. Then $[b'_3,b'_{n-2}]=[b_3,b_{n-2}]$ because $\g^n=0$, and
$b'_n=b_n$. The images of $b_3$, $b_{n-2}$ and $b_n$ in $\operatorname{gr}\g\otimes\C$ are nonzero multiples of $x_2$,
$x_{n-3}$ and $x_{n-1}$, and $[x_2,x_{n-3}]=x_{n-1}$ in $Q_n$. So $c^n_{3,n-2}\ne0$, and $(3,n-2,n)$ is a
$U_{\pi_*}$-invariant coordinate. Since $w_3+w_{n-2}=w_n$, it yields
\[
  A':\qquad e_3+e_{n-2}-e_n\ \ge\ 0 .
\]
Here the coordinate $(1,n-1,n)$ is not invariant, since $\alpha_{n-1}\ne0$. So $A_{n-1}$ is not available, and $A'$ is
used instead in the combination below.
\end{itemize}
These arguments only use $\operatorname{gr}\g\otimes\C$, so they hold for every rational structure.

To complete the proof, we express $R_H$ as a non-negative linear combination of the inequalities already
obtained. Suppose first that
$\operatorname{gr}\g\otimes\C\cong L_n$. Then $\sum_{j=3}^{n-1}A_j=(n-3)e_1+e_3-e_n$ and
$(n-4)M_3+M_4+M_n=(n-3)M_3-e_3+e_n$, so
\[
  R_H=\tfrac1{n-3}\Big(\sum_{j=3}^{n-1}A_j+(n-4)M_3+M_4+M_n\Big).
\]
For $n=4$ the terms $M_4$ and $M_n$ coincide, and this reads $R_H=A_3+2M_4$. Now let
$\operatorname{gr}\g\otimes\C\cong Q_n$, and put $\delta=2/(n(n-5)+2)$. We have $\sum_{j=3}^{n-3}(n-j)=n(n-5)/2$ and
$\sum_{j=3}^{n-3}(n-j)(e_j-e_{j+1})=(n-3)e_3-\sum_{j=4}^{n-3}e_j-3e_{n-2}$. From this one finds
$\delta\big(\sum_{j=3}^{n-3}(n-j)A_j+A_{n-2}+A'\big)=e_1+(n-2)\delta e_3-\delta M_4$, and hence
\[
  R_H=\sum_{j=3}^{n-3}(n-j)\delta A_j+\delta A_{n-2}+\delta A'+(1-(n-2)\delta)M_3+(n-1)\delta M_4 .
\]
All coefficients are non-negative; for $1-(n-2)\delta$ this uses $(n-1)(n-6)\ge0$. Thus $R_H$ holds on
$\Pi_{\mathrm{coord}}(\pi_*)$, and Lemma~\ref{lem:coord}(b) gives $\Pi^+(\pi_*)=\Pi(\pi_*)$.
\end{proof}

\begin{remark}\label{rem:filiform}
In dimension $5$ the non-Carnot filiform algebra is $L_{5,6}$. In dimension $6$ the non-Carnot filiform algebras are $L_{6,14}$, $L_{6,15}$ and
$L_{6,17}$ \cite{dG07}; the associated graded Lie algebra of $L_{6,14}$ is $Q_6$. In dimension $7$, in the notation of
Gong's classification over $\R$ \cite{Gong}, they are 123457B--F, 123457H, 123457H$_1$ and the one-parameter family
123457I$(\lambda)$. In Gong's bases these algebras have rational structure constants, with $\lambda\in\Q$ for 123457I$(\lambda)$.
Of these, $L_{5,6}$, $L_{6,15}$, 123457C and 123457I$(\lambda)$ with $\lambda\in\Q$ are $\N$-graded over $\Q$
(Section~\ref{subsec:graded}). The algebras 123457H and 123457H$_1$ are treated in Section~\ref{subsec:Qi}, and $L_{6,17}$
in Proposition~\ref{rem:L617}.
\end{remark}

\subsection{Constructibility in fixed dimension}\label{subsec:uniformspectrum}
We next consider the dependence on the structure constants in a fixed dimension. The following elementary
lemma gives a uniform bound on the number of local matrices needed to express the growth condition as a
valued-field formula.

\begin{lemma}[Compression of local sums]\label{lem:localsums}
Let $\mathcal D\subseteq\Q^n$ contain $0$ and be stable under multiplication by positive rational numbers.
Every finite sum of elements of $\mathcal D$ is a sum of at most $n$ elements of $\mathcal D$.
\end{lemma}
\begin{proof}
Write the given vector as $\sum_{i=1}^r a_i v_i$ with $v_i\in\mathcal D$ and $a_i\in\Q_{>0}$.
If $r>n$, choose a nonzero rational linear dependence $\sum_i\lambda_i v_i=0$, changing its sign so that
some $\lambda_i>0$. Put
\[
 t_0=\min_{\lambda_i>0}\frac{a_i}{\lambda_i}.
\]
Replacing $a_i$ by $a_i-t_0\lambda_i$ preserves the sum and makes all coefficients nonnegative, with at least
one equal to zero. Discard zero coefficients and repeat until at most $n$ remain. Absorb the remaining positive
rational coefficients into the vectors using the stability of $\mathcal D$. If the sum is empty, use $0\in\mathcal D$.
\end{proof}

\begin{theorem}\label{thm:uniformspectrum}
For each $n\ge4$ the parameter space of $n$-dimensional filiform brackets admits a finite constructible partition defined over $\Q$. The function $h$ is constant on the rational points of each part. The partition and a finite rational candidate set $S_n$ containing all excesses attained by rational filiform brackets can be computed from $n$. Given such a rational bracket, its excess can be computed. In particular, for $n\ge5$ the condition $h=H(n)$ is given by a Boolean combination of polynomial equations in the structure constants.
\end{theorem}

\begin{proof}
First work in bases adapted to the canonical flag. Let $K=\K_{\overline\Q}$
with parameter $t$, valuation $v(t)=1$ and $v(0)=+\infty$. We regard the
structure constants as elements of the constant field $\overline\Q$;
every nonzero such constant has valuation zero. The proof of
Theorem~\ref{thm:duality} gives $\CSI(\pi_*)\cap\Q^n$ as the finite sums of
elements of $\Dloc(\pi_*)$. Positive rational multiples remain local exponents by rescaling the Puiseux parameter,
and zero is realized by the identity, by Lemma~\ref{lem:Dloc}. Thus Lemma~\ref{lem:localsums} shows that at most
$n$ summands suffice. Adding zero vectors gives a sum of exactly $n$ terms.

We give one formula in the valued-field language of rings and valuation divisibility, with free variables the bracket tensor $c$ and two nonzero scalars $R,S$. Put $W_j=\sum_{i=j}^nw_i$ and $D=W_1$. Define $\Phi_n(c,R,S)$ by requiring the existence of $n$ invertible lower triangular matrices $\beta_b$ ($1\le b\le n$) such that all coordinates of $\beta_b\cdot c$ have valuation at least zero. Write $T_j=\prod_{b=1}^n\prod_{i=j}^n(\beta_b)_{ii}$ and impose
\[
 v(T_j)\ge v(R^{W_j})\quad(1\le j\le n),\qquad
 v(T_1)\le v(R^D S).
\]
Include $R\ne0$ and $S\ne0$ explicitly in $\Phi_n$. This is a fixed
first-order formula: inverse matrices may be represented by matrix
variables and polynomial equations. For a rational table $c$, treated as
constants of $K$, and every $u\in\Q$, we claim
\[
 \Phi_n(c,t,t^u)\quad\Longleftrightarrow\quad h(c)\le u.
\]
Indeed the sum of the diagonal valuation vectors lies in $\CSI(\pi_*)$; the first inequalities bound the partial sums and the last bounds $\sum_i(d_i-w_i)$. Conversely the rational optimal point from Theorem~\ref{thm:filiform} is the sum of at most $n$ local valuation vectors as above. 

Apply quantifier elimination for algebraically closed nontrivially valued
fields of equicharacteristic zero in the valuation-divisibility language
to $\Phi_n$, leaving $c,R,S$ free; see \cite[Thms.~3.1 and~3.16]{KLP}
for quantifier elimination and its effective version. The cited results may also be expressed in a two-sorted
language, with separate field and value-group sorts. To pass to the form used here, first separate the cases
in which the field polynomials vanish. On each remaining case, a rational linear comparison of their finite
valuations can be cleared of denominators and rewritten as a comparison between the valuations of two products
of field polynomials. Cases involving infinite valuations are handled by the polynomial zero tests. Thus the
output is a finite Boolean combination of polynomial equalities and comparisons $v(f)\le v(g)$, with rational
coefficients. For any polynomial in this finite list write
\[
 f(c,R,S)=\sum_{i,j} a_{ij}(c)R^iS^j .
\]
On substituting $R=t,S=t^u$, the exponents are $i+ju$. Form a single
finite list of these affine functions for all polynomials occurring in
the quantifier-free formula, including the two sides of every valuation
comparison. Take the set of intersection parameters of distinct
nonparallel functions in this combined list. On each complementary
interval their order is fixed. At an intersection parameter, group terms
whose exponents coincide and sum their coefficients $a_{ij}(c)$ before
taking the valuation. The valuation is the first exponent with nonzero
grouped coefficient, or infinity if all grouped coefficients vanish.
The zero tests on these coefficients also decide polynomial equalities.
All nonzero grouped coefficients have valuation zero, because $c$ lies
in the constant field. This handles cancellations and comparisons both
within and between the polynomials in the formula.

Thus for every rational $c$ the truth value is constant in $u$ on each
complementary interval; for a chosen interval or endpoint, it is a
Boolean combination of polynomial zero tests on $c$. The minimum in
Theorem~\ref{thm:filiform} is attained, so the truth set includes its
endpoint and is exactly $[h(c),\infty)\cap\Q$. Since $h(c)$ is finite,
it must be one of the rational intersection parameters. The corresponding
polynomial conditions define the partition, and we may take $S_n$ to be
the set of these parameters. All operations are effective. This provides
an algorithm in each fixed dimension for constructing the candidate set and deciding the label of a given rational bracket, without a complexity estimate.

To allow arbitrary input bases, the lower central spaces are images of matrices of iterated brackets, and $F_2$ is a kernel condition modulo $\g^4$. On the filiform locus these have fixed dimensions. Gaussian elimination with nonzero pivot minors gives finitely many rational charts supplying adapted bases. Substituting their rational functions into the tests and clearing nonvanishing denominators gives polynomial tests on the original table. Taking the common refinement handles chart overlaps; the growth formula gives the same label on overlaps for every rational table. Equivalently one can perform the construction over any algebraically closed constant field of characteristic zero, using the cone defined by finite sums of local exponents as the algebraic label. This cone and the tail constraints are unchanged by an adapted change of basis over that constant field, so these labels also agree geometrically on overlaps.
\end{proof}

\begin{remark}[Candidate values and rational realization]\label{rem:candidates}
The set $S_n$ in Theorem~\ref{thm:uniformspectrum} is a computable finite superset of the spectrum on rational brackets.
The construction also computes polynomial tests for the labelled constructible pieces. It does not provide an algorithm
to decide whether each such piece contains a rational point. In particular, geometric nonemptiness of a piece does not
imply rational realization of its label. No decision procedure for determining the exact subset of $S_n$ attained over
$\Q$ is asserted here. The finiteness, common-denominator and gap conclusions below require only the candidate set.
\end{remark}

\begin{corollary}\label{cor:uniformgap}
In fixed dimension there is a common denominator for the excesses of all rational filiform algebras. For $n\ge5$ there is a positive $\epsilon_n$ such that every nonextremal filiform algebra admitting a rational structure satisfies $h\le H(n)-\epsilon_n$. In any rational polynomial one-parameter family on the affine line that is generically filiform, the excess on the rational filiform fibers is constant outside finitely many parameter values. More precisely, if the table entries have degree at most $e$ in the parameter, there are at most $C_ne$ exceptional rational filiform fibers, for an effective constant depending only on $n$.
\end{corollary}
\begin{proof}
Use a common denominator $L$ for $S_n$ and take $\epsilon_n=1/L$ since $H(n)$ is integral. Pulling back the constructible partition to the parameter line gives one cofinite part and finitely many remaining points. For a bound, collect the polynomials used by the decision partition in the original bracket coordinates and take $C_n$ to be the sum of their total degrees. Ignore identically zero pullbacks. All other tests retain their generic value except at roots of nonzero polynomials of total degree at most $C_ne$. 
\end{proof}

\subsection{The complete spectrum in dimension six}\label{subsec:sixspectrum}
\begin{proposition}\label{prop:sixspectrum}
For six-dimensional filiform Lie algebras over $\Q$, the set of values of $h$ is $\{0,1/2,1,2\}$. In de Graaf's notation the five isomorphism classes have the following values:
\[
\begin{array}{c|ccccc}
 \g&L_{6,14}&L_{6,15}&L_{6,16}&L_{6,17}&L_{6,18}\\ \hline
 h&1/2&1&0&2&0
\end{array}
\]
The corresponding pairs $(\dim[F_2,\g^2],\dim[\g^2,\g^2])$ are respectively $(2,1),(2,0),(1,1),(1,0),(0,0)$. Thus these ranks distinguish the five isomorphism classes. In particular the smallest positive excess in this dimension is $1/2$ and the gap below the maximum is one.
\end{proposition}
\begin{proof}
The list over $\Q$ follows from the characteristic-zero classification of \cite{dG07} by retaining class five. The displayed pairs follow by taking bracket spans in its five tables. The two Carnot entries are the graded models $Q_6$ and $L_6$. The table of $L_{6,15}$ is that of $\mathfrak m_2(6)$, treated in Theorem~\ref{thm:graded}, and $L_{6,17}$ is the case $k=2$ of Proposition~\ref{rem:L617}.

We give matching lattice bounds for $L_{6,14}$ independently of Theorem~\ref{thm:uniformspectrum}. Its nonzero basic brackets are
\[
 [x_1,x_2]=x_3,\quad [x_1,x_3]=x_4,\quad [x_1,x_4]=[x_2,x_3]=x_5,
 \quad [x_2,x_5]=x_6,\quad [x_3,x_4]=-x_6 .
\]
The final segments form the canonical flag, so any Lie lattice has a triangular basis with positive leading coefficients $t_i$. Under a unitriangular basis change the five coordinates $123,134,145,235,256$ stay equal to one (here $ijk$ means the coefficient along $k$ in the bracket of $i,j$). Indeed all corrections in the first three brackets have index strictly above their leading output; in the fourth bracket later inputs contribute only in the center, and in the fifth they contribute zero. Thus $t_it_j/t_k\ge1$ for each of the five triples. Fix $r>1$, let $d_i=\log_r t_i$, $s_{ijk}=d_i+d_j-d_k$, $e_i=d_i-w_i$ and $M_4=e_4+e_5+e_6$. Minkowski on $F_4$ gives $M_4\ge0$ at rescaled systole at least one in the coordinate box. The identity
\[
 8\Big(\sum_i e_i-\tfrac12\Big)
 =s_{123}+5s_{134}+2s_{145}+4s_{235}+3s_{256}+11M_4
\]
gives the lower bound $r^{16+1/2}$ for covolume in these coordinates.

For the upper bound take $r=s^4$ with $s$ a positive integer. Start with the diagonal Lie lattice having generators $s^{b_i}x_i$, where $b=(3,6,9,12,15,21)$. The bracket table gives $b_i+b_j\ge b_k$ throughout. Apply the rational automorphism $\exp(s^5\operatorname{ad}x_2)$, of determinant one. The covolume is $s^{66}$. To check the systole, write a lattice vector with integral generator coefficients $m_i$. Its first coordinate is $s^3m_1$. If $0<|m_1|<s$, its third coordinate $s^8(sm_3-m_1)$ has magnitude at least $s^8$; if $|m_1|\ge s$, the first coordinate already suffices. Now suppose $m_1=0$. A first nonzero coefficient at position $2,3$ or $4$ gives magnitude at least the required $s^{4w_i}$ there. If the first four coefficients vanish, the last two coordinates are $s^{15}m_5$ and $s^{20}(m_5+s m_6)$. For $0<|m_5|<s$ the latter has magnitude at least $s^{20}$; for $|m_5|\ge s$ the former suffices. If only $m_6$ is nonzero, the last coordinate is already large enough. Thus the rescaled systole is at least one. Consecutive fourth powers have bounded ratio. The Lie-lattice comparison gives the group upper bound and the corresponding lattice upper bound in the rational model. The classification over $\Q$ gives the same table for every rational form of this real algebra: among the five types only $L_{6,14}$ is both nonmetabelian and non-Carnot. This proves the assertion.
\end{proof}

\section{The upper endpoint in fixed dimension}\label{subsec:extremal}
We now determine the largest excess in a fixed dimension. Cornulier's central products show that the excess
can grow quadratically with dimension among general nilpotent algebras \cite[Remark~7.8]{Cor19}.
We shall obtain a sharp bound for the filiform class, where the nilpotency class is maximal, and construct an
algebra attaining the bound in every dimension.
The upper constructions below and the finite-scale lower bound for
$\mathfrak f_{n,k}$ directly estimate the systolic growth functions through
\eqref{eq:algebraization}. Their proofs do not use the cone-realization
theorem or quantitative nondivergence. The extension to all nilpotent
groups in Theorem~\ref{thm:globalbound} likewise requires no general
power-law theorem outside the filiform class.
Write $H(n)$ for the supremum of $h$ over real filiform Lie algebras of dimension $n$ admitting a rational structure.

\begin{theorem}\label{thm:extremal}
For every $n\ge5$, the supremum is attained and
\[
 H(n)=L(n):=\left\lfloor\frac{(n-2)^2}{8}\right\rfloor .
\]
\end{theorem}

\begin{proof}[Universal upper bound]
Choose a rational $x_1$ for which $[x_1,-]$ is nonzero on each consecutive pair of one-dimensional lower central quotients starting with $\g^2/\g^3$. Each requirement excludes a proper rational linear subspace since $[\g,\g^j]=\g^{j+1}$. Also take $x_1\notin\g^2$. Choose a rational $x_2$ independent of $x_1$ modulo $\g^2$.
The alternating bracket on $\g/\g^2$ has nonzero image in $\g^2/\g^3$, so $x_3=[x_1,x_2]$ spans that quotient. Set $x_{i+1}=[x_1,x_i]$ for $2\le i<n$. We refer to a basis obtained this way as a chain basis. It is rational and adapted to the lower central series.
Put $d_1=1$ and $d_i=\max\{i-1,(n-1)/2\}$ for $i\ge2$.
Along the chain $d_{i+1}\le d_i+1$; for $i,j\ge2$, $d_i+d_j\ge n-1\ge d_k$ for every $k$. Thus for square integers $N$ a fixed common multiple of the generators $N^{d_i}x_i$ spans a Lie lattice. Since $d_i\ge w_i$, its rescaled systole is bounded below uniformly. Consecutive squares have ratio tending to one. This gives
\[
 h\le U(n):=\sum_{j=1}^{n-1}\max\{0,(n-1)/2-j\}.
\]
The sum is $m(m-1)/2$ for $n=2m+1$, and $(m-1)^2/2$ for $n=2m$.
Thus $U(n)=L(n)$ unless $4\mid n$. It remains to improve the upper bound by $1/2$ when $n=2m$ with $m$ even.
Let $V=\Span_{\Q}(x_2,\ldots,x_m)$, and on $V$ take the coefficient of $x_n$ in the Lie bracket, a rational alternating form.
Since $\dim V=m-1$ is odd, its radical contains a nonzero rational vector $v$. Normalize its first nonzero coordinate to one, say at index $j$, and replace $x_j$ by $v$, keeping all other basis vectors. This triangular change in $V$ preserves adaptation to the lower central series and leaves the $x_n$ coordinate functional unchanged.
Assign $v$ weight $m-1$ in place of $m-1/2$, keeping all other weights. Every assigned weight still dominates the lower-central degree of its basis vector.

We check integrality in this new basis. For a bracket of $x_1$ with any vector of $V$, the output lies in $V+\Q x_{m+1}$ by the original chain relations. Its output weights are at most $m$, and every input weight sum is at least $1+(m-1)=m$. Bracketing $x_1$ with $x_i$ for $i\ge m+1$ uses the unchanged chain.
For two inputs other than $x_1$ or $v$, their weight sum is at least $2m-1$, the maximal output weight. The same holds for $v$ and $x_i$ with $i\ge m+1$. For $v$ and a second vector of $V$, the $x_n$ coefficient vanishes by construction, so all possible output weights are at most $2m-2$, below the input sum $(m-1)+(m-1/2)$. Finally $[v,v]=0$. The same square-integer lattice construction now gives $h\le U(n)-1/2=L(n)$. The next proposition supplies equality.
\end{proof}

\begin{proposition}\label{rem:L617}
For $2\le k\le (n-1)/2$, define $\mathfrak f_{n,k}$ by the chain brackets
$[x_1,x_i]=x_{i+1}$ for $2\le i<n$ and the additional central brackets
\[
 [x_i,x_{2k+1-i}]=(-1)^i x_n\qquad (2\le i\le k).
\]
Other brackets vanish apart from skew-symmetry. Then $h(\mathfrak f_{n,k})=(k-1)(n-2k)$.
For $k=2$ this recovers $h=n-4$, including de Graaf's $L_{6,17}$ in dimension six.
\end{proposition}

\begin{proof}
On $\langle x_2,\ldots,x_n\rangle$ the alternating form defining the additional brackets is supported on the antidiagonal $i+j=2k+1$, with coefficient $(-1)^i$ in either ordering. For the shift $D x_i=x_{i+1}$, $Dx_n=0$, it satisfies $\omega(Du,v)+\omega(u,Dv)=0$ by cancellation of consecutive signs. Also $x_n$ is in its radical. These observations give Jacobi. The extra brackets are central and of strictly greater lower-central degree than the sum of the input degrees. Thus the usual final segments are the lower central ideals; the canonical flag is the flag of final segments in the given rational basis.

We give a finite-scale lower bound for every Lie lattice. Let $q=2k$, $s=n-q\ge1$, and $F_i=\Span_{\R}(x_i,\ldots,x_n)$.
For $i\ge3$ we have $F_i=\g^{i-1}$. Also $F_2$ is the centralizer of $F_{n-1}$, since $[x_1,x_{n-1}]=x_n$ and $[F_2,F_{n-1}]=0$. Thus every $F_i$ is rational for the rational structure of any Lie lattice $\Lambda$: lower central ideals are defined over that structure, and so is the kernel defining the centralizer.
The subgroups $\Lambda\cap F_i$ are primitive in $\Lambda$. Successively lifting generators of their rank-one quotients gives a basis $f_i=t_i x_i\bmod F_{i+1}$ with $t_i>0$, where $F_{n+1}=0$.

Measure covolumes in the $x_i$ coordinates. Fix $r\ge1$ and suppose the rescaled systole is at least one. Write $a_i=t_i/r^{w_i}$ and $T_j=\prod_{i=j}^n a_i$. In $F_j$ the open coordinate box of radii $r^{w_i}$, $i\ge j$, contains no nonzero element of $\Lambda\cap F_j$. Minkowski's convex body theorem gives
\[
 T_j\ge1,\qquad \covol(\Lambda)=r^D\prod_{i=1}^n a_i .
\]
For $2\le i\le k$ all off-diagonal terms in $[f_i,f_{q+1-i}]$ vanish, since they have index sum greater than $q+1$. Consequently this bracket is $\pm(t_i t_{q+1-i}/t_n) f_n$. Its coefficient is a nonzero integer. Since $w_n-w_i-w_{q+1-i}=s$, this gives
\[
 \prod_{i=2}^{q-1}a_i\ \ge\ r^{(k-1)s}a_n^{\,k-1}.
\]
For $q\le j<n$, $[F_2,F_j]=0$, so $[f_1,f_j]$ has coefficient $t_1t_j/t_{j+1}$ along $f_{j+1}$ modulo $F_{j+2}$. This too is a positive integer. The chain degrees satisfy $1+w_j=w_{j+1}$, hence $a_1a_j\ge a_{j+1}$. Multiplication gives $a_1^s a_q\ge a_n$, whence
\[
 (a_1 T_q)^s\ \ge\ a_n T_q^{s-1}T_{q+1}\ \ge\ 1 .
\]
Combining the two products and $a_n=T_n\ge1$ proves
$\covol(\Lambda)\ge r^{D+(k-1)s}$ for each $\Lambda$ at each scale.

For the matching upper bound in the displayed model, take $d_i=w_i+s$ for $2\le i\le k$ and $d_i=w_i$ otherwise. The chain satisfies $d_1+d_j\ge d_{j+1}$, and each additional central bracket satisfies $d_i+d_{q+1-i}=d_n$. At every positive integer $r$, the basis $r^{d_i}x_i$ therefore spans a Lie lattice with rescaled systole at least one and covolume exactly $r^{D+(k-1)s}$. In particular the infimum over real Lie lattices in these coordinates is attained at integer scales. Equation~\eqref{eq:algebraization} gives the asserted growth.

Finally, writing $l=k-1$, the largest value of $l(n-2-2l)$ over the allowed integers is $\lfloor(n-2)^2/8\rfloor$, by taking an integer nearest $(n-2)/4$. This attains the universal upper bound in Theorem~\ref{thm:extremal} in every dimension.
\end{proof}

\subsection{The fixed-dimension bound for all nilpotent groups}\label{subsec:global}
The preceding bound also determines the largest possible total growth exponent when the nilpotency class
and the homogeneous dimension are allowed to vary. We shall prove this by explicit lattice constructions;
no power-law assertion for a general nilpotent group is required.

\begin{theorem}\label{thm:globalbound}
For $n\ge5$ the least real $E$ such that $\sigma_G(r)\preceq r^E$ for every simply connected $n$-dimensional nilpotent Lie group admitting a lattice is
\[
 E(n)=1+\frac{n(n-1)}2+\left\lfloor\frac{(n-2)^2}{8}\right\rfloor .
\]
The same least exponent works for all lattices in these groups. In every dimension it is attained up to growth equivalence. Each nonfiliform group and each of its lattices admit an upper bound with strictly smaller exponent.
\end{theorem}

\begin{proof}
For class $c\ge2$ put $f_c(j)=\max(j,c/2)$ and let $b_j=\dim(\g^j/\g^{j+1})$. In any rational structure a rational adapted basis with weights $f_c(j)$ gives a Lie lattice on square scales, after clearing fixed denominators: each pair of input weights sums to at least $c$ and each weight dominates the lower-central degree. By \eqref{eq:algebraization} the exponent $\sum b_j f_c(j)$ is an upper bound (compare \cite[Prop.~5.1]{Cor19}). There is at least one vector of each degree and a second vector of degree one. Assigning the remaining $n-c-1$ vectors the maximal cost $c$ gives the upper bound
\[
 M_n(c)=\sum_{j=1}^c f_c(j)+c/2+(n-c-1)c .
\]
This bound is nondecreasing in $c$ at fixed $n$ for $2\le c\le n-1$: in passing to $c+1$ one replaces an extra vector of cost $c$ by the new compulsory vector of cost $c+1$, and the remaining costs do not decrease.

Write $\delta_n=1/2$ for $4\mid n$ and zero otherwise. The sum in Theorem~\ref{thm:extremal} gives $E(n)=1+\sum_{j=1}^{n-1} f_{n-1}(j)-\delta_n$. For $c=n-3$ we have
\[
 E(n)-M_n(c)=4-c/2-\delta_n+\sum_{j=1}^c(f_{c+2}(j)-f_c(j))>0 ,
\]
since the first $\lfloor c/2\rfloor$ summands equal one and the others are nonnegative. Thus every class from two through $n-3$ is strictly below the claimed maximum. The abelian case has exponent $n$.

Suppose $c=n-2$. Besides one vector of each degree and a second of degree one there is a single extra vector, of degree $t$. We claim an upper bound
\[
 B(c)=\sum_{j=1}^c f_c(j)+c+1 .
\]
If $t\le c/2$ the original construction already suffices, since the two extra costs are $c/2$ each. Otherwise $t>1$, so the first layer has dimension two. Also $t\ne2$, since its exterior square maps onto the second layer. The only doubled layer above degree one is therefore $t\ge3$.

Choose rational $x$ of degree one for which each induced adjoint map from degree $j$ to degree $j+1$, $2\le j<c$, is nonzero. Each condition omits a proper linear subspace by the defining property of the lower central series. Choose $y$ independent of $x$ in degree one. The chain $y,[x,y],\ldots$ gives one vector in each degree through $t$: the first bracket is nonzero in degree two and the intervening domains are one-dimensional. Complete the vector in degree $t$ to a basis of that layer. If $t<c$, at least one of these two vectors has nonzero bracket with $x$ modulo $\g^{t+2}$. Use its actual iterated brackets to supply the remaining degrees $t+1,\ldots,c$. All choices are rational. This construction requires no compatibility between the incoming chain and the chosen outgoing chain at the doubled layer.

Assign $x$ weight $u=\max(1,c-t)$ and every other vector its weight $f_c(j)$. Along either actual chain, an adjoint step increases weight by at most one. At the doubled layer every bracket with $x$ is allowed, since $u+t\ge c$; the last layer is central. All input pairs omitting $x$ have total weight at least $c$. These inequalities again give admissible Lie lattices on square scales. The sum of weights is $\sum f_c(j)+t+u\le B(c)$. For $c=n-2$ this yields
\[
 E(n)-B(c)=1-\delta_n+\sum_{j=1}^c(f_{c+1}(j)-f_c(j))>0.
\]
All constructions work in the rational structure of any given lattice. Finally, class $n-1$ is exactly the filiform case. Its homogeneous dimension is $1+n(n-1)/2$; the upper bound and the matching lower example follow from Theorem~\ref{thm:extremal} and Proposition~\ref{rem:L617}. For a lattice in a maximizing group the same lower bound follows from $\sigma_G\preceq\sigma_\Gamma$. This proves sharpness in both assertions.
\end{proof}

\section{The structure of extremizers}\label{sec:extstructure}
\subsection{Growth over the standard filiform central quotient}\label{subsec:rankgrowth}
Let $L_d$ denote the standard filiform algebra, whose only basic brackets are $[x_1,x_i]=x_{i+1}$ for $2\le i<d$. Central extensions of this algebra have been studied by means of cocycles and automorphism orbits; see
\cite{MJ19}. We shall determine their systolic growth and use the resulting formula to describe some of the
algebras attaining the sharp bound.

\begin{theorem}\label{thm:rankgrowth}
Let $\g$ be an $n$-dimensional rational filiform Lie algebra, $n\ge5$, with $\g/Z(\g)\cong L_{n-1}$ over $\Q$. In the quotient let $B$ be the centralizer of its derived algebra, and let $A$ be the preimage of $B$ in $\g$. The bracket on $A$ is an alternating form with values in the one-dimensional center. If its rank is $2l$, then
\[
 h=l(n-2-2l),\qquad 0\le l\le\lfloor(n-2)/2\rfloor .
\]
Every rank on this list occurs. Within this class the global maximum of Theorem~\ref{thm:extremal} is attained precisely when $l$ is a nearest integer to $(n-2)/4$.
\end{theorem}

\begin{proof}
In a standard basis of $L_{n-1}$, $B$ is the abelian hyperplane spanned by the vectors starting with $x_2$: the bracket of $x_1$ with $x_3$ is nonzero since $n-1\ge4$. Thus $[A,A]\subseteq Z(\g)$. Take rational lifts $x,u$ of the first two standard generators. Replacing $x$ by $x+b u$ preserves their chain in the quotient after the second generator. We can choose rational $b$ so that $D=\operatorname{ad}(x+b u)|_A$ has $D^{n-2}u\ne0$. Indeed $D^{n-3}u$ always lifts the last quotient generator and differs from any fixed lift only by a central element. Its bracket with at least one of $x,u$ is nonzero because $\g^{n-1}\ne0$ and the two elements generate $\g$. With this choice put $z=D^{n-2}u$. The vectors $u,Du,\ldots,D^{n-2}u$ form a basis of $A$.

Write $[v,w]=\omega(v,w)z$ on $A$. Jacobi gives $\omega(Dv,w)=-\omega(v,Dw)$. The coefficients $c_j=\omega(u,D^ju)$ determine the matrix by $\omega(D^iu,D^ju)=(-1)^i c_{i+j}$. We have $c_j=0$ for even $j$ and for $j\ge n-2$. If all $c_j$ vanish we have $L_n$ and $h=0$. Otherwise let $R$ be the largest nonzero index. The first $R+1$ basis vectors have an invertible antitriangular pairing matrix, and all later basis vectors lie in the radical. Thus $R=2l-1$.

For $a=1,\ldots,(R-1)/2$ in turn, replace the current cyclic generator $u$ by $(1+bD^{2a})u$. This triangular rational substitution leaves $z$ fixed. It changes $c_j$ to $c_j+2b c_{j+2a}+b^2c_{j+4a}$. At $j=R-2a$ choose $b=-c_j/(2c_R)$, without changing the coefficients of higher index. This eliminates the coefficients below $R$. Finally rescale $u$ by $1/c_R$, also rescaling $z=D^{n-2}u$ so that the remaining coefficient in units of $z$ is one. In the resulting chain basis the only additional brackets are exactly the antidiagonal of Proposition~\ref{rem:L617}, with $k=l+1$. If $2k<n$ that proposition gives the formula. If $2k=n$, these same brackets have output degree equal to the sum of the input degrees, so the chain degrees define a Carnot grading and $h=0$. Conversely each of these bracket tables has standard central quotient and the asserted rank, including the abelian hyperplane case $l=0$. Completing the square in $l(n-2-2l)$ proves the last assertion.
\end{proof}

\begin{corollary}\label{cor:carnotquot}
The rank formula applies to every rational filiform algebra of dimension $n\ge5$ whose central quotient is Carnot over $\R$.
\end{corollary}
\begin{proof}
The center is the last lower central ideal. Passing to the associated graded of the central quotient therefore removes the last layer of $\operatorname{gr}\g$. By Vergne's classification \cite{Ver70,MJ19}, truncating either graded filiform model gives the standard model $L_{n-1}$ over $\C$. Consequently a Carnot central quotient $\mathfrak b$ is complex-isomorphic to $L_{n-1}$. To descend this assertion to $\Q$, its centralizer $C_{\mathfrak b}([\mathfrak b,\mathfrak b])$ is a rational abelian hyperplane $B$, since both properties hold after complexification. Choose rational $x\notin B$. Its adjoint action on $B$ is a single nilpotent Jordan block: over $\C$ it is a nonzero scalar multiple of the standard shift, since $B$ is abelian. A rational cyclic vector for this operator gives a standard chain basis of $\mathfrak b$ over $\Q$. Theorem~\ref{thm:rankgrowth} now applies.
\end{proof}

\begin{theorem}\label{cor:rankjump}
Consider polynomial one-parameter families of rational $n$-dimensional filiform brackets with Carnot central quotient and fixed associated graded algebra $L_n$, for $n\ge5$. Write $m=\lfloor(n-3)/2\rfloor$, $p(j)=j(n-2-2j)$ and $H=\lfloor(n-2)^2/8\rfloor$. The possible pairs of generic and special excesses are exactly
\[
 (p(b),p(a)),\qquad 0\le a\le b\le m .
\]
In particular the largest decrease is $H$, and the largest increase (allowing zero change) is $H-p(m)$. Both bounds are attained.
\end{theorem}
\begin{proof}
In the normal forms of Theorem~\ref{thm:rankgrowth}, the range $0\le l\le m$ gives precisely the standard associated graded algebra: every extra bracket then strictly raises degree. The only remaining case, $2l+2=n$, is a nonstandard Carnot algebra. Indeed the centralizer of its penultimate lower central ideal is an abelian hyperplane in $L_n$, whereas in this case that centralizer has nonzero internal bracket for $n\ge6$: it contains $x_3$ and a vector $x_2+c x_1$ centralizing $x_{n-1}$ with $c\ne0$, whose bracket with $x_3$ has nonzero $x_4$ coefficient.

Under specialization the rank of the alternating form on $A$ can only drop. To see this with moving subspaces, the center is the kernel of the adjoint map and has constant dimension one. In the quotient the derived algebra is the image of the bracket and has constant dimension; its centralizer is the kernel of the bracket map into the space of linear maps from that derived algebra to the quotient. Its dimension is constant by Corollary~\ref{cor:carnotquot}. These spaces and the preimage $A$ consequently have local bases regular at the specialization point (row reduction using nonvanishing minors). In such bases the minors of the alternating form specialize, proving $a\le b$.

Conversely take the shift and moment forms of Theorem~\ref{thm:rankgrowth}. Write $\omega_j$ for the form with sole moment $c_{2j-1}=1$ when $j>0$, and $\omega_0=0$. For $a<b$ use $(\omega_a+t\omega_b)z$ as the bracket on the hyperplane, keeping the chain unchanged. The shift is skew-adjoint for the entire pencil, giving Jacobi, and every extra bracket strictly raises degree. The largest nonzero moment gives rank $2b$ for $t\ne0$ and $2a$ at zero. Constant families realize $a=b$.

The maximum of $p$ on $[0,m]\cap\Z$ is $H$ by Proposition~\ref{rem:L617}; specialization to $a=0$ realizes the full decrease. For an increase, concavity gives $p(b)\ge\min(p(a),p(m))$ for $a\le b\le m$. Taking $b=m$ and $a$ at a maximum realizes $H-p(m)$.
\end{proof}

In dimension seven the ranks $0,2,4$ give excesses $0,3,2$. Thus there are specializations $2\to3$ and $3\to0$ with fixed graded algebra. In dimension eight the corresponding excesses are $0,4,4$, so only downward changes occur. In dimension nine the pairs $6\to5$ and $3\to6$ give both directions even with non-Carnot special and generic fibers. In general $p(m)=n-4$ in even dimension and $(n-3)/2$ in odd dimension. Hence the maximal increase and decrease both grow as $n^2/8$.

\subsection{Extremizers with successive non-Carnot central quotients}\label{subsec:deep}
For a filiform algebra, quotienting by its one-dimensional center deletes the last vector of a chain basis. We show that the first Carnot algebra obtained by iterating this operation on an extremizer can occur arbitrarily late, even when the associated graded algebra is standard.

\begin{theorem}\label{thm:deep}
Fix $n\ge8$, put $l=\lfloor n/4\rfloor$, $q=2l+2$ and $T=\min(q-5,n-q)$. For each $1\le t\le T$ there is a rational filiform algebra of dimension $n$ with associated graded algebra $L_n$ and excess $H(n)$ for which exactly $t+1$ successive quotients by the center are needed to reach a Carnot algebra. Together with the example of Proposition~\ref{rem:L617}, this gives at least $T+1$ pairwise nonisomorphic extremizers. In particular for $n=4d\ge8$ the number is at least $2d-2$.
\end{theorem}

\begin{proof}
Start with $\mathfrak f_{n,l+1}$ and set $p=n-t$. Add the following terms to its bracket table, extending by skew-symmetry:
\[
 [x_2,x_j]_{\rm add}=x_{p+j-3}\qquad(3\le j\le t+3).
\]
The inequalities $p\ge q$ and $t+3\le q-2$ separate the added inputs and outputs. On $F_2=\langle x_2,\ldots,x_n\rangle$ the whole bracket takes values in $F_p$, and $[F_2,F_p]=0$, so Jacobi holds there. The shift $\operatorname{ad}(x_1)$ is a derivation of the added bracket: on $(x_2,x_j)$ with $j\ge3$ it shifts its output until it reaches $x_n$, and pairs of indices at least three have zero added bracket. It was already a derivation of the original bracket. This proves Jacobi on the whole algebra. Each added term raises lower-central degree strictly, since its output degree exceeds the sum of its input degrees by $p-4>0$. The original chain survives, giving the usual lower central filtration and graded algebra $L_n$.

For the lower bound, all added brackets have input index sum at most $t+5\le q$, strictly below the antidiagonal $q+1$. Thus in any triangular lattice basis the brackets $[f_i,f_{q+1-i}]$ for $2\le i\le l+1$ have exactly the same central coefficients as in Proposition~\ref{rem:L617}: changing either input by later terms cannot introduce an added bracket. Also $[F_2,F_q]=0$. In particular $F_2$ is still the centralizer of $F_{n-1}$, so the triangular lattice basis exists for every Lie lattice, and all the chain and box inequalities used in that proposition apply verbatim. They give $h\ge l(n-q)$. Since $l$ is a nearest integer to $(n-2)/4$, this is $H(n)$, and the universal upper bound gives equality.

After deleting at least one central coordinate, the entire original antidiagonal disappears. In every truncation ending at $x_N$ with $p\le N<n$, the bracket $[x_2,x_3]=x_p$ survives. The centralizer of the penultimate lower central ideal $F_{N-1}$ in this quotient is exactly $F_2$: the added bracket with $x_{N-1}$ vanishes because $N-1\ge p-1\ge q-1>t+3$, while $[x_1,x_{N-1}]=x_N$. This characteristic hyperplane is nonabelian. In $L_N$ the corresponding centralizer is abelian. The quotient still has associated graded algebra $L_N$, so it cannot be Carnot. At $N=p-1$ all added brackets disappear and the quotient is $L_{p-1}$. The starting algebra is itself non-Carnot by the same centralizer test. Thus the first Carnot quotient occurs after $n-p+1=t+1$ steps. This number is invariant under isomorphism. For the original maximizing antidiagonal alone it is one; when $n=4d$ we have $T=2d-3$, giving the stated count.
\end{proof}

\subsection{Intrinsic tests for equality}\label{subsec:equalitytests}
Write $H=H(n)=\lfloor(n-2)^2/8\rfloor$, $n\ge5$. Let $\pi_*=(F_i)$ be the canonical flag, $F_1=\g$, $F_2=\{x:[x,\g^2]\subseteq\g^4\}$ and $F_i=\g^{i-1}$ for $i\ge3$, with $F_{n+1}=0$. Let $C$ be the cone generated by the weights $\mathfrak X^+_{\pi_*}$ of regular semi-invariants on the normalized bracket orbit closure (Section~\ref{subsec:orbits}). The coordinates of each character refer to the successive one-dimensional flag quotients; changes of adapted basis leave this cone unchanged.

\begin{theorem}\label{thm:intrinsicmax}
A rational filiform algebra attains the global bound of Theorem~\ref{thm:globalbound} if and only if $C$ meets the rational affine slice
\[
 \nu_1=1,\qquad \nu_1\ge\nu_2\ge\cdots\ge\nu_n,\qquad
 \langle\nu,w\rangle=-H,\qquad w=(1,1,2,\ldots,n-1).
\]
Equivalently, there is a single nonzero regular semi-invariant of integral weight $\mu$ on that normalization with $\mu_1>0$, $\mu_1\ge\cdots\ge\mu_n$, and $-\langle\mu,w\rangle=H\mu_1$.
\end{theorem}
\begin{proof}
Take a finite set $\mu^s$ of integral weights generating $C$ as a cone, and let $S_i$ be the indicator vector of the final segment starting at $i$. By Theorem~\ref{thm:filiform}, minimizing $\langle{\bf1},e\rangle$ subject to $\langle S_i,e\rangle\ge0$ and $\langle\mu^s,e\rangle\ge-\langle\mu^s,w\rangle$ gives $h$. Its rational dual maximizes $-\langle\nu,w\rangle$, subject to
\[
 \nu=\sum_s a_s\mu^s,\qquad {\bf1}=\nu+\sum_i b_i S_i,\qquad a_s,b_i\ge0 .
\]
In particular $b_1=1-\nu_1$ and $b_i=\nu_{i-1}-\nu_i$ for $i\ge2$. When $h=H>0$, strong duality gives rational optimal multipliers, and complementary slackness gives $b_1=0$ since the primal slack on $S_1$ is $H$. Conversely a point of the slice gives dual value $H$ and the universal upper bound forces equality. A nonempty rational slice has a rational point with rational nonnegative coefficients $a_s$; clearing denominators and multiplying the corresponding semi-invariants gives the asserted single weight. Dividing an integral certificate by $\mu_1$ gives the converse. All filiform algebras in fixed dimension have the same $D$, so this tests the total exponent as stated.
\end{proof}

Given generators of $C$, the test amounts to nonnegative linear feasibility with rational coefficients. It is an equality case of the earlier duality theorem; finding the weight cone remains the invariant-theoretic part of the computation. The following tests can avoid that step.

\begin{proposition}\label{prop:bracketmax}
Choose an integer $l$ nearest to $(n-2)/4$ with $1\le l$ and $q=2l+2<n$. Suppose $[F_i,F_j]=0$ whenever $i,j\ge2$ and $i+j\ge q+2$, and
\[
 [F_i,F_{q+1-i}]=F_n\qquad(2\le i\le l+1).
\]
Then the algebra is extremal.
\end{proposition}
\begin{proof}
The second condition gives a nonzero pairing of the two successive flag lines into $F_n$: changing a lift adds a bracket of index sum at least $q+2$, which vanishes. In an adapted lattice basis with positive diagonal entries $t_i$, its nonzero integral coefficient along the last generator is a fixed nonzero scalar times $t_it_{q+1-i}/t_n$. Also $[F_2,F_q]=0$. For $j\ge q$ with $j<n$, $[\g,F_j]=F_{j+1}$, so the induced bracket of $\g/F_2$ with $F_j/F_{j+1}$ in $F_{j+1}/F_{j+2}$ is nonzero. These are exactly the pairing and chain estimates of Proposition~\ref{rem:L617}, up to fixed positive factors. Applying the same covolume estimate to the flag gives $h\ge l(n-q)=H$; Theorem~\ref{thm:extremal} gives the reverse inequality. In the tables of Proposition~\ref{rem:L617} and Theorem~\ref{thm:deep} the displayed tail flag is canonical: $[x_2,\g^2]\subseteq\g^4$ and $[x_1,x_3]=x_4\notin\g^4$. Both constructions satisfy the two tests whenever their chosen $l$ maximizes the excess.
\end{proof}

\begin{proposition}\label{prop:rankobstruction}
Let $n=2m\ge6$. In any rational chain basis as in the upper-bound proof of Theorem~\ref{thm:extremal}, let $\rho$ be the nullity of the $x_n$-coordinate of the bracket restricted to $V=\langle x_2,\ldots,x_m\rangle$. Put $\epsilon=(m-1)\bmod 2$. Then
\[
 h\le H(n)-(\rho-\epsilon)/2 .
\]
In particular, extremality requires maximal possible rank on $V$ in every such chain basis.
\end{proposition}
\begin{proof}
Row-reduce a rational basis of the radical and replace all its pivot vectors in $V$ by the echelon vectors, preserving the lower-central filtration. In the universal weight construction give each of these $\rho$ vectors weight $m-1$ and leave all other weights as before. The brackets with $x_1$ are allowed since $[x_1,V]\subseteq V+\Q x_{m+1}$. A lowered vector paired with a vector of degree at least $m$ has input sum at least $2m-1$. Within $V$, any pair involving a lowered vector has zero $x_n$ coefficient and input sum at least $2m-2$, even if both inputs were lowered. These checks give the upper bound $(m-1)^2/2-\rho/2$. Its value at the least possible nullity $\epsilon$ is $H(n)$. The nullity is a basis-dependent test; the quantified necessary condition is intrinsic.
\end{proof}

\begin{theorem}\label{thm:abeliancodim}
Let $\alpha$ be the largest dimension of an abelian subalgebra of $\g_\C$, and put $a=n-\alpha$. For an extremal filiform algebra of dimension $n\ge5$,
\[
 a\ge\lceil n/4\rceil .
\]
This is sharp in every dimension. If the central quotient is Carnot, then more precisely
\[
 h=(a-1)(n-2a).
\]
Within this class extremality is equivalent to $a-1$ being a nearest integer to $(n-2)/4$.
\end{theorem}

\begin{proof}
We first justify the use of $\alpha$ over $\C$. In a complex solvable Lie algebra a largest abelian subalgebra can be chosen to be an ideal \cite{BC12}: the connected algebraic closure of the inner group acts on the projective variety of abelian subspaces of that dimension and has a fixed point. An abelian ideal of codimension $a\ge2$ in a filiform algebra must be $F_{a+1}$ by Lemma~\ref{lem:filideals}; its abelianity descends to $\Q$. An abelian ideal of codimension one gives the standard model: a generator outside the ideal acts by a single nilpotent Jordan block there, since the nilpotency class is $n-1$. The standard model has $h=0$ (the rational descent is the centralizer argument in Corollary~\ref{cor:carnotquot}, applied to the model itself). Thus for an extremizer we may take $a\ge2$.

In even dimension $n=2m$ use $V=\langle x_2,\ldots,x_m\rangle$ and the form of Proposition~\ref{prop:rankobstruction}. An extremizer has maximal possible rank on $V$. The intersection with the abelian tail $F_{a+1}$ is isotropic and has dimension at least $m-a$ in a chain basis. A maximal-rank alternating form in dimension $m-1$ has isotropic spaces of dimension at most $\lceil(m-1)/2\rceil$. This gives $a\ge\lceil n/4\rceil$.

For $n=2m+1$ use $V=\langle x_2,\ldots,x_{m+1}\rangle$, $U=\langle x_2,\ldots,x_m\rangle$, and let $\omega$ be the $x_n$ coefficient of the bracket on $V$. We claim $\operatorname{rad}\omega\cap U=0$ at equality. Otherwise choose a nonzero rational vector in that intersection and substitute it for the basis vector at its leading index in $U$. Reduce its universal weight from $m$ to $m-1/2$. This still dominates its degree. Its bracket with $x_1$ has output in $V$ of weight at most $m$; with the other vectors of $V$ its output weight is at most $2m-1$ since the central coordinate vanishes. With any later vector the input weight sum exceeds $2m$. For unchanged pairs involving $x_1$, the outputs of chain steps still have allowed weights, since re-expansion inside $U$ introduces weights at most $m$. All remaining pairs have input sum at least $2m$. Thus the square-scale construction saves $1/2$ on the sharp odd-dimensional bound, proving the claim. In particular the radical has dimension at most one, so the rank is maximal. The isotropic space $V\cap F_{a+1}$ has dimension at least $m+1-a$, at most $\lceil m/2\rceil$. This gives the same bound on $a$.

In the normal forms of Theorem~\ref{thm:rankgrowth}, with rank parameter $l$, the tail $F_{l+2}$ is abelian, since the first two distinct indices in it already have sum greater than $2l+3$. When $l>0$, $[x_{l+1},x_{l+2}]\ne0$, so the next larger tail fails to be abelian. An abelian hyperplane would give the standard model, which has rank parameter zero. Consequently $a=l+1$, also valid for the standard model itself. The rank formula proves the stated equality criterion. Choosing the smaller nearest integer to $(n-2)/4$ gives $l+1=\lceil n/4\rceil$ in each residue class and attains the bound.
\end{proof}

The codimension test alone is insufficient for arbitrary central quotients. In dimension eight compare $\mathfrak f_{8,2}$ with the algebra having the same chain and all extra brackets $[x_2,x_j]=x_{j+2}$ for $3\le j\le6$. In the latter $F_3$ is abelian but the centralizer of $F_7$ is the nonabelian $F_2$, so it is not the standard model and has no abelian hyperplane. Both algebras thus have $a=2$. Their excesses are respectively $4$ and at most $1$: in the second table increase just the degree of $x_2$ by one in the diagonal lattice construction. More generally no metabelian filiform algebra can be extremal for $n\ge9$, since its derived algebra is abelian of codimension two.

\subsection{Sharp bounds under an abelian codimension constraint}\label{subsec:profile}
Let $H(n,A)$ be the largest excess among rational filiform algebras of dimension $n$ whose complexification contains an abelian subalgebra of codimension at most $A$.
\begin{theorem}\label{thm:abprofile}
For $n\ge5$ and $1\le A\le n$ put $k=\min(A,\lceil n/4\rceil)$. Then
\[
 H(n,A)=(k-1)(n-2k).
\]
For $A\le\lceil n/4\rceil$ the same maximum holds with codimension exactly $A$ for a largest abelian subalgebra. In particular the largest excess among metabelian filiform algebras is $n-4$.
\end{theorem}
\begin{proof}
For $A=1$ only the standard model occurs. Assume $2\le A\le\lceil n/4\rceil$. Then $F_{A+1}$ is abelian: a largest abelian ideal either contains this tail by Lemma~\ref{lem:filideals}, or is a hyperplane containing the derived algebra. Use a rational chain basis of Theorem~\ref{thm:extremal}. Put $b=2A-2$, $u=n-1-b$ and assign
\[
 d_1=1,\qquad d_i=u\ (2\le i\le A),\qquad d_i=\max(i-1,b)\ (i\ge A+1).
\]
Here $u\ge b$ follows from $n\ge4A-3$. All weights dominate their lower-central degrees and the chain steps increase weight by at most one. Two inputs in $F_{A+1}$ commute. Every other pair omitting $x_1$ has weight sum at least $u+b=n-1$, the largest output weight. Clearing fixed denominators gives diagonal Lie lattices at integer scales. Their excess is
\[
 \sum_{i=2}^{A}(u-i+1)+\sum_{j=A}^{2A-3}(2A-2-j)
 =(A-1)(n-2A).
\]
The model $\mathfrak f_{n,A}$ has precisely this excess and its largest abelian subalgebra has codimension $A$ by Theorem~\ref{thm:abeliancodim}. For $A\ge\lceil n/4\rceil$ the example at the threshold is still admissible and already realizes the global maximum. Finally every metabelian filiform algebra has abelian derived algebra $F_3$, and $\mathfrak f_{n,2}$ is metabelian.
\end{proof}

\begin{proposition}\label{prop:profilematrix}
Assume $A\ge2$, $n\ge4A-2$, and $F_{A+1}$ abelian. In any rational chain basis put $P=\langle x_2,\ldots,x_A\rangle$, $W=\langle x_{A+1},\ldots,x_{2A-1}\rangle$. Let $s$ be the nullity of the $(A-1)$-square matrix of the $x_n$ coefficient of $[P,W]$. Then
\[
 h\le (A-1)(n-2A)-\eta s,\qquad
 \eta=\min\{1,(n-4A+3)/2\}.
\]
In particular equality in Theorem~\ref{thm:abprofile} forces this matrix to be invertible in every rational chain basis.
\end{proposition}
\begin{proof}
Use the preceding weights, so $u-b=n-4A+3>0$. Take a rational echelon basis of the left kernel in $P$. Replace the original basis vector at each pivot by its echelon vector and give the new vector weight $u-\eta$. This preserves the lower-central filtration. Their weights still dominate their degrees since $u-\eta\ge b\ge A-1$. Brackets of $x_1$ with $P$ land in $P+\Q x_{A+1}$, with weight at most $u$. The remaining chain brackets are unchanged. Within $P$ the sum is at least $2u-2\eta\ge u+b$. Between a lowered input and $W$ the central coordinate is zero, so the output weight is at most $n-2$ and the input sum is at least $u+b-\eta\ge n-2$. Inputs beyond $W$ have weight at least $b+1$. For all other pairs the previous weight inequalities still hold. On square scales these admissible weights save $\eta s$ in covolume exponent. No invariance of the individual matrix under changes of chain is needed: each choice yields an upper bound.
\end{proof}

\subsection{A polynomial obstruction in the metabelian case}\label{subsec:shearprofile}
In the metabelian case the maximum is $n-4$. The rank test of Proposition~\ref{prop:profilematrix} over all rational or even real chains need not detect failure of equality. We first record why complex chains can also exclude equality.

\begin{lemma}\label{lem:complexweights}
Let a complex basis of the complexified filiform algebra be adapted to the canonical flag. If rational weights $d_i\ge w_i$ satisfy $d_i+d_j\ge d_k$ on the support of the bracket in that basis, then $h\le\sum_i(d_i-w_i)$ for the original rational algebra.
\end{lemma}
\begin{proof}
Choose a positive integer $L$ clearing denominators. Acting on the complex bracket tensor by $\operatorname{diag}(t^{Ld_i})$ gives polynomial coordinates at $t=0$. This arc in the orbit closure has generic point in the open orbit. Its lift to the normalization extends over $\C[[t]]$ by finiteness of the normalization and the valuative criterion for properness. Each regular semi-invariant of weight $\mu$ restricts along the lifted arc to a nonzero constant times $t^{L\langle\mu,d\rangle}$, so $\langle\mu,d\rangle\ge0$. The complex adapted basis belongs to the same complex triangular orbit as a rational adapted basis. Thus $d\in\CSI(\pi_*)$ and $d_i\ge w_i$ gives all flag inequalities. Theorem~\ref{thm:filiform} gives the claimed bound.
\end{proof}

\begin{proposition}\label{prop:metashear}
Let $\g$ be rational metabelian filiform of dimension $n\ge6$, and set $N=n-3$. In a rational chain with $x_2\in F_2$, let $D=\operatorname{ad}(x_1)|_{F_3}$ and write $\operatorname{ad}(x_2)|_{F_3}=P(D)$ with $P\in z^2\Q[z]/(z^{N+1})$. Put
\[
 C_N(s)=[y^N]P\big((z+sP(z))^{\langle-1\rangle}(y)\big),
\]
where the inverse is under composition modulo $y^{N+1}$. If $C_N$ has a complex zero, then $h\le n-5$. In particular $h=n-4$ requires $C_N$ to be a nonzero constant. If $P$ has order $r<N$ and $r-1$ divides $N-1$, then $h\le n-5$.
\end{proposition}
\begin{proof}
The chain is chosen as in Theorem~\ref{thm:extremal}, with the second generator in the canonical hyperplane. The derived algebra $F_3$ is abelian, so the two adjoints commute there. The regular nilpotent $D$ has cyclic basis $x_3,\ldots,x_n$, and its commutant consists of polynomials in $D$. Since $[F_2,F_3]\subseteq F_5$, the polynomial has order at least two or is zero. Replace $x_1$ by $x_1+s x_2$ and keep $x_2$. The new shift $Y=D+sP(D)$ has the same leading term as $D$, so the new chain is adapted for every complex $s$. On its tail, the second adjoint is the displayed polynomial in $Y$. If its degree drops to at most $N-1$, give $x_2$ weight $N-1$ in the new chain and all others their lower-central degrees. A shift of at most $N-1$ in the bracket with $x_2$ is allowed; brackets inside the tail vanish. Lemma~\ref{lem:complexweights} gives $h\le N-2=n-5$.

For clarity, formal Lagrange inversion gives the finite coefficient identity
\[
 [s^j]C_N(s)=\frac{(-1)^j}{j+1}\binom{N+j}{j}
 [z^{N+j}]P(z)^{j+1}\qquad (j\ge0).
\]
Indeed first take $N^{-1}[z^{N-1}]P'(z)(1+sP(z)/z)^{-N}$ and differentiate $P^{j+1}$ to obtain the displayed expression. If $P$ starts with $p_r z^r$ and $J=(N-1)/(r-1)$ is integral with $r<N$, the coefficient for $j=J-1\ge1$ is a nonzero multiple of $p_r^J$ because $rJ=N+J-1$. Hence $C_N$ is nonconstant and has a complex zero.
\end{proof}

For the seven-dimensional algebra 123457H of Section~\ref{subsec:Qi}, $N=4$ and $P=z^2+z^4$. The displayed formula gives $C_4(s)=1+5s^2$. We check the full real-chain condition, including changes of both generators. On $F_3$ arbitrary real generators of a chain act as $Y=aD+bP(D)$ and $Z=cD+dP(D)$ with $a(ad-bc)\ne0$: derived corrections act trivially and a regular shift requires $a\ne0$. Then $Z=(c/a)Y+((ad-bc)/a)P(D)$. Its coefficient of $Y^4$ is $(ad-bc)a^{-5}C_4(b/a)$, nonzero in every real chain. This coefficient is exactly the $x_7$ coordinate of the bracket of the second and third chain vectors in that chain, since the third vector is cyclic. Thus even full rank in every real chain is insufficient. A complex zero of $C_4$ already gives $h\le2<3$, independently of the specific quartic calculation; Theorem~\ref{thm:mainQi} gives the sharper exact value $7/4$. The complex constant condition in Proposition~\ref{prop:metashear} is only necessary for equality.

\begin{theorem}\label{thm:metaextreme}
For a rational metabelian filiform algebra of dimension $n\ge5$, the following conditions are equivalent:
\[
 h=n-4,\qquad [F_2,\g^2]=Z(\g),\qquad \g\cong_{\Q}\mathfrak f_{n,2},
\]
where $F_2=\{x:[x,\g^2]\subseteq\g^4\}$. Thus the unrestricted maximum $H(n)$ is attained in this subclass exactly in dimensions $5$ through $8$, and only by the indicated isomorphism class.
\end{theorem}

\begin{proof}
Use $N=n-3$, $D$ and $P$ from Proposition~\ref{prop:metashear}; the cyclic description holds also for $n=5$. Since $F_3=\g^2$ is abelian, $[F_2,\g^2]=P(D)F_3$. Its image is exactly the center if and only if $P(z)=c z^N$, $c\ne0$. In that case rescaling the second generator and its chain by $1/c$ gives the table of $\mathfrak f_{n,2}$, with excess $n-4$ by Proposition~\ref{rem:L617}. If $P=0$ the algebra is standard and $h=0$. It remains to exclude order $r<N$. Order two is excluded by Proposition~\ref{prop:metashear}, since then $N\ge3$.

Suppose $3\le r<N$, put $p=N-r+1\ge2$, and let $B=P(D)/c_r$ where $c_r$ is the leading coefficient at order $r$. Keep $x_1,x_2$ and put
\[
 f_{3+kr+i}=B^k D^i x_3\qquad(0\le i<r,\ k\ge0,\ 3+kr+i\le n).
\]
The leading coefficient of each vector at its original index is one, so this is an adapted rational basis. On the tail $B$ shifts by $r$ places, with zero beyond the end. The operator $D$ shifts by one except at the last vector of each block of $r$ vectors. At the first such index $j=r+2$ the largest possible shift is $n-j=p$, and at later block ends it is strictly smaller.

For this basis minimize $\sum_i(d_i-w_i)$ subject to its support inequalities $d_i+d_j\ge d_k$ and all flag inequalities $\sum_{i\ge j}(d_i-w_i)\ge0$. Its minimum is an upper bound for $h$: the diagonal scaling argument in Lemma~\ref{lem:complexweights} uses only the support inequalities to put a rational feasible $d$ in $\CSI(\pi_*)$. The flag inequalities then give feasibility in Theorem~\ref{thm:filiform}. The inequality for $j=1$ bounds the objective below, so the nonempty rational program attains a rational minimum.

The point $d^*=(p,r,w_3,\ldots,w_n)$ is feasible with excess $N-1$. If it minimized this program, duality and complementary slackness would express the all-ones vector as a nonnegative combination of tight constraint normals. The first two flag inequalities are strict. Only the bracket row $(1,r+2,n)$ can be tight among rows involving $x_1$: the first chain bracket is slack and every other shift by $D$ is smaller than $p$. Thus this row must have coefficient one, by the first coordinate (if absent there is already a contradiction). All bracket rows involving $x_2$ that remain are shifts $(2,j,j+r)$, whose coefficients must sum to one by the second coordinate.

On the tail let $b_j$ be the contribution from bracket normals. The nonnegative tail multipliers contribute a nondecreasing sequence, so $b_3,\ldots,b_n$ must be nonincreasing. In the first block $3,\dots,r+2$ no shift by $r$ has an incoming term. The first-generator row contributes $+1$ at $r+2$, so $b_{r+2}\ge1$. At each of the $r-1$ preceding coordinates only an outgoing second-generator row could supply $b_j\ge1$. This requires total coefficient at least $r-1>1$, a contradiction. Thus $h<N-1=n-4$. Comparing with Theorem~\ref{thm:extremal} proves the final assertion.
\end{proof}

Even the nonzero-constant condition of Proposition~\ref{prop:metashear} is insufficient. In dimension seven take the chain and $P(z)=z^3+z^4$. These brackets give a Lie algebra since the two adjoints commute on the abelian tail. Here $C_4(s)=1$ identically: substitution of the inverse of $z+sP(z)$ changes $P$ only in degrees at least five. Yet $P(D)F_3$ has dimension two. Explicitly replace $x_6$ by $x_6+x_7$. In addition to the chain the support now consists of $(1,5,7),(2,3,6),(2,4,7)$. The excess vector $(3,11,-1,-1,2,0,0)/5$ satisfies the support and flag inequalities and yields $h\le14/5<3$.

\subsection{\texorpdfstring{Equality when $[F_i,F_j]=0$ for large $i+j$}{Equality under a bracket vanishing condition}}\label{subsec:lastdiag}

\begin{theorem}\label{thm:lastdiag}
Put $A=\lceil n/4\rceil$ for $n\ge5$. Suppose the canonical flag satisfies
\[
 [F_i,F_j]=0\qquad(i,j\ge2,\quad i+j\ge2A+2).
\]
Then $h=H(n)$ if and only if
\[
 [F_i,F_{2A+1-i}]\ne0\qquad(2\le i\le A).
\]
The spaces $F_i$ in both conditions are characteristic.
\end{theorem}

\begin{proof}
At index sum $2A+1$, Jacobi and $[\g,F_i]\subseteq F_{i+1}$ show that each bracket space is central. Each pairing factors through the two successive flag lines. Thus nonvanishing of all the pairings implies equality by Proposition~\ref{prop:bracketmax} with $l=A-1$. Here $A-1$ is a nearest integer to $(n-2)/4$.

Conversely, choose a rational chain basis adapted to the canonical flag and put $P=\langle x_2,\ldots,x_A\rangle$, $W=\langle x_{A+1},\ldots,x_{2A-1}\rangle$. The hypothesis makes $F_{A+1}$ abelian. The matrix of the central coordinate of $[P,W]$, with columns in reverse order, is triangular: on its diagonal are the pairings with $i+j=2A+1$, and entries of larger index sum vanish. If $n\ge4A-2$, Proposition~\ref{prop:profilematrix} forces this matrix to be invertible at equality. The remaining case is $n=4A-3$. In the odd-dimensional proof of Theorem~\ref{thm:abeliancodim}, $V=P\oplus W$ has even dimension $2A-2$, so the central coordinate form on $V$ is nondegenerate at equality. Since $W$ is isotropic of half that dimension, its pairing with $P$ is nonsingular. This again forces every diagonal entry to be nonzero.
\end{proof}

\begin{corollary}\label{cor:extmoduli}
In every dimension $n\ge9$ there exists a rational polynomial one-parameter family of filiform algebras with the same central quotient and associated graded algebra $L_n$. Its excess is $H(n)$ precisely for parameters $t\notin\{0,-1\}$. The extremal fibers have nonabelian derived algebra and distinct rational parameters give pairwise nonisomorphic extremal fibers even over $\C$.
\end{corollary}

\begin{proof}
Put $A=\lceil n/4\rceil\ge3$. Start with the chain and add the following contributions, adding their coefficients at any shared input:
\[
 [x_2,x_j]_{\rm first}=x_{n+j-(2A-1)}\quad(3\le j\le2A-1),
 \qquad [x_i,x_{2A+1-i}]_{\rm second}=t(-1)^i x_n\quad(2\le i\le A).
\]
On $F_2$ all outputs belong to $F_{n-2A+4}$, which commutes with $F_2$ since $n-2A+4\ge2A+1$. The shift is a derivation of the first contribution by the consecutive indices, and of the second by alternation of signs. These observations give Jacobi. The extra brackets strictly raise lower-central degree, hence the associated graded algebra is $L_n$. The flag is canonical since $[x_2,\g^2]\subseteq\g^4$, whereas $[x_1,x_3]=x_4$. Quotienting by the last chain vector removes all dependence on $t$. Every input of the extra brackets has index sum at most $2A+1$. The last antidiagonal has coefficients $1+t,-t,t,\ldots$. Theorem~\ref{thm:lastdiag} gives exactly the asserted equality locus. For $t\ne0$ the pair starting at $x_3$ belongs to the derived algebra and has nonzero bracket.

For distinctness, take the image of a chain basis adapted to the canonical flag under any isomorphism between two fibers. Its first generator is $a x_1+b x_2$ modulo $F_3$, and its second is $c x_2$ modulo $F_3$, with $ac\ne0$. Because the graded algebra is standard, its $j$-th vector for $j\ge2$ has coefficient $a^{j-2}c$ modulo $F_{j+1}$ in the target chain. In each bracket with $i+j=2A+1$ the higher-index corrections vanish. All such brackets therefore acquire the same factor $a^{2A-3}c^2$ as vectors measured in the target center. Hence the ratio of the second coefficient to the first, $-t/(1+t)$, is an isomorphism invariant wherever $t\ne-1$. This recovers $t$ on the entire extremal locus.
\end{proof}

For $n=10$, the additional brackets are $[x_2,x_3]=x_8$, $[x_2,x_4]=x_9$, $[x_2,x_5]=(1+t)x_{10}$ and $[x_3,x_4]=-t x_{10}$. For $t\ne0,-1$ the excess is eight. At $t=-1$ the derived algebra is still nonabelian, but Proposition~\ref{prop:profilematrix} gives $h\le15/2$.

\subsection{Testing the bracket on the canonical hyperplane}\label{subsec:pfext}
Put $A=\lceil n/4\rceil$, $l=A-1$, $q=2A$, and write $I=F_2$ and $z=x_n$ for a generator of $Z(\g)$. For $\lambda\in I_\C^*$ let $\omega_\lambda(u,v)=\lambda([u,v])$ on $I_\C$.

\begin{theorem}\label{thm:pfext}
For a rational filiform algebra of dimension $n\ge5$ the following tests hold.
\begin{enumerate}[label=\textup{(\alph*)}]
\item Extremality implies $\operatorname{rank}\omega_\lambda\ge2l$ for every complex $\lambda$ with $\lambda(z)=1$. In particular $\dim(I/Z(I))\ge2l$.
\item Suppose $[I,F_q]=0$. Form the alternating matrix $M(\lambda)$ of $\omega_\lambda$ on $I/F_q$ in any fixed basis. Then the algebra is extremal if and only if, as a polynomial identity,
\[
 \operatorname{Pf}M(\lambda)=c\,\lambda(z)^l\qquad(c\ne0).
\]
Equivalently, this identity decides the entire case $\dim(I/Z(I))=2l$; dimensions smaller than $2l$ cannot give equality. These statements impose no vanishing conditions on the individual entries of $M$.
\end{enumerate}
\end{theorem}

\begin{proof}
Choose a rational chain basis adapted to the canonical flag. Given $\lambda(z)=1$, replace $x_2$ by $y_2=x_2+\sum_{j=3}^n b_jx_j$ and define $y_i=(\operatorname{ad}x_1)^{i-2}y_2$. We can prescribe $\lambda(y_i)=0$ for every $2\le i<n$: starting with $i=n-1$ and descending, the next unused coefficient enters with coefficient $\lambda(x_n)=1$. Also $y_n=z$. Thus $\lambda$ on $I$ is precisely the last-coordinate functional of this complex chain. The rank obstructions in Proposition~\ref{prop:rankobstruction} and in the odd-dimensional proof of Theorem~\ref{thm:abeliancodim} apply over $\C$: their weight-lowering constructions in a complex adapted basis give upper bounds by Lemma~\ref{lem:complexweights}. At equality they require maximal rank on the span of $y_2,\ldots,y_m$ for $n=2m$, and on the span of $y_2,\ldots,y_{m+1}$ for $n=2m+1$. In the four cases $n=4A-3,4A-2,4A-1,4A$ these spaces have respective dimensions $2l,2l,2l+1,2l+1$. Their maximal alternating rank is $2l$, proving (a).

Under the extra hypothesis the form descends to the $2l$-dimensional quotient. Part (a) forces its Pfaffian to have no zero on the complex affine hyperplane $\lambda(z)=1$. A polynomial with this property is a nonzero constant there (restrict a nonconstant polynomial to a suitable affine line). Homogeneity gives the stated identity. The quotient basis multiplies the Pfaffian by a fixed nonzero scalar, so the test is intrinsic.

Conversely choose a reference chain with last vector $z$. For any Lie lattice choose an adapted triangular lattice basis $f_i=t_ix_i\bmod F_{i+1}$, $t_i>0$, as in Proposition~\ref{rem:L617}. On $I$ take the functional dual to the last vector in the basis $f_2,\ldots,f_n$. Its values on $\Lambda\cap I$ are integral and $\lambda(z)=1/t_n$. In the quotient basis supplied by $f_2,\ldots,f_{q-1}$ the pairing matrix has integral entries, so its nonzero Pfaffian has absolute value at least one. The Pfaffian change-of-basis formula and the identity in (b) therefore yield
\[
 \prod_{i=2}^{q-1}t_i\ \ge\ |c|^{-1}t_n^l .
\]
For the lattice lower bound, the sum of the paired input degrees over $2,\ldots,q-1$ is $l(q-1)$, whereas $l w_n=l(n-1)$. In the normalized variables of Proposition~\ref{rem:L617} the product gains $r^{l(n-q)}$. The chain inequalities for $j\ge q$ follow from $[I,F_q]=0$, and the same covolume estimate on the flag gives $h\ge l(n-q)=H(n)$. The universal bound gives equality.

Finally $Z(I)$ is an ideal of $\g$ by Jacobi. If $\dim(I/Z(I))=2l$, this ideal has codimension $q-1\ge3$ in $\g$, so Lemma~\ref{lem:filideals} identifies it with $F_q$. If $[I,F_q]=0$ but $Z(I)$ is larger, every quotient pairing is degenerate and the displayed test correctly fails.
\end{proof}

For an example beyond the index-sum hypothesis of Theorem~\ref{thm:lastdiag}, take $n=10$, the usual chain, and the additional brackets
\[
 [x_2,x_3]=2x_7,\quad [x_2,x_4]=2x_8,\quad
 [x_2,x_5]=[x_3,x_4]=x_9,\quad [x_3,x_5]=x_{10}.
\]
The added outputs commute with $I$, and the shift differentiates the table, giving Jacobi. Here $I=\langle x_2,\ldots,x_{10}\rangle$ and $[I,F_6]=0$, but $[F_3,F_5]\ne0$. On the basis $x_2,\ldots,x_5$ of $I/F_6$ the Pfaffian is $\lambda(x_9)^2-2\lambda(x_8)\lambda(x_{10})$. It fails the identity, hence $h<8$. In fact the standard last-coordinate form has rank two on this four-dimensional space, so Proposition~\ref{prop:rankobstruction} gives $h\le7$.

For larger $\dim(I/Z(I))$, part (a) can be checked by testing for a common zero of the order-$2l$ principal Pfaffians on $\lambda(z)=1$. It is only a necessary test there. For example the even-dimensional Carnot model $Q_n$ ($n\ge6$) has bracket on $I$ a central alternating form of rank $n-2$, directly from its table in the graded classification above. Thus (a) holds although $h=0$.

\section{Graded examples and residue fields}\label{sec:applications}
\subsection{\texorpdfstring{$\N$-graded filiform algebras}{N-graded filiform algebras}}\label{subsec:graded}
We use $\N$-graded filiform in the sense of \cite{Mil04,CHGN}: the rational Lie algebra has a
homogeneous basis $X_1,\dots,X_n$ with $[X_i,X_j]\in\Q X_{i+j}$, where $X_k=0$ for $k>n$.
The grading degree of $X_i$ is $i$. Its degree for the lower central series is instead $w_i$, with
$w=(1,1,2,\dots,n-1)$. In this section the \emph{support} of the structure tensor is recorded as the set
\[
  S=\{(i,j):\ 1\le i<j,\ i+j\le n,\ [X_i,X_j]\ne0\};
\]
we identify $(i,j)\in S$ with the coordinate $(i,j,i+j)$. As in the proof of Theorem~\ref{thm:filiform}, we write
$e=d-w$ and $M_k=\sum_{t\ge k}e_t$, and we use the same letters for linear forms and inequalities. Let $\Pi(S)\subset\R^n$
be the polyhedron of all $e$ with
\[
  A_{ij}:=e_i+e_j-e_{i+j}-[i\ge2]\ \ge\ 0\quad((i,j)\in S),\qquad M_k\ \ge\ 0\quad(1\le k\le n),
\]
where $[i\ge2]$ is $1$ if $i\ge2$ and $0$ if $i=1$. Here $\Pi(S)$ is written in the variables $e=d-w$; by the proof
below, $\Pi(S)=\Pi(\pi_*)-w$. Let $h(S)$ be the minimum of $\sum_te_t$ on $\Pi(S)$. The form $A_{1j}$ is the form $A_j$ of the proof of
Theorem~\ref{thm:filiform}. Let $q(S)$ be the largest $i$ such that $(i,j)\in S$ for some $j$. Since $i<j$ and
$i+j\le n$, we have $q(S)\le\lfloor(n-1)/2\rfloor$.

\begin{theorem}\label{thm:graded}
Let $\g$ be a filiform algebra of dimension $n\ge4$, $\N$-graded over $\Q$, and let $S$ be the support in a homogeneous basis as above. Then $h=h(S)$, and $\sigma_G\simeq\sigma_\Gamma\simeq r^{D+h(S)}$ for every lattice $\Gamma$ of $G$. Moreover:
\begin{enumerate}[label=\textup{(\alph*)},leftmargin=2em]
\item $h(S)\le q(S)-1\le\lfloor(n-3)/2\rfloor$.
\item If $n=2m+1$ and $(i,n-i)\in S$ for $2\le i\le m$, then $h(S)=m-1$.
\item If $n=2m\ge6$ and $(i,n-1-i),(i,n-i)\in S$ for $2\le i\le m-1$, then $h(S)=m-2$.
\item Let $n=2m+1\ge7$. If the pairs $(i,j)\in S$ with $i\ge2$ are exactly the pairs with $2\le i<j\le n-3$ and
$n-2\le i+j\le n$, then $h(S)=(n-4)/2$.
\item If $n\ge5$, $(2,j)\in S$ for $3\le j\le n-2$, and $q(S)=2$, then $h(S)=1$.
\end{enumerate}
\end{theorem}

\begin{proof}
We first identify $\pi_*$ and $\CSI(\pi_*)$, and then solve the linear program.

We first identify the flag. The subspace $\bigoplus_{k\ge3}\Q X_k$ contains $[\g_\Q,\g_\Q]$ and has codimension $2$, so it equals
$\g^2_\Q$. Inductively, $\g^k$ is spanned by $X_{k+1},\dots,X_n$ for $k\ge2$. The component of $\g^j=[\g,\g^{j-1}]$
along $X_{j+1}$ is spanned by $[X_1,X_j]$, and therefore $(1,j)\in S$ for $2\le j\le n-1$. In particular
$[X_1,X_3]\notin\g^4$, while $[X_2,X_k]\in\Q X_{k+2}\subset\g^4$ for $k\ge3$. Hence $\mathfrak c$ is spanned by
$X_2,\dots,X_n$, and $X$ is a rational basis adapted to $\pi_*$, with degrees $w=(1,1,2,\dots,n-1)$, and
$w_{i+j}-w_i-w_j=[i\ge2]$ for $i<j$.

We next determine the cone. Let $u\in U_{\pi_*}$ and $X'=Xu$, so that $X'_t\in X_t+\Span(X_{t+1},\dots,X_n)$. Then
$[X'_i,X'_j]\in[X_i,X_j]+\Span(X_{i+j+1},\dots,X_n)$ and $X_{i+j}\in X'_{i+j}+\Span(X'_{i+j+1},\dots,X'_n)$. So the
coefficient of $X'_{i+j}$ in $[X'_i,X'_j]$ is that of $X_{i+j}$ in $[X_i,X_j]$, and $(i,j,i+j)$ is a
$U_{\pi_*}$-invariant coordinate for every $(i,j)\in S$. By Lemma~\ref{lem:coord}(a), $\CSI(\pi_*)\subset K$, where
$K=\{d:\ d_i+d_j\ge d_{i+j}\ \text{for}\ (i,j)\in S\}$. Conversely, rescale the $X_k$ by rational numbers so that
$[X_i,X_j]=c_{ij}X_{i+j}$ with $c_{ij}\in\Z$, and let $d\in K\cap\Z^n$. Then $\Lambda_N=\bigoplus_k\Z N^{d_k}X_k$ is a Lie
lattice in $\g_\Q$ for every integer $N\ge1$, because
$[N^{d_i}X_i,N^{d_j}X_j]=N^{d_i+d_j-d_{i+j}}c_{ij}\cdot N^{d_{i+j}}X_{i+j}$, where the exponent is a non-negative integer
for $(i,j)\in S$, and the bracket is $0$ otherwise. The family $(\Lambda_N)$ has diagonal exponents $d$ along $\pi_*$,
since $\Lambda_N\cap F_t=\bigoplus_{k\ge t}\Z N^{d_k}X_k$. By Theorem~\ref{thm:SI}, $d\in\CSI(\pi_*)$. The rational
polyhedral cone $K$ is the closed convex cone generated by $K\cap\Z^n$, and $\CSI(\pi_*)$ is a closed convex cone, so
$K=\CSI(\pi_*)$. In the variables $e=d-w$ the inequalities of $K$ are the inequalities $A_{ij}\ge0$. Thus the linear
program of Theorem~\ref{thm:filiform} is $\min\{\sum_te_t:\ e\in\Pi(S)\}$, and $h=h(S)$. The assertions about systolic growth follow from Theorem~\ref{thm:filiform}.

For the upper bounds, let $q\ge1$ let $x^{(q)}$ be the indicator vector of $\{2,\dots,q\}$, and write $x=x^{(q)}$. It is
non-increasing on $\{2,\dots,n\}$, so $A_{1j}(x)=x_j-x_{j+1}\ge0$. If $(i,j)\in S$ and $i\ge2$, then $i\le q(S)$; so for
$q=q(S)$ we get $A_{ij}(x)=x_j-x_{i+j}\ge0$. The inequalities $M_k\ge0$ hold since $x\ge0$. This proves (a), and gives
the upper bounds in (b), (c) and (e), where $q(S)$ equals $m$, $m-1$ and $2$. In (d), let $x$ be $\frac12$ on
$\{2,\dots,n-3\}$ and $0$ elsewhere. The inequalities $A_{1j}\ge0$ and $M_k\ge0$ hold as before. For $(i,j)\in S$ with
$i\ge2$ one has $i,j\le n-3$ and $i+j\ge n-2$, whence $A_{ij}(x)=\frac12+\frac12-0-1=0$. The value is $(n-4)/2$. The upper
bound in (d) uses only that every pair of $S$ with $i\ge2$ is of the stated form, and the lower bound below uses only
that all these pairs lie in $S$.

For the lower bounds, we use the following identities. Each expresses the objective minus the claimed
minimum as a non-negative linear combination of the defining inequalities.
\begin{itemize}[leftmargin=2em]
\item[(b)] $\sum_te_t-(m-1)=A_{1,n-1}+\sum_{i=2}^mA_{i,n-i}+(m+1)M_n$. Indeed $e_1,\dots,e_{n-1}$ each occur once on the
right with coefficient $1$, and $e_n$ occurs with coefficient $-1-(m-1)+(m+1)=1$.
\item[(c)] Put $\gamma_i=(i-1)/(m-1)$. Then
\[
  \sum_te_t-(m-2)=A_{1,n-1}+\sum_{i=2}^{m-1}\big(\gamma_iA_{i,n-1-i}+(1-\gamma_i)A_{i,n-i}\big)
  +\tfrac1{m-1}M_m+\big(\tfrac{m-2}2-\tfrac1{m-1}\big)M_{n-1}+2M_n .
\]
For $2\le i\le m-1$ the coefficient of $e_i$ in the sum over $i$ is $\gamma_i+(1-\gamma_i)=1$. For $m\le t\le n-2$ it
is $\gamma_{n-1-t}[t\le n-3]+(1-\gamma_{n-t})[t\ge m+1]=1-\frac1{m-1}$, because
$\gamma_{i}-\gamma_{i-1}=\gamma_2=1-\gamma_{m-1}=\frac1{m-1}$; the term $\frac1{m-1}M_m$ makes it $1$. The
coefficients of $e_{n-1}$ and $e_n$ in the sum over $i$ are $-\sum_i\gamma_i=-\frac{m-2}2$ and
$-\sum_i(1-\gamma_i)=-\frac{m-2}2$, and the remaining terms make both equal to $1$. All coefficients are non-negative
since $m\ge3$.
\item[(d)] For $s\in\{n-2,n-1,n\}$ let $S_s$ be the set of pairs $(i,s-i)$ with $2\le i<s-i\le n-3$. Give the pair
$(i,s-i)\in S_s$ the coefficient $\frac13+\eta_{s,i}$, where $\eta_{n-2,m-1}=\frac16$, $\eta_{n-1,2}=\frac13$,
$\eta_{n-1,m-1}=-\frac16$, $\eta_{n,m}=\frac16$ (the values are added if two of these refer to the same pair, which happens
only for $m=3$), and $\eta_{s,i}=0$ otherwise. All these coefficients are at least $\frac13-\frac16>0$. Then
\[
  \sum_te_t-\tfrac{n-4}2=\sum_{s,i}\big(\tfrac13+\eta_{s,i}\big)A_{i,s-i}+\tfrac12A_{1,n-2}+\tfrac12A_{1,n-1}
  +\tfrac m3M_{n-2}+\tfrac12M_{n-1}+\tfrac12M_n .
\]
The pairs in $S_{n-1}$ partition $\{2,\dots,n-3\}\setminus\{m\}$, those in $S_{n-2}$ partition $\{2,\dots,n-4\}$, and
those in $S_n$ partition $\{3,\dots,n-3\}$. With all coefficients equal to $\frac13$, the coefficient of $e_t$ would be $1$ for every
$t\in\{2,\dots,n-3\}$ except $t=2$, $t=n-3$ and $t=m$, where it would be $\frac23$. The corrections $\eta$ add $\frac13$ at
$2$ and at $n-3$ (the pair $(2,n-3)\in S_{n-1}$), add $\frac16+\frac16$ at $m$ (the pairs $(m-1,m)$ and $(m,m+1)$), and add
$\frac16-\frac16=0$ at $m-1$ and at $m+1$ (those two pairs and $(m-1,m+1)$). Each $S_s$ has total coefficient
$\frac{2m-3}6$. Thus the coefficients of $e_{n-2}$, $e_{n-1}$ and $e_n$ are $-\frac{2m-3}6+\frac12+\frac m3$,
$-\frac{2m-3}6-\frac12+\frac12+\frac m3+\frac12$ and $-\frac{2m-3}6-\frac12+\frac m3+\frac12+\frac12$, all equal to $1$, and
the coefficient of $e_1$ is $1$. The constant term is $-3\cdot\frac{2m-3}6=-\frac{n-4}2$.
\item[(e)] For $n=5$ this is (b). For $n\ge6$ put $y=\frac1{n-3}$ and $z=\frac1{n-4}$. Then
\[
  \sum_te_t-1=z\sum_{j=3}^{n-2}A_{2j}+y\sum_{j=3}^{n-1}A_{1j}+(1-y-z)M_3+yM_4+zM_5+zM_{n-1}+yM_n ,
\]
since the two sums equal $e_2+z(e_3+e_4-e_{n-1}-e_n)-1$ and $e_1+y(e_3-e_n)$; and $1-y-z\ge0$.\qedhere
\end{itemize}
\end{proof}

Filiform algebras that are $\N$-graded over a field of characteristic zero were classified by Millionschikov
\cite{Mil04}; we use the list of \cite[Thm.~2.2]{CHGN}. In a basis $X_1,\dots,X_n$, with $[X_1,X_i]=X_{i+1}$ for
$2\le i\le n-1$ in all cases except $V_n$, the algebras are the following:
\begin{itemize}[leftmargin=2em]
\item $\m_0(n)$, $n\ge4$, with no further brackets;
\item $\m_2(n)$, $n\ge5$, with $[X_2,X_i]=X_{i+2}$ for $3\le i\le n-2$;
\item the truncated Witt algebras $V_n$, $n\ge12$, with $[X_i,X_j]=(j-i)X_{i+j}$; the same formula defines $V_n$ for
every $n$, and $V_4\cong\m_0(4)$, $V_5\cong\m_2(5)$, $V_6\cong\m_2(6)$ and $V_n\cong\g_{n,8}$ for $7\le n\le11$
\cite[Rem.~2.3]{CHGN};
\item three families $\m_{0,1}(2k+1)$, $\m_{0,2}(2k+2)$ and $\m_{0,3}(2k+3)$, $k\ge3$, whose further brackets
$[X_i,X_j]$, $2\le i<j$, have $i+j=2k+1$; $i+j\in\{2k+1,2k+2\}$; and $i+j\in\{2k+1,2k+2,2k+3\}$, respectively;
\item one-parameter families $\g_{n,\alpha}$, $7\le n\le11$, where $\alpha$ runs over the values allowed in
\cite[Thm.~2.2]{CHGN}; we call these values \emph{admissible}. Their coefficients and the admissible parameter
domains are reproduced in Appendix~\ref{app:coefficients} from \cite[Table~2]{CHGN}.
\end{itemize}
For the brackets of $\m_{0,1}(2k+1)$, $\m_{0,2}(2k+2)$, $\m_{0,3}(2k+3)$ and $\g_{n,\alpha}$ we refer to
\cite[Thm.~2.2]{CHGN}. For independent verification of the supports, Appendix~\ref{app:coefficients} records the full
coefficient input and the excluded parameters used here. Since the classification holds over every field of characteristic
zero, every $\N$-graded filiform algebra over $\Q$ is isomorphic over $\Q$ to an algebra of the list, with $\alpha\in\Q$,
and $h$ depends only on the isomorphism class.

\begin{corollary}\label{cor:graded}
For the $\N$-graded filiform algebras over $\Q$ the exponent $h$ is given in Table~\ref{tab:graded}. In particular
$h\le\lfloor(n-3)/2\rfloor$ for all of them, and $\sigma_G\simeq\sigma_\Gamma\simeq r^{D+h}$ for every lattice $\Gamma$.
\end{corollary}

\begin{table}[ht]\centering\small
\caption{Exponents of the $\N$-graded filiform algebras of dimension $n$. For $\g_{n,\alpha}$, $\alpha$ ranges over the
admissible rational values; the \emph{exceptional} values, at which $h\ne\lfloor(n-3)/2\rfloor$, are listed with an
optimal point $e$ of the linear program. The algebras $\m_0(n)$ are Carnot. In the column ``reason'', (b)--(e) are the
items of Theorem~\ref{thm:graded}, and ``(b), (c)'' means (b) for odd $n$ and (c) for even $n$. Here $x^{(q)}$ is the
indicator vector of $\{2,\dots,q\}$ (proof of Theorem~\ref{thm:graded}).}\label{tab:graded}
\begin{tabular}{llll}
\toprule
algebra & $h$ & reason & optimal $e$\\
\midrule
$\m_0(n)$ & $0$ & Carnot & $0$\\
$\m_2(n)$, $n\ge5$ & $1$ & (e) & $x^{(2)}$\\
$V_n$, $n\ge5$ & $\lfloor(n-3)/2\rfloor$ & (b), (c) & $x^{(q)}$, $q=\lfloor\frac{n-1}2\rfloor$\\
$\m_{0,1}(2k+1)$, $\m_{0,2}(2k+2)$ & $k-1$ & (b), (c) & $x^{(k)}$\\
$\m_{0,3}(2k+3)$ & $k-\frac12$ & (d) & $\frac12$ on $\{2,\dots,2k\}$\\
$\g_{n,\alpha}$, other $\alpha$ & $\lfloor(n-3)/2\rfloor$ & (b), (c), Tab.~\ref{tab:gradedcert} & $x^{(q)}$,
$q=\lfloor\frac{n-1}2\rfloor$\\
$\g_{7,-1}$ & $3/2$ & (d) & $(0,\frac12,\frac12,\frac12,0,0,0)$\\
$\g_{9,-1}$ & $5/2$ & Tab.~\ref{tab:gradedcert} & $(0,1,\frac12,\frac12,\frac12,0,0,0,0)$\\
$\g_{9,1/2}$, $\g_{10,1/2}$ & $8/3$ & Tab.~\ref{tab:gradedcert} & $(0,\frac23,\frac23,\frac23,\frac13,\frac13,0,\dots,0)$\\
$\g_{11,-1/4}$ & $3$ & Tab.~\ref{tab:gradedcert} & $x^{(4)}$\\
\bottomrule
\end{tabular}
\end{table}

\begin{proof}
The value $h=0$ for $\m_0(n)$ follows from the Carnot criterion \cite[Thm.~1.2]{Cor19}.
For $\m_2(n)$, $V_n$ and the families $\m_{0,1}$, $\m_{0,2}$, $\m_{0,3}$, the values in Table~\ref{tab:graded}
follow from Theorem~\ref{thm:graded} and the supports listed in \cite[Thm.~2.2]{CHGN}.
For $V_n$, every pair $1\le i<j$ with $i+j\le n$ belongs to $S$. For
$\m_{0,1}(2k+1)$ the pairs of $S$ with $i\ge2$ are the $(i,2k+1-i)$, $2\le i\le k$, with coefficients $\pm1$, so (b)
applies. For $\m_{0,2}(2k+2)$ the pairs of $S$ with $i\ge2$ are these and the $(i,2k+2-i)$, $2\le i\le k$, with
coefficients $\pm(k-i+1)\ne0$, so (c) applies with $m=k+1$. For $\m_{0,3}(2k+3)$ the pairs of $S$ with $i\ge2$ are those
of $\m_{0,2}(2k+2)$ and the $(i,2k+3-i)$, $3\le i\le k+1$, with coefficients $\pm(i-2)(k-\frac{i-1}2)\ne0$. These are
exactly the pairs of (d) for $n=2k+3$.

For $\g_{n,\alpha}$ use the explicit coefficients and parameter domains of Appendix~\ref{app:coefficients}. The coefficients are rational functions of $\alpha$, and the support is that of $V_n$ unless $\alpha$
is a rational zero of one of them. These zeros are $-1$ $(n\le10)$, $0$ $(n\ge8)$, $\frac12$ $(n\ge9)$, $-2$ ($n=10,11$;
for $n\le9$ this value is not admissible) and $-\frac14$ $(n=11)$. For $n=11$ the coefficients of $[X_2,X_9]$ and
$[X_3,X_8]$ have the cubic numerators $2\alpha^3+2\alpha^2+3$ and $4\alpha^3+8\alpha^2-8\alpha-21$, which have no
rational zero by the rational root test. The pairs missing from these supports are listed in Table~\ref{tab:supports}.
For $\g_{7,-1}$, (d) applies. For $(n,\alpha)=(9,0)$, $(10,0)$ and $(11,\alpha)$ with $\alpha\in\{-2,0,\frac12\}$, (b) or
(c) applies. In the remaining cases the lower bound is the certificate of Table~\ref{tab:gradedcert} in the appendix. The
upper bound is the point listed in Table~\ref{tab:graded}, or $x^{(q(S))}$, and its feasibility is checked directly on
the inequalities defining $\Pi(S)$. By \cite{Mil04,CHGN}, Table~\ref{tab:graded} lists every $\N$-graded filiform algebra
over $\Q$.
\end{proof}

All optimal points in Table~\ref{tab:graded} are $\ge0$, and so is $x^{(q(S))}$. By Lemma~\ref{lem:diag}, the upper bound
$\sigma_G(r)\ll r^{D+h}$ for each of these algebras is therefore obtained with diagonal lattices in the homogeneous basis, without the automorphisms $a_N$ of Section~\ref{sec:upper}.

\begin{corollary}\label{cor:witt}
For the truncated Witt algebras $V_n$, $n\ge4$, we have $h=\lfloor(n-3)/2\rfloor=\lceil(n-4)/2\rceil$ and
$\sigma_G\simeq\sigma_\Gamma\simeq r^{D+h}$ for every lattice $\Gamma$ of $G$. The algebras $\m_{0,3}(2k+3)$ have the
non-integral exponent $k-\frac12$, in every odd dimension $n\ge9$.
\end{corollary}

The value of $h$ for $V_n$ is Cornulier's \cite[Thm.~1.6]{Cor19}. Here we obtain it from Theorem~\ref{thm:graded} by
linear programming duality, and the statement for $\sigma_\Gamma$ follows from Theorem~\ref{thm:filiform}. Cornulier
normalizes the brackets of $V_n$ as $[X_i,X_j]=(i-j)X_{i+j}$, and $X_i\mapsto-X_i$ is an isomorphism between the two
normalizations. The algebra of \cite[Thm.~1.5]{Cor19} has brackets $[X_1,X_i]=X_{i+1}$ $(2\le i\le6)$, $[X_2,X_3]=X_5$,
$[X_2,X_4]=X_6$ and $[X_3,X_4]=X_7$. It is 123457I$(0)$. It is $\N$-graded with the support of $\g_{7,-1}$, so
Theorem~\ref{thm:graded}(d) with $n=7$ gives his value $3/2$. Non-integral exponents of $\N$-graded algebras thus occur in
every odd dimension $n\ge7$. They also occur in dimension $10$: $h=8/3$ for $\g_{10,1/2}$.

Several of the algebras of Remark~\ref{rem:filiform} are $\N$-graded over $\Q$ in the bases of \cite{dG07,Gong}.
The algebras $L_{5,6}$ and $L_{6,15}$ have the supports of $\m_2(5)$ and $\m_2(6)$, and 123457C has the support of
$\m_{0,1}(7)$. For every $\lambda\in\Q$, the algebra 123457I$(\lambda)$ has the brackets $[X_2,X_3]=X_5$, $[X_2,X_4]=X_6$,
$[X_2,X_5]=\lambda X_7$ and $[X_3,X_4]=(1-\lambda)X_7$ besides $[X_1,X_i]=X_{i+1}$. Theorem~\ref{thm:graded} therefore gives
the exponent of the whole family: $h=2$ for $\lambda\in\Q\setminus\{0,1\}$ by (b), $h=3/2$ for $\lambda=0$ by (d), and
$h=1$ for $\lambda=1$ by (e), the support then being that of $\m_2(7)$.

\begin{mainthm}[The graded spectrum]\label{thm:maingraded}
Let $G$ be a simply connected nilpotent Lie group whose Lie algebra is filiform of dimension $n$ and has a rational
structure that is $\N$-graded over $\Q$, with basis $X_1,\dots,X_n$ as above. Let $S$ be the set of pairs $i<j$ with
$[X_i,X_j]\ne0$. Then $\sigma_G\simeq\sigma_\Gamma\simeq r^{D+h}$ for every lattice $\Gamma$ of $G$, where $h$ is the
minimum of $\sum_te_t$ over all $e\in\R^n$ with
\[
  e_i+e_j-e_{i+j}\ge[i\ge2]\ \ \big((i,j)\in S\big),\qquad \sum_{t'\ge t}e_{t'}\ge0\ \ (1\le t\le n).
\]
Here $[i\ge2]$ is $1$ for $i\ge2$ and $0$ for $i=1$. In particular $h\le\lfloor(n-3)/2\rfloor$.
The value of $h$ for each algebra in Millionschikov's classification is given in Table~\ref{tab:graded}.
\end{mainthm}

\subsection{The algebra 123457H}\label{subsec:Qi}
Let $\g$ be the algebra 123457H of Gong's list \cite{Gong}. In the basis $x_1,\dots,x_7$ its nonzero brackets are
\[
  [x_1,x_i]=x_{i+1}\ (2\le i\le6),\qquad [x_2,x_3]=x_5+x_7,\qquad [x_2,x_4]=x_6,\qquad [x_2,x_5]=x_7 ,
\]
and we call the $\Q$-span of the $x_i$ its \emph{standard} rational structure. The algebra is filiform with
$\operatorname{gr}\g\otimes\C\cong L_7$, and $\mathfrak c=\Span(x_2,\dots,x_7)$. Thus $\pi_*$ is the flag of final segments
of the basis $x$, and $w=(1,1,2,3,4,5,6)$. In this subsection we write $\pi=\pi_*$, and $c$ for the structure tensor of a
basis $b$ adapted to $\pi$, rational or real; for the basis $x$ we write $c_x$.

The calculation is based on the restrictions of $\operatorname{ad}b_1$ and $\operatorname{ad}b_2$ to the
abelian ideal $\g^2$. We shall first obtain a relation between these operators. Its coefficients give a quartic
semi-invariant $f$, which supplies the additional lower bound for $h$. We shall then reduce the identity for
$f$ at a suitable prime of $\Q[s]$ to obtain the restriction on residue fields.

For a real basis $b$ adapted to $\pi$ let $\mathbf A$ and $\mathbf B$ be the
matrices of $\operatorname{ad}b_1$ and $\operatorname{ad}b_2$ on $\g^2$ in the basis $b_3,\dots,b_7$, so that
$\mathbf A_{kj}=c^k_{1j}$ and $\mathbf B_{kj}=c^k_{2j}$ for $3\le j,k\le7$; we write $a_{kj}=c^k_{1j}$. Since $[b_1,b_2]\in\g^2$
acts trivially on $\g^2$, the Jacobi identity gives $\mathbf A\mathbf B=\mathbf B\mathbf A$. The matrix $\mathbf A$ is
strictly lower triangular, and its subdiagonal entries $a_{k+1,k}$ are nonzero (proof of Theorem~\ref{thm:filiform}). So
$\mathbf A$ is a regular nilpotent matrix, and every matrix commuting with it is a polynomial in $\mathbf A$; write
$\mathbf B=\sum_{i=0}^4p_i\mathbf A^i$. Moreover $b_2=\zeta x_2+y$ with $\zeta\ne0$ and $y\in\g^2$, so $\mathbf B$ is the
matrix of $\zeta\operatorname{ad}x_2|_{\g^2}$, which maps $F_j$ into $F_{j+2}$. Comparing the diagonal and the subdiagonal
gives $p_0=0$ and, since $a_{j+1,j}\ne0$, $p_1=0$. Therefore
\begin{equation}\label{eq:BA}
  \mathbf B=p_2\mathbf A^2+p_3\mathbf A^3+p_4\mathbf A^4
\end{equation}
for unique real numbers $p_2,p_3,p_4$, which are rational if $b$ is rational, and $p_2=c^5_{23}/(a_{43}a_{54})$. Here
$p_2\ne0$. Indeed, if $b_3\in\xi_3x_3+F_4$ and $b_5\in\xi_5x_5+F_6$, then $[b_2,b_3]\in\zeta\xi_3x_5+F_6$, so
$c^5_{23}=\zeta\xi_3/\xi_5$. For the standard basis $(p_2,p_3,p_4)=(1,0,1)$, since
$\operatorname{ad}x_2=(\operatorname{ad}x_1)^2+(\operatorname{ad}x_1)^4$ on $\g^2$.

\begin{lemma}\label{lem:shear}
Let $u\in U_\pi$, $b'=bu$, and let $\vartheta$ be the coefficient of $b_2$ in $b'_1$. Then the coefficients of
\eqref{eq:BA} for $b'$ are
\[
  p'_2=p_2,\qquad p'_3=p_3-2\vartheta p_2^2,\qquad p'_4=p_4-5\vartheta p_2p_3+5\vartheta^2p_2^3 .
\]
In particular $\iota=5p_3^2-4p_2p_4$ is invariant under $U_\pi$. Moreover $\mathcal R$ acts trivially on $\g/\g^2$, so
$\{1,3,4,\dots,7\}\in\mathcal P(\pi)$, with associated inequality $R_H$.
\end{lemma}
\begin{proof}
Write $b'_1=b_1+\vartheta b_2+z$ and $b'_2=b_2+y$ with $y,z\in\g^2$, and let $\mathbf P$ be the matrix expressing
$b'_3,\dots,b'_7$ in $b_3,\dots,b_7$. Since $\g^2$ is abelian, the matrices for $b'$ are
$\mathbf P^{-1}(\mathbf A+\vartheta\mathbf B)\mathbf P$ and $\mathbf P^{-1}\mathbf B\mathbf P$. Conjugation does not change
the coefficients in \eqref{eq:BA}. Hence $(p'_2,p'_3,p'_4)$ are the coefficients of $\mathbf B$ as a polynomial in
$\mathbf A_\vartheta=\mathbf A+\vartheta\mathbf B=\mathbf A+\vartheta p_2\mathbf A^2+\vartheta p_3\mathbf A^3+\vartheta
p_4\mathbf A^4$, in the algebra $\R[\mathbf A]$, where $\mathbf A^5=0$. Inverting,
$\mathbf A=\mathbf A_\vartheta-\vartheta p_2\mathbf A_\vartheta^2+(2\vartheta^2p_2^2-\vartheta p_3)\mathbf A_\vartheta^3
+O(\mathbf A_\vartheta^4)$. It follows that
$\mathbf A^2=\mathbf A_\vartheta^2-2\vartheta p_2\mathbf A_\vartheta^3+(5\vartheta^2p_2^2-2\vartheta p_3)\mathbf A_\vartheta^4$,
$\mathbf A^3=\mathbf A_\vartheta^3-3\vartheta p_2\mathbf A_\vartheta^4$ and $\mathbf A^4=\mathbf A_\vartheta^4$, and
\eqref{eq:BA} becomes
$\mathbf B=p_2\mathbf A_\vartheta^2+(p_3-2\vartheta p_2^2)\mathbf A_\vartheta^3
+(p_4-5\vartheta p_2p_3+5\vartheta^2p_2^3)\mathbf A_\vartheta^4$. Then
$5p'^2_3-4p'_2p'_4=(5p_3^2-20\vartheta p_2^2p_3+20\vartheta^2p_2^4)-(4p_2p_4-20\vartheta p_2^2p_3+20\vartheta^2p_2^4)=\iota$.

An element of $\mathcal R$ is unipotent and preserves $\pi$, so it maps $x$ to a basis $xu$ with $u\in U_\pi$ and the
same structure tensor. Hence $(p'_2,p'_3,p'_4)=(p_2,p_3,p_4)=(1,0,1)$, and $p'_3=p_3-2\vartheta p_2^2$ forces
$\vartheta=0$. The element therefore maps $x_1$ into $x_1+\g^2$; being unipotent and preserving $\mathfrak c$, it also
maps $x_2$ into $x_2+\g^2$. Consequently $\mathcal R(\R)$ and its Lie algebra $\mathfrak r$ act trivially on
$\g/\g^2$, and by Lemma~\ref{lem:filder} every rational hyperplane containing $\g^2$ is $\mathcal N_\pi$-invariant;
those other than $\mathfrak c$ have Schubert position $\{1,3,4,\dots,7\}$.
\end{proof}

\begin{lemma}\label{lem:quartic}
The polynomial
\begin{align*}
f={}&-4c_{13}^4c_{14}^6c_{24}^6c_{24}^7+4c_{13}^4c_{14}^7(c_{24}^6)^2-2c_{13}^5c_{14}^6c_{24}^6c_{25}^7
-c_{13}^5c_{15}^6c_{24}^6c_{24}^7+c_{13}^5c_{15}^7(c_{24}^6)^2\\
&+4c_{13}^6c_{14}^5c_{24}^6c_{25}^7-2c_{14}^5c_{14}^6c_{23}^6c_{25}^7+5c_{14}^5c_{15}^6c_{23}^6c_{24}^7
-4c_{14}^5c_{15}^6c_{23}^7c_{24}^6\\
&-c_{14}^5c_{15}^7c_{23}^6c_{24}^6+(c_{14}^6)^2c_{23}^5c_{25}^7
\end{align*}
satisfies, at the structure tensor of every real basis adapted to $\pi$,
\[
  f=\iota\,a_{43}a_{54}^3a_{65}^3a_{76},\qquad \iota=5p_3^2-4p_2p_4 .
\]
On $Y^\circ_\pi$ it is a semi-invariant of weight $\mu=(2,2,1,2,0,-2,-1)$, and $f(c_x)=-4$; at $c_x$ only the term
$-4c_{14}^5c_{15}^6c_{23}^7c_{24}^6$ is nonzero. Every monomial of $f$ other than $(c^6_{14})^2c^5_{23}c^7_{25}$ contains
$c^6_{24}$ or $c^5_{14}$.
\end{lemma}
\begin{proof}
By \eqref{eq:BA}, the $c^k_{2j}$ are polynomials in $p_2,p_3,p_4$ and the $a_{kj}$:
\begin{align*}
c^5_{23}&=p_2\,a_{43}a_{54},\qquad c^6_{24}=p_2\,a_{54}a_{65},\qquad c^7_{25}=p_2\,a_{65}a_{76},\\
c^6_{23}&=p_2(a_{43}a_{64}+a_{53}a_{65})+p_3\,a_{43}a_{54}a_{65},\qquad
c^7_{24}=p_2(a_{54}a_{75}+a_{64}a_{76})+p_3\,a_{54}a_{65}a_{76},\\
c^7_{23}&=p_2(a_{43}a_{74}+a_{53}a_{75}+a_{63}a_{76})+p_3(a_{43}a_{64}a_{76}+a_{53}a_{65}a_{76}+a_{43}a_{54}a_{75})
+p_4\,a_{43}a_{54}a_{65}a_{76}.
\end{align*}
Write $f=f_1+\dots+f_{11}$, with the terms in the order displayed, and put $\rho=a_{43}a_{54}^3a_{65}^3a_{76}$. Each
$f_i$ has degree two in the $c^k_{2j}$, so after the substitution $f$ is a quadratic form in $(p_2,p_3,p_4)$. The
variable $p_4$ occurs only in $c^7_{23}$. This coordinate occurs only in $f_9$, together with $c^6_{24}$, which gives
$-4p_2p_4\,\rho$ and no terms in $p_3p_4$ or $p_4^2$. The variable $p_3$ occurs in $c^6_{23}$, $c^7_{24}$ and
$c^7_{23}$, and only $f_8$ contains a product of two of these coordinates; this gives $5p_3^2\rho$. The coefficients of $p_2^2$ and $p_2p_3$ are sums
of the monomials of Table~\ref{tab:quartic} in Appendix~\ref{app:quartic}, with the contribution from each $f_i$ listed there.
The coefficients in each row sum to $0$, which proves the formula for $f$. The $a_{k+1,k}$ are $U_\pi$-invariant coordinates
(proof of Theorem~\ref{thm:filiform}), and $\iota$ is $U_\pi$-invariant by Lemma~\ref{lem:shear}. So $f(u\cdot c)=f(c)$
for $u\in U_\pi(\R)$, and hence identically in $u$, at the structure tensor $c$ of every real adapted basis. All
monomials of $f$ have weight $\mu$, so $f$ is a semi-invariant of weight $\mu$ on $Y^\circ_\pi$ by Lemma~\ref{lem:verify}. For
the standard basis $(p_2,p_3,p_4)=(1,0,1)$ and $\rho=1$, so $f(c_x)=-4$. The last two assertions follow from the
display of $f$.
\end{proof}

Every coordinate in the support of the standard tensor except $(2,3,7)$ is a $U_\pi$-invariant coordinate of $\pi$. For
$(1,j,j+1)$, $3\le j\le6$, this was shown in the proof of Theorem~\ref{thm:filiform}. Let $b'=xu$ with $u\in U_\pi$; then
$b'_k\equiv x_k$ modulo $F_{k+1}$. For $(1,2,3)$, all terms of $[b'_1,b'_2]$ other than $[x_1,x_2]$ lie in $\g^3=F_4$. For
$(2,j,j+2)$, $j=3,4,5$, the relations $[\g^2,\g^2]=0$ and $[x_2,F_{j+1}]\subset F_{j+3}$ give $[b'_2,b'_j]\equiv[x_2,x_j]$
modulo $F_{j+3}$, and $[x_2,x_j]\in F_{j+2}$. By Lemma~\ref{lem:indep}, the set of $U_\pi$-invariant coordinates does not
depend on the rational structure. Thus, for every rational structure, the eight $U_\pi$-invariant coordinates $(1,j,j+1)$
$(2\le j\le6)$ and $(2,j,j+2)$ $(3\le j\le5)$ define semi-invariant functions on $Y^\circ_\pi$ (proof of Lemma~\ref{lem:coord}(a))
that do not vanish at the structure tensor of a rational adapted basis. Let $C_f$ be the cone cut out by the
inequalities of these coordinates and of $f$; then $\CSI(\pi)\subseteq C_f$. Without $f$, the eight coordinates give a
smaller minimum. For example, $d=(1,2,2,3,4,5,6)$ satisfies all eight coordinate inequalities and the flag inequalities, and
has $\sum_t(d_t-w_t)=1$, but $\langle\mu,d\rangle=-2$.

\begin{lemma}\label{lem:Hopt}
On $C_f$, subject to the flag inequalities of $\pi$, the minimum of $\sum_t(d_t-w_t)$ is $7/4$. It is attained only at
\[
  d=\tfrac14(6,9,7,13,16,19,25).
\]
\end{lemma}
\begin{proof}
Write $M_k=\sum_{t\ge k}(d_t-w_t)$, and write $s_{ijk}=d_i+d_j-d_k$. Expanding both sides gives
\[
  \sum_t(d_t-w_t)-\tfrac74=\tfrac18\,(s_{134}+s_{167}+s_{235}+s_{257})+\tfrac38\langle\mu,d\rangle
  +\tfrac38M_3+\tfrac58M_5+\tfrac58M_6 .
\]
All terms on the right are non-negative on the feasible set, giving the lower bound $7/4$. At $d$, the values of $s_{ijk}$ for the eight triples $(1,2,3)$, $(1,3,4)$, $(1,4,5)$, $(1,5,6)$, $(1,6,7)$, $(2,3,5)$, $(2,4,6)$, $(2,5,7)$ are $2$, $0$,
$\frac34$, $\frac34$, $0$, $0$, $\frac34$, $0$. Moreover $\langle\mu,d\rangle=0$ and
$(M_1,\dots,M_7)=(\frac74,\frac54,0,\frac14,0,0,\frac14)$. Hence $d$ is feasible with value $7/4$. A minimizer makes the
eight linear forms on the right-hand side vanish, namely the four coordinate forms, $\langle\mu,\cdot\rangle$, $M_3$, $M_5$ and
$M_6$. They have rank $7$, so the minimizer is $d$.
\end{proof}

\begin{lemma}\label{lem:Delta}
The function $\Delta=f/(c^5_{23}c^7_{25})$ on $Y^\circ_\pi$ is $U_\pi$-invariant of $T$-weight $2\mu_{146}$. For a rational
structure and a rational basis adapted to $\pi$, $\Delta(c)\in\Q$ is negative, and its class in $\Q^\times/\Q^{\times2}$
depends only on the rational structure. In the standard basis, $\Delta(c_x)=-4$.
\end{lemma}
\begin{proof}
The functions $f$, $c^5_{23}$ and $c^7_{25}$ are semi-invariants that do not vanish on $Y^\circ_\pi$, of weights $\mu$,
$\mu_{235}$ and $\mu_{257}$, and $\mu-\mu_{235}-\mu_{257}=2\mu_{146}$. Two rational bases adapted to $\pi$ differ by some
$\beta\in B_\pi(\Q)$, which multiplies $\Delta$ by $\chi_{\mu_{146}}(\beta)^2$. Two real bases differ by some
$\beta\in B_\pi(\R)$, so $\Delta(c)$ has the sign of $\Delta(c_x)=-4/(1\cdot1)$.
\end{proof}

By Lemma~\ref{lem:quartic} and the formulas $c^5_{23}=p_2\,a_{43}a_{54}$ and $c^7_{25}=p_2\,a_{65}a_{76}$ in its proof,
\[
  \Delta=\iota\,\Big(\frac{a_{54}a_{65}}{p_2}\Big)^2
\]
at the structure tensor of every real adapted basis. Thus $\Delta$ and $\iota$ have the same sign and,
for a rational basis, the same square class. The field $\Q(\sqrt\Delta)$ depends only on that square class.

\begin{proposition}\label{prop:Qi}
Fix a rational structure, and let $\Delta=\Delta(c)\in\Q_{<0}$, where $c$ is the structure tensor of a rational basis
adapted to $\pi$ (Lemma~\ref{lem:Delta}). Let $d=\frac14(6,9,7,13,16,19,25)$ be the point of Lemma~\ref{lem:Hopt}.
\begin{enumerate}[label=\textup{(\alph*)}]
\item $d\in\CSI(\pi)$. For the standard rational structure, $d\in\Dloc(\pi;\Q(\sqrt{-1}))$.
\item Suppose that $d=\sum_\ell\delta^{(\ell)}$ with $\delta^{(\ell)}\in\Dloc(\pi;\kappa_\ell)$. Then $\Delta$ is a square in
$\kappa_\ell$ for at least one $\ell$.
\item Let $b$ be a rational basis adapted to $\pi$, and let $\beta(s)\in B_\pi(\Q(s))$ be such that the bases $b\beta(s)$
span Lie lattices for infinitely many positive integers $s$ and have diagonal exponents $d$ along $\pi$ with respect to $N=s^L$,
for some integer $L\ge1$. Then some prime $P$ of $\Q[s]$ with $\val_P\operatorname{diag}\beta\ne0$ has residue field
$\Q[s]/(P)$ containing a square root of $\Delta$. In particular this residue field is not formally real.
\end{enumerate}
\end{proposition}

\begin{proof}
(a) Consider the following basis of $\g_\Q\otimes_\Q\Q(\sqrt{-1})$, where $\g_\Q$ is the standard rational structure; it
is adapted to $\pi$:
\[
\begin{aligned}
  x'_1&=x_1+\sqrt{-1}\,x_2, & x'_2&=x_2-\sqrt{-1}\,x_5-x_6, & x'_3&=x_3-\sqrt{-1}\,x_6, &
  x'_4&=x_4+\sqrt{-1}\,x_5,\\
  x'_5&=x_5+x_7, & x'_6&=x_6+\sqrt{-1}\,x_7, & x'_7&=x_7 .
\end{aligned}
\]
In this basis the support of the structure tensor is
\[
  (1,2,3),\ (1,3,4),\ (1,4,5),\ (1,4,6),\ (1,5,6),\ (1,6,7),\ (2,3,5),\ (2,4,6),\ (2,5,7).
\]
The coefficient of $(1,4,6)$ is $2\sqrt{-1}$, and all others are $1$. In the order above, the values of $s_{ijk}(d)$ are $2$, $0$,
$\tfrac34$, $0$, $\tfrac34$, $0$, $0$, $\tfrac34$, $0$, all $\ge0$. Let $u\in U_\pi(\Q(\sqrt{-1}))$ be the matrix of this
basis in the basis $x$. The inequalities just checked show that $\beta=u\,\varpi^{d}$ realizes $d$ over
$\Q(\sqrt{-1})$. Thus $d\in\Dloc(\pi;\Q(\sqrt{-1}))\subseteq\CSI(\pi)$ by Lemma~\ref{lem:Dloc}(c). Since $\CSI(\pi)$ does not
depend on the rational structure (Lemma~\ref{lem:indep}), this proves the first assertion of (a) for every rational
structure.

(b) First we determine the face containing the $\delta^{(\ell)}$. The four invariant coordinates for which $s_{ijk}(d)=0$ are $(1,3,4)$, $(1,6,7)$, $(2,3,5)$
and $(2,5,7)$. Their weights and $\mu$ are linearly independent, and their common kernel is spanned by
\[
  r_1=(2,3,5,7,8,9,11),\qquad r_2=(0,0,-1,-1,-1,-1,-1).
\]
We have $d=\tfrac34r_1+2r_2$, and for $\delta=yr_1+zr_2$ the remaining coordinate forms have values
\[
  s_{123}(\delta)=z,\qquad s_{145}(\delta)=s_{156}(\delta)=s_{246}(\delta)=y .
\]
Each $\delta^{(\ell)}$ lies in $\CSI(\pi)\subseteq C_f$, so the five forms that vanish at $d$ (these four coordinate forms and
$\langle\mu,\cdot\rangle$) are non-negative on every $\delta^{(\ell)}$. Since their values on the $\delta^{(\ell)}$ add up
to their value $0$ at $d$, they vanish on each $\delta^{(\ell)}$, and $\delta^{(\ell)}=y_\ell r_1+z_\ell r_2$ with
$y_\ell,z_\ell\ge0$. Since $\sum_\ell y_\ell=\tfrac34>0$, some $\ell$ has $y_\ell>0$.

Fix such an $\ell$, write $\kappa=\kappa_\ell$, and let $\beta$ realize $\delta=\delta^{(\ell)}$. Put
$c'=\beta\cdot c\in W(\mathcal O_\kappa)$, and let $\bar\theta_t\in\kappa^\times$ be the leading coefficient of
$\beta_{tt}$. We reduce $f(c')$ modulo the maximal ideal. First, $f(c')=\chi_\mu(\beta)f(c)$ has valuation
$\langle\mu,\delta\rangle=0$ and residue $f(c)\bar\theta^{\mu}$, so it is a unit. For each of the eight
$U_\pi$-invariant coordinates, $c'^k_{ij}=\chi_{\mu_{ijk}}(\beta)c^k_{ij}$ has valuation $s_{ijk}(\delta)$. Hence
$c'^5_{14}$ and $c'^6_{24}$ have positive valuation $y_\ell$, and they vanish in the reduction $\bar c'\in W(\kappa)$. The
coordinates $c'^5_{23}$ and $c'^7_{25}$ are units, with residues $c^5_{23}\bar\theta^{\mu_{235}}$ and
$c^7_{25}\bar\theta^{\mu_{257}}$. By Lemma~\ref{lem:quartic}, all monomials of $f$ except $(c^6_{14})^2c^5_{23}c^7_{25}$
vanish at $\bar c'$, and we get
\[
  (\bar c'^6_{14})^2\,c^5_{23}c^7_{25}\,\bar\theta^{\mu_{235}+\mu_{257}}=f(c)\,\bar\theta^{\mu}.
\]
Since $\mu=2\mu_{146}+\mu_{235}+\mu_{257}$, this says $(\bar c'^6_{14}\bar\theta^{-\mu_{146}})^2=\Delta$. Thus $\Delta$ is a
square in $\kappa$.

(c) The coordinates of $\beta(s)\cdot c$ are rational functions of $s$ that take integer values at infinitely many
positive integers. Such a function $\varphi$ is a polynomial. Indeed, write $\varphi=\varphi_0+\varphi_1/\varphi_2$ with
polynomials $\varphi_0,\varphi_1,\varphi_2$ and $\deg\varphi_1<\deg\varphi_2$, and let $k\in\Z_{>0}$ clear the
denominators of $\varphi_0$. Then $k\varphi(s)-k\varphi_0(s)\in\Z$ tends to $0$. Hence $\varphi_1$ has infinitely many
zeros, so $\varphi_1=0$. Thus $\beta(s)\cdot c\in W(\Q[s])$. By Lemma~\ref{lem:product}, $Ld=\sum_P\deg(P)\,\delta_P$ with
$\delta_P=\val_P\operatorname{diag}\beta\in\Dloc(\pi;\Q[s]/(P))$, the sum running over the finitely many $P$ with
$\delta_P\ne0$. By Lemma~\ref{lem:Dloc}(b), part (b) applies to $d=\sum_P(\deg P/L)\,\delta_P$. Since $\Delta<0$, a field
containing $\sqrt\Delta$ is not formally real.
\end{proof}

\begin{remark}\label{rem:H1}
Gong's list contains a second real form 123457H$_1$ of the same complex algebra, with brackets $[x_1,x_i]=x_{i+1}$
$(2\le i\le5)$, $[x_1,x_6]=-x_7$, $[x_2,x_3]=x_5+x_7$, $[x_2,x_4]=x_6$, $[x_2,x_5]=-x_7$ \cite{Gong}. Its ideal $\g^2$ is
abelian, and in the basis $x$ one finds $\operatorname{ad}x_2=(\operatorname{ad}x_1)^2-(\operatorname{ad}x_1)^4$ on $\g^2$.
So $(p_2,p_3,p_4)=(1,0,-1)$, and $\Delta=4$ is a square. Let $c_x$ now denote the structure tensor of 123457H$_1$ in the
basis $x$. The calculations in Lemmas~\ref{lem:shear}--\ref{lem:Delta} apply with these values of $p_2,p_3,p_4$
and with the structure constants of 123457H$_1$. Here $\Delta$ has the sign of $\Delta(c_x)=4$. Thus $\mathcal R$ acts trivially
on $\g/\g^2$, the eight coordinates and $f$ are semi-invariants with $f(c_x)=-4$, and the minimum of the linear program
is $7/4$, attained only at the same $d$. In the rational basis
\[
  x_1-x_2,\quad x_2-x_5-x_6,\quad x_3-x_6,\quad x_4-x_5,\quad x_5+x_7,\quad x_6+x_7,\quad x_7
\]
the support of the structure tensor is the list of Proposition~\ref{prop:Qi}(a), with coefficient $-2$ at $(1,4,6)$ and
coefficients $\pm1$ elsewhere. The values of $s_{ijk}(d)$ on this support are non-negative, so
$d\in\Dloc(\pi;\Q)\subseteq\CSI(\pi)$. It follows that $h=7/4$
for 123457H$_1$ as well, and Proposition~\ref{prop:LG} gives a family realizing $d$ with a single prime of $\Q[s]$, of
residue field $\Q$. For their standard rational structures the two real forms thus have the same exponent and the same
optimal point, but only for 123457H must a family realizing $d$ use a prime whose residue field contains $\sqrt{-1}$.
\end{remark}

\subsection{Residue fields of optimal families}
The residue fields in the construction over $\Q(s)$ cannot always be chosen to be $\Q$.
This occurs for the seven-dimensional filiform algebra 123457H of Gong's list \cite{Gong}.
For each rational structure of this algebra, Lemma~\ref{lem:Delta} defines a negative square class in
$\Q^\times/\Q^{\times2}$. In the standard rational structure, this is the class of $-4$.

\begin{mainthm}[see Proposition~\ref{prop:Qi}]\label{thm:mainQi}
Let $\g$ be the algebra 123457H, with any rational structure, and let $b$ be a rational basis adapted to $\pi_*$.
Let $\Delta<0$ represent the square class of Lemma~\ref{lem:Delta} for this rational structure.
Then $h=7/4$, and the linear program \eqref{eq:introLP} has the unique optimal point $d=\frac14(6,9,7,13,16,19,25)$. Let
$\beta(s)\in B_{\pi_*}(\Q(s))$ be such that the bases $b\beta(s)$ span Lie lattices for
infinitely many positive integers $s$. Suppose that these lattices have diagonal exponents $d$ along $\pi_*$
with respect to $N=s^L$, for some integer $L\ge1$. Then some diagonal entry of $\beta(s)$ has, in its numerator or its denominator, an
irreducible factor $P\in\Q[s]$ such that $\Q[s]/(P)$ contains $\sqrt\Delta$. In particular $P$ has no real root. Such
families exist. For the standard structure there is one in which every diagonal entry of $\beta(s)$ is a constant
multiple of a power of $s^2+1$.
\end{mainthm}

We emphasize the scope of the arithmetic assertion. It concerns bases over $\Q(s)$ with diagonal exponents
equal to the specified vector $d$. Optimal covolume growth alone does not give the same assertion for an
arbitrary parameterized family of lattices. The resulting
Lie lattices lie in the original rational structure; the non-real
number field occurs as a residue field of a prime of $\Q[s]$ in the
rational-function construction. The automorphisms used to impose the
systole bound in Corollary~\ref{cor:Gamma} are chosen separately at each
scale, and are not required to form a matrix over $\Q(s)$.

Another real form, 123457H$_1$ of Gong's list, has $\Delta=4$ in its standard basis, and for its standard rational
structure the optimal diagonal exponents are realized by a family with a single prime of residue field $\Q$
(Remark~\ref{rem:H1}).

\subsection{Completion of the residue-field calculation}
The power law, finiteness and upper endpoint in Theorem~\ref{thm:mainfil} follow respectively from Theorems~\ref{thm:filiform}, \ref{thm:uniformspectrum} and~\ref{thm:extremal}. Theorem~\ref{thm:maingraded} is Theorem~\ref{thm:graded}
together with Corollaries~\ref{cor:graded} and~\ref{cor:witt}.

\begin{proof}[Proof of Theorem~\ref{thm:mainQi}]
By Theorem~\ref{thm:filiform}, $h=h_{\pi}$ and $\sigma_G\simeq\sigma_\Gamma\simeq r^{D+h}$ for every lattice $\Gamma$. Since
$\CSI(\pi)\subseteq C_f$, Lemma~\ref{lem:Hopt} and Proposition~\ref{prop:Qi}(a) show that $d$ is the unique optimal point
of $\Pi(\pi)$, and $h=7/4$. The statement about residue fields is Proposition~\ref{prop:Qi}(c) together with
Lemma~\ref{lem:Delta}. Families of the required kind exist by Proposition~\ref{prop:Qi}(a) and
Theorem~\ref{thm:duality}(iii); the construction in Proposition~\ref{prop:LG} gives their bases in the form $b\beta(s)$
with $\beta(s)\in B_\pi(\Q(s))$. For the standard structure, Proposition~\ref{prop:LG} with the single prime $s^2+1$
gives one.
\end{proof}
\section{Questions}\label{sec:questions}
The results above settle the power-law question for filiform groups and give the sharp upper bound in fixed
dimension. Several questions remain concerning more general nilpotent groups, the semi-invariants needed to
compute the exponent, and the arithmetic of realizing families. We discuss these questions below.

\begin{enumerate}[label=\textup{(\arabic*)},leftmargin=2em]
\item Let $\pi$ range over the complete flags that refine the lower central series and whose members lie in
$\mathcal S(\g)$. For which nilpotent Lie algebras does some such flag satisfy $\Pi^+(\pi)=\Pi(\pi)$?
Does there exist an algebra with
$h_\pi<h^+_\pi$ for all such $\pi$? Schubert positions other than the final segments $\{t,\dots,n\}$ can arise from invariant subspaces in
subquotients on which $\mathcal N_\pi$ acts trivially (Remark~\ref{rem:R}). For such a subspace $E$, applying an automorphism in $\mathcal N_\pi$ to the lattice
does not change the covolume of its intersection with $E$. If the feasible sets differ for every such flag, is
$h$ still the value of a linear program built from the cones $\CSI(\pi)$ of finitely many of these flags? If $\hlow$ and
$\hup$ are both equal to such a value, then they are rational, and the first two parts of Question~\ref{q:cornulier}
have a positive answer. To obtain the same conclusion for every lattice $\Gamma$, one would also need a construction giving the upper bound
in each rational structure, as in Corollary~\ref{cor:Gamma} (compare \cite[Question~1.10(1)]{Cor19}).

\item Theorem~\ref{thm:mainfil} gives a rational exponent for every filiform group admitting a lattice, and
Theorem~\ref{thm:maingraded} provides closed forms in the $\N$-graded case. For each $\g$, finitely many semi-invariants
on $\widetilde Y_{\pi_*}$ suffice to cut out $\CSI(\pi_*)$ (Theorem~\ref{thm:duality}(ii)). For the $\N$-graded algebras the
$U_{\pi_*}$-invariant coordinates suffice. For 123457H, these coordinates must be supplemented by the quartic semi-invariant $f$ of
Lemma~\ref{lem:quartic}, obtained from the invariant $5p_3^2-4p_2p_4$ of the relation $\mathbf B=p_2\mathbf A^2+p_3\mathbf A^3+p_4\mathbf A^4$ of
Section~\ref{subsec:Qi}. Is there a family of semi-invariants, of bounded degree or given uniformly in $n$, that
determines $h$ for all filiform algebras with $\operatorname{gr}\g\otimes\C\cong L_n$ (or $Q_n$)? The $\N$-graded algebras
have $h\le\lfloor(n-3)/2\rfloor$, whereas Theorem~\ref{thm:extremal} determines the exact maximum over all filiform algebras. Can the semi-invariant criterion of Theorem~\ref{thm:intrinsicmax} be replaced by a necessary and sufficient test using only brackets of characteristic ideals, beyond the sufficient condition of Proposition~\ref{prop:bracketmax}?

\item For 123457H, a family of Lie lattices with bases $b\beta(s)$, $\beta(s)\in B_{\pi_*}(\Q(s))$, whose diagonal
exponents along $\pi_*$ form the optimal vector must have a diagonal entry with an irreducible factor $P$
in its numerator or denominator such that $\Q[s]/(P)$ contains $\sqrt\Delta$, where $\Delta<0$ (Theorem~\ref{thm:mainQi}). We do not know which number fields must occur as residue fields of such families
for other algebras and flags $\pi$. Can the required residue fields always be chosen to be generated by square roots of values of ratios
of semi-invariants on $Y^\circ_\pi$, as in this example?
\end{enumerate}

\appendix
\section{Dual certificates for the families \texorpdfstring{$\g_{n,\alpha}$}{g(n,alpha)}}\label{app:cert}
For the parameters of $\g_{n,\alpha}$ at which none of Theorem~\ref{thm:graded}(b)--(e) applies, the lower bound in
Corollary~\ref{cor:graded} is given by the identities of Table~\ref{tab:gradedcert}. Each identity is checked by
comparing the coefficients of $e_1,\dots,e_n$ and the constant terms. Each form $A_{ij}$ that occurs is one of the forms
defining $\Pi(S)$, because the corresponding bracket of $\g_{n,\alpha}$ is nonzero. Table~\ref{tab:supports} lists, for
every admissible rational zero $\alpha$ of the coefficients of $\g_{n,\alpha}$, the pairs of the support of $V_n$ that are
missing from the support of $\g_{n,\alpha}$. At the five exceptional parameters, the optimal points of
Table~\ref{tab:graded} are non-negative, and among the pairs $(i,j)$ of the support of $V_n$ they violate $A_{ij}\ge0$
only for pairs listed in Table~\ref{tab:supports}. So they lie in $\Pi(S)$.

\begin{table}[ht]\centering\small
\caption{Pairs of the support of $V_n$ missing from the support of $\g_{n,\alpha}$ at the admissible rational zeros
$\alpha$ of its coefficients.}\label{tab:supports}
\begin{tabular}{llll}
\toprule
$(n,\alpha)$ & missing pairs & $(n,\alpha)$ & missing pairs\\
\midrule
$(7,-1)$ & $(2,5)$ & $(10,-1)$ & $(2,5)$, $(2,8)$, $(3,6)$\\
$(8,-1)$ & $(2,5)$ & $(10,0)$ & $(2,6)$\\
$(8,0)$ & $(2,6)$ & $(10,\frac12)$ & $(2,7)$, $(2,8)$, $(3,7)$\\
$(9,-1)$ & $(2,5)$, $(3,6)$ & $(11,-2)$ & $(2,3)$, $(2,4)$, $(2,7)$\\
$(9,0)$ & $(2,6)$ & $(11,0)$ & $(2,6)$\\
$(9,\frac12)$ & $(2,7)$ & $(11,\frac12)$ & $(2,7)$, $(2,8)$, $(3,7)$\\
$(10,-2)$ & $(2,3)$, $(2,4)$, $(2,7)$ & $(11,-\frac14)$ & $(5,6)$\\
\bottomrule
\end{tabular}
\end{table}

\begin{table}[ht]\centering\small
\caption{Dual certificates for the parameters of $\g_{n,\alpha}$ at which none of Theorem~\ref{thm:graded}(b)--(e)
applies: $\sum_te_t-h$ equals the listed non-negative combination of the forms defining $\Pi(S)$. Here $A_{ij}$ is
written $A_{i,j}$, and coefficients $1$ are omitted.}\label{tab:gradedcert}
\begin{tabular}{lll}
\toprule
$(n,\alpha)$ & $h$ & $\sum_te_t-h=$\\
\midrule
$(8,-1)$ & $2$ & $A_{1,5}+A_{2,6}+A_{3,4}+M_6+M_7$\\
$(8,0)$ & $2$ & $A_{1,7}+A_{2,5}+A_{3,4}+M_6+M_7$\\
$(9,-1)$ & $\frac52$ & $\frac23A_{1,3}+\frac16A_{1,4}+\frac16A_{1,7}+A_{2,6}+\frac13A_{3,4}+\frac76A_{4,5}+\frac76M_7+M_8$\\
$(9,\frac12)$ & $\frac83$ & $\frac29A_{1,3}+\frac79A_{1,7}+\frac13A_{2,3}+\frac23A_{2,6}+\frac19A_{3,5}+\frac13A_{3,6}+\frac{11}9A_{4,5}+\frac29M_7+\frac73M_8$\\
$(10,-2)$ & $3$ & $\frac23A_{1,7}+\frac13A_{1,9}+\frac13A_{2,6}+\frac23A_{2,8}+\frac23A_{3,6}+\frac13A_{3,7}+A_{4,5}+\frac43M_8+M_9$\\
$(10,-1)$ & $3$ & $\frac23A_{1,6}+\frac13A_{1,9}+\frac13A_{2,6}+\frac23A_{2,7}+A_{3,7}+A_{4,5}+\frac43M_8+M_9$\\
$(10,\frac12)$ & $\frac83$ & $\frac29A_{1,8}+\frac79A_{1,9}+\frac13A_{2,4}+\frac23A_{2,6}+\frac13A_{3,5}+\frac23A_{3,6}+\frac23A_{4,5}+M_7+\frac79M_8$\\
$(11,-\frac14)$ & $3$ & $\frac12A_{1,7}+\frac12A_{1,9}+\frac15A_{2,6}+\frac1{10}A_{2,7}+\frac7{10}A_{2,9}+\frac45A_{3,6}+\frac15A_{3,7}+A_{4,5}+\frac15M_7+\frac32M_8$\\
\bottomrule
\end{tabular}
\end{table}

\section{The quartic semi-invariant of 123457H}\label{app:quartic}
Table~\ref{tab:quartic} verifies the two cancellations left in the proof of Lemma~\ref{lem:quartic}.
Substitute the expressions for $c^k_{2j}$ given there and collect the coefficients of $p_2^2$ and $p_2p_3$.
The last column records the contributions to the coefficient of each monomial; the listed numbers sum to $0$.

\begin{table}[ht]\centering\small
\caption{Coefficients of $p_2^2$ and $p_2p_3$ in $f$ after the substitution, with the contributions of the terms
$f_i$.}\label{tab:quartic}
\begin{tabular}{lll}
\toprule
& monomial & contributions\\
\midrule
$p_2^2$ & $a_{43}a_{54}^2a_{64}a_{65}a_{75}$ & $f_1\!:-4,\ f_8\!:5,\ f_{10}\!:-1$\\
& $a_{43}a_{54}a_{64}^2a_{65}a_{76}$ & $f_1\!:-4,\ f_7\!:-2,\ f_8\!:5,\ f_{11}\!:1$\\
& $a_{43}a_{54}^2a_{65}^2a_{74}$ & $f_2\!:4,\ f_9\!:-4$\\
& $a_{53}a_{54}a_{64}a_{65}^2a_{76}$ & $f_3\!:-2,\ f_4\!:-1,\ f_7\!:-2,\ f_8\!:5$\\
& $a_{53}a_{54}^2a_{65}^2a_{75}$ & $f_4\!:-1,\ f_5\!:1,\ f_8\!:5,\ f_9\!:-4,\ f_{10}\!:-1$\\
& $a_{54}^2a_{63}a_{65}^2a_{76}$ & $f_6\!:4,\ f_9\!:-4$\\
$p_2p_3$ & $a_{43}a_{54}^2a_{64}a_{65}^2a_{76}$ & $f_1\!:-4,\ f_7\!:-2,\ f_8\!:10,\ f_9\!:-4$\\
& $a_{43}a_{54}^3a_{65}^2a_{75}$ & $f_8\!:5,\ f_9\!:-4,\ f_{10}\!:-1$\\
& $a_{53}a_{54}^2a_{65}^3a_{76}$ & $f_4\!:-1,\ f_8\!:5,\ f_9\!:-4$\\
\bottomrule
\end{tabular}
\end{table}

\section{Coefficient input for the graded families}\label{app:coefficients}
For completeness, we give the coefficient formulas used in the verification of Table~\ref{tab:supports}.
We follow the normalization of \cite[Tables~1 and~2]{CHGN}. Every bracket is extended by skew-symmetry and
bilinearity, and all brackets not listed are zero. The support at a given admissible parameter is obtained by
omitting precisely those listed brackets whose coefficients vanish.

For $\m_{0,1}(2k+1)$, $\m_{0,2}(2k+2)$ and $\m_{0,3}(2k+3)$, $k\ge3$, the chain brackets are
$[X_1,X_i]=X_{i+1}$ for $2\le i<n$. Their further brackets are obtained successively from
\begin{align*}
 [X_i,X_{2k+1-i}]&=(-1)^{i+1}X_{2k+1} &&(2\le i\le k),\\
 [X_i,X_{2k+2-i}]&=(-1)^{i+1}(k-i+1)X_{2k+2} &&(2\le i\le k),\\
 [X_i,X_{2k+3-i}]&=(-1)^i(i-2)\left(k-\frac{i-1}{2}\right)X_{2k+3}
 &&(3\le i\le k+1).
\end{align*}
The first family uses the first line, the second the first two, and the third all three. These coefficients are
nonzero throughout the indicated index ranges, justifying the supports used in Corollary~\ref{cor:graded}.

For $7\le n\le11$, put $a=\alpha$. In $\g_{n,a}$ the chain brackets are again
$[X_1,X_j]=X_{j+1}$ for $2\le j<n$. Write $[X_i,X_j]=c_{ij}(a)X_{i+j}$ for $2\le i<j$.
The complete remaining coefficients are in Table~\ref{tab:coefficients}: in dimension $n$, use every row whose
first column is at most $n$.
The parameter domains are
\[
\begin{array}{c|l}
 n&\text{excluded values of }a\\ \hline
7,8&-2\\
9&-\frac52,\,-2\\
10&-\frac52\\
11&-\frac52,\,-1,\,-3 .
\end{array}
\]
Only the restriction for the chosen dimension is imposed: the lower-dimensional coefficient formulas are
inherited, not their parameter exclusions. In particular $a=-2$ is admissible in dimensions $10$ and $11$.
For dimensions $7$, $8$ and $9$, that value instead gives an algebra already present in the respective
$\m_{0,j}$ family \cite[Rem.~2.3]{CHGN}.

\begin{table}[ht]\centering\small
\caption{Complete non-chain coefficients for $\g_{n,a}$. The first column is the smallest dimension in which
that row is used.}\label{tab:coefficients}
\begin{tabular}{ccl}
\toprule
first dimension & $(i,j)$ & $c_{ij}(a)$\\
\midrule
7 & $(2,3),(2,4)$ & $a+2$\\
7 & $(2,5)$ & $a+1$\\
7 & $(3,4)$ & $1$\\
8 & $(2,6)$ & $a$\\
8 & $(3,5)$ & $1$\\
9 & $(2,7)$ & $\dfrac{(2a-1)(a+2)}{2a+5}$\\[4pt]
9 & $(3,6)$ & $\dfrac{2(a+1)}{2a+5}$\\[4pt]
9 & $(4,5)$ & $\dfrac{3}{2a+5}$\\[4pt]
10 & $(2,8)$ & $\dfrac{(2a-1)(a+1)}{2a+5}$\\[4pt]
10 & $(3,7)$ & $\dfrac{2a-1}{2a+5}$\\[4pt]
10 & $(4,6)$ & $\dfrac{3}{2a+5}$\\[4pt]
11 & $(2,9)$ & $\dfrac{2a^3+2a^2+3}{2(a+1)(a+3)}$\\[4pt]
11 & $(3,8)$ & $\dfrac{4a^3+8a^2-8a-21}{2(a+1)(a+3)(2a+5)}$\\[4pt]
11 & $(4,7)$ & $\dfrac{3(2a^2+4a+5)}{2(a+1)(a+3)(2a+5)}$\\[4pt]
11 & $(5,6)$ & $\dfrac{3(4a+1)}{2(a+1)(a+3)(2a+5)}$\\[4pt]
\bottomrule
\end{tabular}
\end{table}

To reproduce Table~\ref{tab:supports}, start with all pairs $1\le i<j$, $i+j\le n$ and remove exactly those
non-chain pairs for which $c_{ij}(a)=0$, after applying the exclusions above. The linear and quadratic factors
in Table~\ref{tab:coefficients} give the rational zeros $-2,-1,0,\frac12,-\frac14$ when admissible in the
chosen dimension. The polynomial $2a^2+4a+5=2(a+1)^2+3$ has no real zero. The two cubic numerators have no
rational zero, as follows by testing the candidates $\pm1,\pm3,\pm\frac12,\pm\frac32$ for the first and
$\pm p/q$ with $p\mid21$, $q\mid4$ for the second. Consequently no other rational support specializations occur.

\section*{Acknowledgements}
This work was supported by the National Natural Science Foundation of China (NSFC), grant no.~12131012.

\section*{Declaration of generative AI and AI-assisted technologies}
During the preparation and revision of this manuscript, OpenAI's ChatGPT (Codex) was used to assist with
organization, English exposition, literature cross-checking, the development and checking of mathematical
arguments, and the drafting of exact-arithmetic verification code. The tool also assisted in assessing
mathematical review comments and revising the affected statements and calculations. These uses extended
beyond language editing; the computational checks do not constitute independent certification of the proofs.
The authors take responsibility for the mathematical arguments, references, and text.

\raggedbottom
\begingroup
\linespread{0.94}\selectfont

\endgroup


\begin{thebibliography}{99}

\bibitem{BKM01} V.~Bernik, D.~Kleinbock, G.~A.~Margulis, \emph{Khintchine-type theorems on
manifolds: the convergence case for standard and multiplicative versions}, Int.\ Math.\ Res.\ Not.\ IMRN
\textbf{2001}, no.~9, 453--486.

\bibitem{BV83} E.~Bombieri, J.~Vaaler, \emph{On Siegel's lemma}, Invent.\ Math.\ \textbf{73} (1983), 11--32.

\bibitem{Bor91} A.~Borel, \emph{Linear algebraic groups}, 2nd ed., Graduate Texts in Mathematics,
vol.~126, Springer, New York, 1991.

\bibitem{BRC16} K.~Bou-Rabee, Y.~Cornulier, \emph{Systolic growth of linear groups}, Proc.\ Amer.\ Math.\ Soc.\
\textbf{144} (2016), no.~2, 529--533.

\bibitem{BRS16} K.~Bou-Rabee, D.~Studenmund, \emph{Full residual finiteness growths of nilpotent groups},
Israel J.\ Math.\ \textbf{214} (2016), no.~1, 209--233.

\bibitem{CHGN} G.~Cairns, A.~Hini\'c Gali\'c, Yu.~Nikolayevsky, \emph{Totally geodesic subalgebras of filiform
nilpotent Lie algebras}, J.\ Lie Theory \textbf{23} (2013), no.~4, 1051--1074.

\bibitem{Cor16} Y.~Cornulier, \emph{Gradings on Lie algebras, systolic growth, and cohopfian
properties of nilpotent groups}, Bull.\ Soc.\ Math.\ France \textbf{144} (2016), no.~4, 693--744.

\bibitem{Cor19} Y.~Cornulier, \emph{Nilpotent Lie algebras and systolic growth of nilmanifolds},
Int.\ Math.\ Res.\ Not.\ IMRN \textbf{2019}, no.~9, 2763--2799.

\bibitem{DM26} J.~Deré, J.~Matthys, \emph{Residual finiteness growth in two-step nilpotent groups}, J.\ Group Theory,
published online 2026, doi:10.1515/jgth-2025-0085.

\bibitem{Gong} M.-P.~Gong, \emph{Classification of nilpotent Lie algebras of dimension $7$ (over
algebraically closed fields and $\R$)}, Ph.D.\ thesis, University of Waterloo, 1998.

\bibitem{GK96} M.~Goze, Y.~Khakimdjanov, \emph{Nilpotent Lie algebras}, Mathematics and its Applications,
vol.~361, Kluwer, Dordrecht, 1996.

\bibitem{dG07} W.~A.~de~Graaf, \emph{Classification of $6$-dimensional nilpotent Lie algebras over
fields of characteristic not $2$}, J.\ Algebra \textbf{309} (2007), 640--653.

\bibitem{Gro96} M.~Gromov, \emph{Systoles and intersystolic inequalities}, in: Actes de la Table Ronde de
G\'eom\'etrie Diff\'erentielle (Luminy, 1992), S\'emin.\ Congr., vol.~1, Soc.\ Math.\ France, Paris, 1996, 291--362.

\bibitem{GSS88} F.~J.~Grunewald, D.~Segal, G.~C.~Smith, \emph{Subgroups of finite index in nilpotent groups},
Invent.\ Math.\ \textbf{93} (1988), 185--223.

\bibitem{Gui73} Y.~Guivarc'h, \emph{Croissance polynomiale et p\'eriodes des fonctions harmoniques},
Bull.\ Soc.\ Math.\ France \textbf{101} (1973), 333--379.

\bibitem{Kle08} D.~Kleinbock, \emph{An extension of quantitative nondivergence and applications to Diophantine
exponents}, Trans.\ Amer.\ Math.\ Soc.\ \textbf{360} (2008), 6497--6523.

\bibitem{KM98} D.~Y.~Kleinbock, G.~A.~Margulis, \emph{Flows on homogeneous spaces and Diophantine
approximation on manifolds}, Ann.\ of Math.\ (2) \textbf{148} (1998), 339--360.

\bibitem{LV83} D.~Luna, Th.~Vust, \emph{Plongements d'espaces homog\`enes}, Comment.\ Math.\ Helv.\ \textbf{58}
(1983), 186--245.

\bibitem{Mal49} A.~I.~Mal'cev, \emph{On a class of homogeneous spaces}, Izv.\ Akad.\ Nauk SSSR Ser.\ Mat.\
\textbf{13} (1949), 9--32; English transl.: Amer.\ Math.\ Soc.\ Translation 1951, no.~39.

\bibitem{Mil04} D.~V.~Millionschikov, \emph{Graded filiform Lie algebras and symplectic nilmanifolds}, in:
Geometry, topology, and mathematical physics, Amer.\ Math.\ Soc.\ Transl.\ Ser.~2, vol.~212, Amer.\ Math.\ Soc.,
Providence, RI, 2004, 259--279.

\bibitem{Rag72} M.~S.~Raghunathan, \emph{Discrete subgroups of Lie groups}, Ergebnisse der Mathematik und ihrer
Grenzgebiete, vol.~68, Springer, Berlin, 1972.

\bibitem{dSG00} M.~du~Sautoy, F.~Grunewald, \emph{Analytic properties of zeta functions and subgroup growth},
Ann.\ of Math.\ (2) \textbf{152} (2000), 793--833.

\bibitem{Stacks} The Stacks Project Authors, \emph{The Stacks Project}, \url{https://stacks.math.columbia.edu}, 2026.

\bibitem{Tim11} D.~A.~Timashev, \emph{Homogeneous spaces and equivariant embeddings}, Encyclopaedia
of Mathematical Sciences, vol.~138, Springer, Heidelberg, 2011.

\bibitem{Ver70} M.~Vergne, \emph{Cohomologie des alg\`ebres de Lie nilpotentes. Application \`a
l'\'etude de la vari\'et\'e des alg\`ebres de Lie nilpotentes}, Bull.\ Soc.\ Math.\ France \textbf{98}
(1970), 81--116.

\bibitem{Vol19} C.~Voll, \emph{Local functional equations for submodule zeta functions associated to nilpotent
algebras of endomorphisms}, Int.\ Math.\ Res.\ Not.\ IMRN \textbf{2019}, no.~7, 2137--2176.

\bibitem{MJ19} D. V. Millionshchikov and R. Jimenez, Geometry of central extensions of nilpotent Lie algebras, Proc. Steklov Inst. Math. \textbf{305} (2019).
\bibitem{BC12} D. Burde and M. Ceballos, Abelian ideals of maximal dimension for solvable Lie algebras, J. Lie Theory \textbf{22} (2012), 741--756.
\bibitem{KLP} F.-V.~Kuhlmann, H.~Lombardi, H.~Perdry,
\emph{Dynamic computations inside the algebraic closure of a valued field},
in: Valuation theory and its applications, Vol.~II (Saskatoon, SK, 1999),
Fields Inst.\ Commun., vol.~33, Amer.\ Math.\ Soc., Providence, RI, 2003,
133--156; also available as arXiv:2202.05512.
\end{thebibliography}
\end{document}